\documentclass[10pt,a4paper]{amsart}
\usepackage[utf8]{inputenc}
\usepackage{amsmath}
\usepackage{amsfonts}
\usepackage{amssymb}
\usepackage{graphicx}
\usepackage[left=2cm,right=2cm,top=2cm,bottom=2cm]{geometry}
\usepackage{bbm}
\usepackage{mathrsfs}
\usepackage[all]{xy}
\usepackage{bm}
\usepackage{manfnt}
\usepackage{leftindex}
\usepackage{mathrsfs}

\usepackage[backref=page]{hyperref}
\thanks{The author was partially supported by the ANR project {\tt KAsH}, \href{https://anr.fr/Projet-ANR-25-CE40-2861}{Projet-ANR-25-CE40-2861}.}

\author{Geoffrey Powell}
\title[Stanley-Reisner resolutions]{Stanley-Reisner resolutions, with applications to the algebraic complexes of Bourguiba, Lannes, Schwartz, and Zarati}

\address{Univ Angers, CNRS, LAREMA, SFR MATHSTIC, F-49000 Angers, France}
\email{Geoffrey.Powell@math.cnrs.fr}
\urladdr{https://math.univ-angers.fr/~powell/}
\date{}

\subjclass[2000]{}
\newtheorem{THM}{Theorem}
\newtheorem{PROP}[THM]{Proposition}
\newtheorem{thm}{Theorem}[section]
\newtheorem{prop}[thm]{Proposition}
\newtheorem{cor}[thm]{Corollary}
\newtheorem{lem}[thm]{Lemma}
\theoremstyle{definition}
\newtheorem{defn}[thm]{Definition}
\newtheorem{exam}[thm]{Example}
\theoremstyle{remark}
\newtheorem{rem}[thm]{Remark}
\newtheorem*{rem*}{Remark}
\newtheorem{nota}[thm]{Notation}

\renewcommand{\epsilon}{\varepsilon}
\renewcommand{\phi}{\varphi}
\renewcommand{\hom}{\mathrm{Hom}}

\newcommand{\dash}{\text{-}}
\newcommand{\sym}{\mathfrak{S}}
\newcommand{\nat}{\mathbb{N}}
\newcommand{\zed}{\mathbb{Z}}
\newcommand{\ext}{\mathrm{Ext}}
\newcommand{\tor}{\mathrm{Tor}}
\newcommand{\op}{^\mathrm{op}}
\newcommand{\fq}{\mathbb{F}_q}
\newcommand{\gl}{\mathrm{GL}}
\newcommand{\codim}{\mathrm{codim}\ }
\newcommand{\cala}{\mathscr{A}}
\newcommand{\st}{\mathsf{St}}
\newcommand{\kk}{\mathbbm{k}}
\newcommand{\calm}{\mathcal{M}}
\newcommand{\ind}{\mathscr{I}}
\newcommand{\basis}{\mathfrak{B}}
\newcommand{\circuit}{\mathfrak{C}}
\newcommand{\rk}{\mathrm{rk}}
\newcommand{\cork}{\mathrm{cork}}
\newcommand{\nullity}{\mathrm{null}}
\newcommand{\flats}{\mathscr{L}}
\newcommand{\x}{\mathbf{x}}
\newcommand{\modules}{\mathsf{modules}}
\newcommand{\sets}{\mathsf{Sets}}
\newcommand{\close}{\mathrm{cl}}
\newcommand{\poset}{\mathsf{P}}
\newcommand{\ff}{\mathfrak{f}}
\newcommand{\vv}{\mathfrak{v}}
\newcommand{\kz}{\mathbf{Kz}}
\newcommand{\smin}{\hat{0}}
\newcommand{\uth}{\underline{\theta}}
\newcommand{\G}{\mathbf{G}}
\newcommand{\A}{\mathscr{A}}
\newcommand{\K}{\mathscr{K}}
\newcommand{\p}{\mathbb{P}}
\newcommand{\kpd}{{(\kk \poset)^!}}
\newcommand{\klmpd}{{(\kk \flats \calm^\perp)^!}}
\newcommand{\klmp}{\kk \flats \calm^\perp}
\newcommand{\pq}{\mathscr{P}_q}
\newcommand{\pqmod}{\pq\text{-}\mathsf{mod}}
\newcommand{\sxpqmod}{S^* (\fq X)\text{-}\pqmod}
\newcommand{\atpqmod}{A_{\uth}\text{-}\pqmod}
\newcommand{\aut}{\mathrm{Aut}}
\newcommand{\gp}{\Gamma}
\newcommand{\gr}{\mathscr{G}}
\newcommand{\R}{\mathbf{R}}
\newcommand{\M}{\mathbf{M}}
\newcommand{\glsvpq}{\fq[\gl(V)]\dash S^* (V)\dash \pq \dash \mathsf{mod}}
\newcommand{\dick}{\mathbf{d}}
\newcommand{\D}{\mathbf{D}}
\newcommand{\pgl}{\mathrm{PGL}}

\begin{document}
\setcounter{tocdepth}{1}

\begin{abstract}
The purpose of this paper is to show how  Koszul resolutions constructed  via Stanley-Reisner rings associated to matroids  can be used to construct certain algebraic complexes that occur in the work of Bourguiba, Lannes, Schwartz, and Zarati. Those authors, working over the field with two elements, exhibited an important family of exact complexes that arise in  equivariant topology with respect to an elementary abelian $2$-group.

The approach here is independent of the  topology and works over any finite field $\fq$. It is based on an idea of Nguyen Dang Ho Hai, who showed the interest of exploiting  the Stanley-Reisner ring associated to a family of  projective geometries over a finite field. 

The main results are established for a general finite matroid, exploiting the fact that the lattice of flats of a matroid is a geometric lattice, which means that its incidence algebra is Koszul, by a general result due to Polo. In the application, this geometric lattice corresponds to the lattice of subspaces of a finite-dimensional $\fq$-vector space.  
\end{abstract}

\maketitle

\section{Introduction}
\label{sect:intro}

In  \cite{MR4776718}, Bourguiba, Lannes, Schwartz, and Zarati exhibited interesting structures that arise when considering equivariant cohomology with respect to  an elementary abelian $2$-group $V:=(\zed/2)^{\times n}$, working over the field $\mathbb{F}_2$. The module structure over the group cohomology of $V$ thus leads to considering graded modules over the symmetric algebra $S^* (V)$. (In \cite{MR4776718}, the authors work with modules over $H^* (V) \cong S^* (V^\sharp)$.) Further structure intervenes in their work, notably the action of the mod $2$ Steenrod algebra $\mathcal{A}$, and the action of the general linear group $\gl (V)$. 

As part of their work, they construct an important family of $S^* (V^\sharp)$-modules $\mathrm{M} (V, k)$, indexed by positive integers $k$ (this corresponds to the family of $S^* (V)$-modules denoted $\M (V,k)$ here). Moreover, they exhibit an acyclic complex of $S^* (V)$-modules, denoted $\tilde{\mathrm{C}}^\bullet (c_{V^\sharp}^k S^* (V^\sharp))$, where $c_{V^\sharp} := \prod _{x \in V^\sharp \backslash \{ 0\}} x$ is the top Dickson invariant. This complex can be reformulated as  
\begin{eqnarray}
\label{eqn:BLSZ_alg}
0
\rightarrow
c_V^k S^*(V) 
\rightarrow 
S^*(V) 
\rightarrow
\bigoplus_{\substack{U_1 \leq V\\ \mathrm{dim} U_1=1}}S^*(V) \otimes _{S^*(U_1)} \mathbb{F}_2
\rightarrow
\ldots 
\hspace{4cm}
\\
\nonumber
\hspace{4cm}
\ldots
\rightarrow
\bigoplus_{\substack{U_t \leq V \\\mathrm{dim} U_t=t}}
S^*(V) \otimes_{S^* (U_t)} \M(U_t, k) 
\rightarrow 
\ldots
\rightarrow
\M (V,k) 
\rightarrow 
0.
\end{eqnarray}
(Here, since we are working with $S^* (V)$ rather than $S^* (V^\sharp)$, the complex has been written using subspaces of $V$; hence our $U\leq V$ corresponds to  a quotient of $V^\sharp$. Thus  the terms  $\M(U, k)$ above correspond to terms of the form $\mathrm{M} (V/W,k)$ in \cite{MR4776718}.) We stress that this complex is a particular case of the algebraic complexes of 
\cite{MR4776718}; in general, these cannot be constructed using the results of the current paper.

There is more structure, corresponding to the action of the Steenrod algebra $\mathcal{A}$ and of $\mathbb{F}_2 [\gl (V)]$. Related complexes occur in \cite{MR4223067} for example, in which  the $\cala$-action is not exploited.

This paper provides a purely algebraic approach to deriving this and related complexes, with the aim of obtaining further understanding of the objects $\M(V, k)$. The starting point was the observation that these complexes can be constructed as Koszul complexes, using representations of the incidence algebra of the  poset of sub $\mathbb{F}_2$-vector spaces of $V$. Underlying this is the fact that the incidence algebra is Koszul, by Polo's fundamental result  \cite{MR1338684} (and the independently-obtained results of Woodcock \cite{MR1644229}). A second objective is to work over a general finite field $\fq$.

As part of the algebraic approach here, we exploit the local duality theorem. This gives a conceptual explanation for the presence of the `local cohomology' type functors that appear in \cite{MR4776718}.  Since that work invokes heavily the action of the Steenrod algebra and the structure theory of the appropriate `equivariant' modules, these `local cohomology' type functors manifest themselves there as derived functors of their `finite part' functor $\mathbf{Pf}_V$ (see \cite[Chapitre 3]{MR4776718} for these).

In the approach here, the rôle of the Steenrod algebra is secondary (note that, working over $\fq$, the appropriate algebra is $\pq$, the $\fq$-algebra of Steenrod reduced powers). Namely, the $\pq$-action is a consequence of the naturality of the constructions and is not used in establishing the results. This contrasts with \cite{MR4776718}, where heavy use is made of the functors $\mathrm{Fix}$, equivariant counterparts of Lannes' $T$-functor.

The implementation is based on an approach due to Nguyen Dang Ho Hai \cite{MR4491832}, in which he constructs $\fq$-algebras $\R (V,k)$ under $S^* (V)$ that are dual (in the appropriate sense)   to the  $\M (V,k)$. This is in turn related to work of Davis and Januszkiewicz \cite{MR1104531}, which explains the topological motivation for considering the algebras $\R (V,k)$.

The construction of $\R (V,k)$ passes via the Stanley-Reisner ring $\fq [\calm_kV]$ associated to a matroid $\calm_kV$ that is defined in terms of a projective geometry over $\fq$ (see Section \ref{subsect:MkV}). The $\fq$-algebra $\R(V, k)$ is then the quotient of $\fq [\calm_k V]$ by a specified linear system of parameters. In particular, this has finite total  dimension. 

For the general results, we work with a matroid $\calm$ over a finite set $X$, taking $\kk$ to be a field. An important  consequence of working with a matroid (as opposed to just a simplicial complex) is that the Stanley-Reisner ring $\kk [\calm]$ is a Cohen-Macaulay level ring. Furthermore, the lattice of flats $\flats \calm$ is a geometric lattice. Generalizing the case of the poset of subspaces of $V$ considered above, this implies that the associated incidence algebra is Koszul. (This result is reviewed in Theorem \ref{thm:kLM_koszul}.) This  is applied below with respect to the dual matroid, $\calm^\perp$. 

This provides the  framework for constructing our Koszul complexes. For this, in Section \ref{sect:sr_functor}, we introduce the Stanley-Reisner functor $F_\calm$ from $\flats \calm^\perp$ to $S^* (\kk X)$-modules (or, forgetting structure, to graded $\kk$-vector spaces). This sends a flat $\sigma$ of $\calm^\perp$ to $\langle \x^{X \backslash \sigma} \rangle \subset S^* (\kk X)$, the ideal generated by $\x ^{X \backslash \sigma} := \prod _{y \in X \backslash \sigma} y$. The structure morphisms correspond to the inclusions between such ideals in $S^* (\kk X)$. The functor $F_\calm$ is closely related to the construction of the Stanley-Reisner ring $\kk [\calm]$. A variant of the functor $F_\calm$ is already implicit  in the work of \cite{MR4776718}.

We construct the Koszul complex $\kz F_\calm$ using the general Koszul complex construction $\kz$ reviewed in Section \ref{subsect:kzcx_kP} and prove the following (see Theorem \ref{thm:matroid_kz_cx} for a more precise statement): 

\begin{THM}
\label{THM1}
The Koszul complex $\kz F_\calm$ evaluated on $X$ provides a minimal free resolution of $\kk [\calm]$ in $S^* (\kk X)$-modules.
\end{THM}

In the literature, such resolutions have been referred to as Stanley-Reisner resolutions. The proof reduces to establishing the basic fact (see Corollary \ref{cor:SR_free}) that 
the Stanley-Reisner functor $
F_\calm : \flats \calm^\perp \rightarrow \kk\dash\modules ^\nat
$  (considered as taking values in graded $\kk$-modules)  
 is projective.  This is the underlying reason for the acyclicity of the complexes that interest us.
 
There is a `dual' functor $F'_\calm$ (see Section \ref{subsect:dual_SR}) from $(\flats \calm^\perp)\op$ to $S^* (\kk X)$-modules that is constructed from $F_\calm$ by postcomposing with the duality functor $\hom_{S^* (\kk X)} (- , S^* (\kk X))$ (and introducing a degree shift, for convenience). There is a Koszul complex construction $\kz'$ for contravariant functors (see Section \ref{subsect:kz'}), leading to the Koszul complex $\kz' F'_\calm$. We write $\smin \subset X$ for the minimal element of the lattice $\flats \calm^\perp$; then,  using the local duality theorem, we have:

\begin{THM}
\label{THM2}
(Theorem \ref{thm:local_duality}.)
The complex $
(\kz' F'_\calm) (X) $ is a minimal free resolution of $\Sigma^{|X\backslash \smin|} \Omega (\kk [\calm])$,  
where $\Omega (\kk [\calm])$ denotes the (graded) canonical module of the underlying $S^* (\kk X)$-module of the Stanley-Reisner ring of $\kk[\calm]$ (up to degree shift). 
\end{THM}

As explained in Section \ref{subsect:GM}, there is more structure. Namely, considering the cohomology of $\kz' F'_\calm$ leads to a $\kk$-linear functor $\G_\calm$ that is defined on the opposite of the quadratic dual $\klmpd$ of $\klmp$. For instance, we have $\G_\calm (X) = \Sigma^{|X\backslash \smin|} \Omega (\kk [\calm])$.

Then, one has the associated Koszul complex $\hom_{(\klmpd)\op} (\K, \G_\calm)$ in graded $(\klmp)\op$-modules (see Section \ref{subsect:Koszul_for_GM}, based on the general construction of Section \ref{subsect:K_Koszul}). We have the general result:

\begin{THM}
\label{THM3}
(Theorem \ref{thm:resolution_F'}.)
The complex $\hom_{(\klmpd)\op} (\K, \G_\calm)$  admits a natural coaugmentation 
$$
F'_\calm 
\rightarrow 
\hom_{(\klmpd)\op} (\K, \G_\calm)
$$
and the resulting coaugmented complex has zero cohomology. 
 Moreover, the complex takes values naturally in $S^* (\kk X)$-modules. 
\end{THM}

The above results hold for any matroid. However, we also wish to obtain the corresponding results after base change, taking the quotient associated to a linear system of parameters for $\kk [\calm]$. For this, we require that the linear system of parameters should satisfy a compatibility property with respect to restriction to flats of $\calm^\perp$. This corresponds to requiring that the equivalent conditions of Theorem \ref{thm:freeness-conditions} be met.

Writing $\kk [\uth] \hookrightarrow S^* (\kk X) \rightarrow \kk [\calm]$ for the linear system of parameters, and $A_{\uth}$ for the base changed $\kk$-algebra $S^* (\kk X) \otimes_{\kk [\uth]} \kk$, we have the following consequence of general Koszul duality theory:

\begin{THM}
\label{THM4}
(Theorem \ref{thm':F'_mod_theta}.)
Suppose that the equivalent conditions of Theorem \ref{thm:freeness-conditions} hold. 
Then the complex 
$$\hom_{(\klmpd)\op} (\K, \G_\calm \otimes_{\kk [\uth]}\kk)$$
 with values in graded $(\klmp)\op$-modules admits a natural coaugmentation 
$$
F'_\calm \otimes_{\kk [\uth]} \kk
\rightarrow 
\hom_{(\klmpd)\op} (\K, \G_\calm \otimes_{\kk [\uth]}\kk)
$$
and the resulting coaugmented complex has zero cohomology. Moreover, the complex takes values naturally in $A_{\uth}$-modules. 
\end{THM} 

Evaluating on $X$, this yields the exact sequence of $A_{\uth}$-modules (see  Example \ref{exam:complex_base_changed}):
\begin{eqnarray}
\label{eqn:BLSZ}
0
\rightarrow 
\langle 
\x^{X \backslash \smin}
\rangle \otimes_{\kk [\uth]} \kk
\rightarrow
A_{\uth}
\rightarrow 
\bigoplus_{\rk \sigma_1=1 }
\Sigma ^{|\sigma_1 \backslash \smin |}
\Omega (\kk [\calm/\sigma_1])\otimes_{S^* (\kk \sigma_1)} A_{\uth}
\rightarrow 
\ldots 
\\
\nonumber
\rightarrow 
\bigoplus_{\rk \sigma_t=t }
\Sigma ^{|\sigma_t \backslash \smin |}
\Omega (\kk [\calm/\sigma_t])\otimes_{S^* (\kk \sigma_n)} A_{\uth}
\rightarrow 
\ldots 
\rightarrow 
\Sigma ^{|X \backslash \smin |}
\Omega (\kk [\calm]) \otimes_{\kk [\uth]} \kk
\rightarrow 
0,
\end{eqnarray}
in which $\calm/Y$ (for $Y \subset X$) denotes the contraction of the matroid $\calm$ at $Y$. This yields a counterpart of the algebraic complex $\tilde{\mathrm{C}}^\bullet (c_{V^\sharp}^k S^* (V^\sharp))$ of \cite{MR4776718} (recalled above in equation (\ref{eqn:BLSZ_alg})).

We also take into account additional structure. When $\kk = \fq$, as reviewed in Section \ref{sect:reduced_powers}, there is a natural action of the $\fq$-algebra  $\pq$ of Steenrod reduced powers on these complexes. Moreover (see Section \ref{sect:aut}), we can consider equivariance properties; in the general case, this corresponds to considering the action by automorphisms $\aut (\calm)$ of the matroid $\calm$. When $\kk = \fq$, the equivariance properties are compatible with the $\pq$-action.

These results are applied in Section \ref{sect:app_proj_geom} to the family of matroids $\calm_k V$ introduced in Section \ref{subsect:MkV}, following \cite{MR4491832}, working over the finite field $\kk = \fq$. Here, $V$ is a finite-dimensional $\fq$-vector space and the underlying set of $\calm_k V$ is $\mathbb{P} (V)^{\amalg k}$ and the matroid structure captures the information on frames in $V$.
(For notational convenience, the underlying set of $\calm_k V$ is denoted by $X_k$.) 

The lattice of flats of the dual matroid $\calm_k V ^\perp$ identifies as the lattice $\gr_V$ of $\fq$-subspaces of $V$ (see Lemma \ref{lem:flats_MkV}). The quadratic dual $(\kk \gr_V)^!$ of the $\kk$-linearization of $\gr_V$ (considered as a category) brings into play the Steinberg representations of the projective linear groups $\pgl(Z)$, denoted by $\st_{Z}$, for $Z$ a subquotient of $V$. Explicitly (see Proposition \ref{prop:gr!_morphisms}), for subspaces $U, W$ of $V$, we have 
$$
(\kk \gr_V)^!( W,U) = 
\left\{
\begin{array}{ll}
0 & U \not \leq W \\
\st_{W/U}^\sharp 
&
U \leq W.
\end{array}
\right.
$$
This accounts for the appearance of the Steinberg representations in  \cite{MR4776718}; it also gives a conceptual description of the Lusztig complexes appearing in \cite{MR382419} as Koszul complexes (see Examples \ref{exam:lusztig2} and \ref{exam:lusztig1} and \cite[Chapitre 8]{MR4776718}). These Steinberg representations are considered as $\gl (Z)$-modules via the canonical surjection $\gl (Z) \twoheadrightarrow \pgl (Z)$, for $Z$ a subquotient of $V$.

There is a  choice of linear system of parameters $S^* (\Theta_k) \hookrightarrow S^* (\fq X_k)$ for $\fq [\calm_k V]$ that satisfies the equivalent conditions of Theorem \ref{thm:freeness-conditions} and such that there is an isomorphism
$$
S^* (V) \cong S^* (\fq X_k) \otimes_{S^* (\Theta_k)} \fq ,
$$
so that base change takes us into $S^* (V)$-modules. 

We work with the category $\glsvpq$ of $S^* (V)$-modules equipped with compatible $\fq[\gl (V)]$- and $\pq$-actions (see Notation \ref{nota:glsvpq}). The equivariance properties that we derive are not immediate consequences of those for the action of $\aut (\calm_k V)$, which would lead to consideration of the projective general linear group $\pgl(V)$ and would not yield a natural action on $S^* (V)$. Instead, following \cite{MR4491832}, we lift to obtain a $\gl (V)$-action.

We denote the base-changed functors by $F_{V,k}:= F_{\calm_k V} \otimes_{S^* (\Theta_k) } \fq$ and $F'_{V,k}:= F'_{\calm_k X} \otimes_{S^* (\Theta_k)} \fq$, and set  $\R (V,k) := \fq [\calm_k V] \otimes_{S^* (\Theta_k)} \fq$ and $\M (V,k) := \Omega \R (V,k)$ (up to suspension). 

Using that $\fq [\calm _k V]$ is a Cohen-Macaulay level ring, we immediately have the following useful result (see Proposition \ref{prop:properties_RVk} and Corollary \ref{cor:properties_MVk} - the vanishing range is already given as part of \cite[Theorem 2]{MR4491832}): 

\begin{PROP}
\label{PROP:properties_RVk_MVk}
Write $d_{V,k}$ for the Krull dimension of $\fq [\calm_k V]$, so that $d_{V,k} = k \frac{q^n -1}{q-1} - n$, where $n = \dim V$.
\begin{enumerate}
\item 
\begin{enumerate}
\item
The $\fq$-vector space 
$\R(V,k)^t $ is non-zero if and only if $t \in [0, d_{V,k}]$; 
\item 
the socle of $\R(V,k)$ as a $S^* (V)$-module is concentrated in degree $d_{V,k}$.
\end{enumerate}
\item 
\begin{enumerate}
\item 
The $\fq$-vector space $\M(V,k)^t $ is non-zero if and only if $t \in [0, d_{V,k}]$.
\item 
As a $S^* (V)$-module, $\M (V,k)$ is generated by $\M(V, k)^0$.
\item 
The socle of $\M (V,k)$ as a $S^* (V)$-module is isomorphic to $\fq$ in degree  $d_{V,k}$.
\end{enumerate}
\end{enumerate}
\end{PROP}

Moreover, since $\R (V,k)$ is defined as the quotient of $\fq[\calm_k V]$ by a linear system of parameters, we can identity the total dimension of $\R (V,k)$, which reflects its link with the projective geometry $\calm_k V$, since $\frac{1}{n!(q-1)^n} |\gl (V)|$ is the number of frames of $V$, where $n= \dim V$:

\begin{PROP}
(Proposition \ref{prop:total_dimension_RVk}.)
There is an equality:
$$
\sum_{i=0}^{d_{V,k}} \dim \R (V,k)^i =  \frac{k^n}{n!(q-1)^n} |\gl (V)|.
$$
\end{PROP}

The main results exploit the deeper structure arising from the Koszul property.
Applying the general results on Koszul complexes, we have:

\begin{THM}
\label{THM:kzF_kz'F'}
(Theorem \ref{thm:aug_R_M_glsvpq}.)
The augmented complexes 
\begin{eqnarray*}
\kz F_{V,k}(X_k) &\rightarrow & \R (V,k) \\
\kz' F'_{V,k} (X_k)& \rightarrow & \M (V,k)
\end{eqnarray*}
are acyclic complexes in the category $\glsvpq$. In particular, both $\R (V,k)$ and $\M (V,k)$ are objects of $\glsvpq$.
\end{THM}

\begin{rem*}
The form of these augmented complexes is given explicitly in Example \ref{exam:kzF_kz'F'}. 
For example, the complex $\kz F_{V,k}(X_k)$ is a minimal free resolution of $\R (V,k)$ in $S^* (V)$-modules; 
it has the form:
$$
0
\rightarrow 
\st_V \otimes \langle u (\x^{\p V}) ^k \rangle 
\rightarrow 
\ldots 
\rightarrow 
\bigoplus_{\substack{U_t \leq V \\ \dim U_t =t} } \st_{V/U_t} \otimes \langle u (\x^{\p V \backslash \p U}) ^k \rangle 
\rightarrow 
\ldots 
\rightarrow
S^* (V)
\rightarrow  
\R (V,k)
\rightarrow 
0.
$$
Using these identifications, Theorem \ref{THM:kzF_kz'F'} can be used to give an explicit expression for the Hilbert series of $\R (V,k)$ and of $\M (V,k)$.
\end{rem*}

Using Theorem \ref{THM4}, we recover the complex appearing in \cite{MR4776718}  (see Remark \ref{rem:recover_BLSZ-complex} for an explanation of the identification):

\begin{THM}
(Theorem \ref{thm:BLSZ-complex}.)
The coaugmented complex 
$$
F'_{V,k} (X_k) \rightarrow \hom_{\gr_V\op} (\K, \G_{\calm_k V} \otimes_{S^*(\Theta_k) } \fq)(X_k)
$$
is an acyclic complex in $\glsvpq$.
\end{THM}

The fact that, over $\mathbb{F}_2$, this corresponds to the algebraic complex of \cite{MR4776718} (as presented at the beginning of the Introduction in equation (\ref{eqn:BLSZ_alg})) follows by inspection of  the complex (\ref{eqn:BLSZ}). This also provides the justification that the objects $\M (V,k)$ considered here do indeed correspond to the $\mathrm{M} (V,k)$ of \cite{MR4776718} working over $\mathbb{F}_2$. (The relationship that is established implicitly on \cite[page xiv]{MR4776718} and in \cite{MR4491832} is indirect, relying on the topological model that is also presented in \cite{MR4776718}.) 

The final Section \ref{subsect:Dickson_algebra_action} exhibits a further property of the algebra $\R (V,k)$ (which does not depend on the Koszul complexes exhibited above - only on its derivation in terms of the Stanley-Reisner ring $\fq [\calm_k V]$), in relation to the Dickson algebra $\D(n) := S^* (V)^{\gl (V)} \subset S^* (V)$, where $n = \dim V$. Namely, we establish

\begin{THM}
(Theorem \ref{thm:Dickson_trivial_RV}.)
For $1 \leq k \leq q-1$, the canonical projection $S^* (V) \twoheadrightarrow \R (V,k)$ of unstable $\pq$-algebras factors across the surjection of unstable $\pq$-algebras:
$$
S^* (V) \otimes_{\D (n)} \fq \twoheadrightarrow \R (V,k).
$$ 

Hence, the $S^*(V)$-module structure of $\M (V,k)$ arises from a $S^* (V) \otimes_{\D (n)} \fq$-module structure.
\end{THM}

Using the fact that $S^* (V) \otimes_{\D (n)} \fq$ is a Poincaré duality algebra and taking into account the $\gl (V)$-action, one sees that (up to the appropriate suspension) one can embed $\M (V,k) $ in $S^* (V) \otimes_{\D (n)} \fq$:

\begin{PROP}
(Proposition \ref{prop:embed_MVk_S_mod_D}.)
If $1 \leq k  \leq q-1$, 
the pairing for the Poincaré duality algebra $S^* (V) \otimes_{\D (n)} \fq$ induces an embedding in $\glsvpq$:
$$
\Sigma^{r_n - d_{V,k}} \M (V,k) \otimes \mathrm{det}^{-k}
\hookrightarrow 
S^* (V) \otimes_{\D (n)} \fq
$$
where $r_n$ is the degree of the top class of $S^* (V) \otimes_{\D (n)} \fq$.
\end{PROP}

\subsection*{Acknowledgement}
The author is very grateful to Nguyen Dang Ho Hai for his interest and for some perceptive comments and suggestions, in addition to  some corrections. 

\tableofcontents

\section{Background}
\label{sect:background}

This section provides background, reviewing standard definitions and results. More precisely, Section \ref{subsect:matroids} covers the basics of matroids; Section \ref{subsect:SR_ring} recalls the construction of the Stanley-Reisner ring of a simplicial complex; Section \ref{subsect:functors_on_poset} reviews functors defined on a finite poset. 

\subsection{Matroids}
\label{subsect:matroids}

This section aims to give a succinct overview of matroids; 
we refer to \cite{MR4972559} for further  details. 

\begin{defn}
\label{defn:matroid}
A matroid $\calm$ is a pair $(X, \ind)$, where $X$ is a finite set and $\ind$, the set of {\em independent sets}, is a set of subsets of $X$ such that 
\begin{enumerate}
\item 
$\emptyset \in \ind$; 
\item 
if $I \in \ind$ and $J \subseteq I$, then $J \in \ind$; 
\item 
if $I_1$ and $I_2$ are in $\ind$ and $|I_1| < |I_2|$, then $\exists x \in I_2 \backslash I_1$ such that $I_1 \cup \{ x \} \in \ind$. 
\end{enumerate} 
The subsets of $X$ not in $\ind$ are called {\em dependent sets}.
\end{defn}

One can restrict a matroid:

\begin{defn}
\label{defn:matroid_restriction}
If $\calm$ is a matroid $(X, \ind)$, then for any $Y \subseteq X$, the restriction $\calm|_Y$ is the matroid given by $(Y , \ind|_Y)$, where $\ind|_Y =\{ I \in \ind \mid I \subseteq Y\}$.
\end{defn}

\begin{rem}
The independent sets of the restricted matroid $\calm|_Y$  are the sets of the form $I \cap Y$, for $I \in \ind$. The collection $\{ I \cap Y \mid I \in \ind\}$ may involve repetition. 
\end{rem}

The matroid $\calm$ has underlying simplicial complex $(X, \ind)$, with simplices given by $\ind$. A facet of this simplicial complex (i.e., an element of $\ind$ maximal under inclusion) is termed a {\em basis} of $\calm$ and the set of such is denoted $\basis \calm$. All bases have the same cardinality. 

A {\em circuit} of $\calm$ is a minimal dependent set (under inclusion) and the set of such is denoted $\circuit \calm$. 

\begin{defn}
\label{defn:rank}
Let $\calm$ be a matroid on $X$ and $Y \subset X$ be a subset.
\begin{enumerate}
\item 
The rank of $\calm$ (denoted  $\rk \calm$)  is the cardinality of any basis in $\basis\calm$. 
\item 
The rank of $Y$ is $\rk_\calm Y:= \rk (\calm |_Y)$.
\item 
The corank of $Y$ is $\cork_\calm Y:= \rk \calm - \rk _\calm Y$.
\item 
The nullity of $Y$  is  $\nullity_\calm Y:= |Y| - \rk_\calm Y$. 
\end{enumerate}
\end{defn}

\begin{rem}
For $\calm$ a matroid on $X$ and a subset $Y \subset X$, 
\begin{enumerate}
\item 
$Y$ is independent if and only if $\nullity_\calm Y =0$;
\item 
$Y$ is a circuit if and only if $\nullity_\calm Y=1$.
\end{enumerate}
\end{rem}

\begin{exam}
For a matroid $\calm$ on $X$  and $Y \subseteq X$, the circuits of the restricted matroid $\calm |_Y$ identify as 
$\circuit (\calm |_Y) = \{ C \subset Y \mid C \in \circuit \calm \}$. The set of bases $\basis (\calm|_Y)$ is given by the set of maximal elements in the collection $\{ B \cap Y \mid B \in \basis \calm\}$.
\end{exam}

\begin{defn}
\label{defn:matroid_closed}
Let $\calm$ be a matroid on $X$ and $Y \subset X$ be a subset.
\begin{enumerate}
\item 
The subset $Y$  is closed if, whenever $I \subseteq Y$ is independent and $x \in X \backslash Y$, then $I \cup \{ x \}$ is independent. A closed subset is also termed a flat.
\item 
The set of $k$-flats of $\calm$ is the set of closed subsets of rank $k$. A hyperplane of $\calm$ is a flat of corank $1$.
\item 
The closure of $Y$, denoted $\close_\calm Y$, is the smallest closed subset $Y \subseteq \close _\calm Y \subseteq X$.
\end{enumerate}
\end{defn} 

\begin{rem}
The closure operator $\close_\calm$ satisfies the expected properties (see \cite[Lemma 1.4.3]{MR4972559}). In particular, if 
$\calm$ is a matroid $(X, \ind)$ and $Z \subseteq Y \subseteq X$, then $\close_\calm Z \subseteq \close_\calm Y$. If $Y$ is closed, then the closure $\close_\calm Z$ can be formed in the restricted matroid $\calm |_Y$. 
\end{rem}

The flats of $\calm$ form a poset under inclusion; this is a geometric lattice, the lattice of flats of $\calm$, denoted $\flats \calm$ (see \cite[Section 1.7]{MR4972559}). The minimal element of $\flats \calm$ is the closure of $\emptyset$ (denoted $\smin$ here) and the maximal element is $X$.  The proper part (i.e., the complement of these) is denoted $\overline{\flats \calm}$.

\begin{rem}
Suppose that $I, J$ are two flats. Then, in the lattice $\flats \calm$, $I \wedge J$ is given by the subset $I\cap J$, whereas $I \vee J$ is  $\close (X \cup Y)$.
\end{rem}

\begin{lem}
\label{lem:restrict_flats}
For $\calm$ a matroid on $X$, and $Y \subseteq X$ a flat, the lattice $\flats (\calm|_Y)$ identifies with the sublattice $(\flats \calm)_{\leq Y}$ of flats $U \leq Y$.
\end{lem}

The following important result is well-known (see \cite{MR1165544}):

\begin{thm}
\label{thm:shellable}
For $\calm$ a matroid given by $(X, \ind)$, 
\begin{enumerate}
\item 
the underlying simplicial complex $(X, \ind)$ is shellable; 
\item 
the order complex of the poset $\overline{\flats \calm}$ is shellable. 
\end{enumerate}
In particular, both are Cohen-Macaulay.
\end{thm}

The dual of a matroid is an important construction: 

\begin{defn}
\label{defn:dual_matroid}
For $\calm$ a matroid given by $(X,\ind)$, the dual matroid $\calm^\perp$ is the matroid on $X$ with set of independent sets $\ind^\perp$ determined by the set of bases 
$$
\basis \calm^\perp := \{ X \backslash B \mid B \in \basis \calm \}.
$$
\end{defn}

\begin{rem}
From the construction, it is clear that  $(\calm^\perp) ^\perp$ identifies with $\calm$.
\end{rem}

We shall use the following (see  \cite[Proposition 2.1.6(iii)]{MR4972559} for example):

\begin{prop}
\label{prop:circuit_hyperplane}
For $\calm$ a matroid on $X$, there is a bijection between $\circuit (\calm^\perp)$, the set of circuits of the dual matroid, and the set of hyperplanes of $\calm$, given by $\sigma \mapsto E\backslash \sigma$.
\end{prop}

\begin{exam}
\label{exam:projective_geometry}
Key examples of  matroids are  the projective geometries, as exploited in \cite{MR4491832}, working over a finite field $\fq$. (These are also important examples in studying constant weight linear codes.) 

 Let $V$ be a finite dimensional $\fq$-vector space of dimension $n$ and $\p (V)$  be the set of lines in $V$, which has cardinality $\frac{q^n -1}{q-1}$. The matroid $\calm V$ has underlying set $\p (V)$; a subset $F$ of $\p (V)$ is independent if the set of lines $\p(V) \backslash F$ spans $V$. Thus $F$ is a basis (maximal independent set) if and only if $\p(V) \backslash F$ is a frame for $V$. This gives the rank 
 $
 \rk \calm V = \frac{q^n -1}{q-1} -n.
 $

The dual matroid $\calm V^\perp$ is defined on the same set, $\p(V)$. A subset $G\subset \p (V)$ is a basis of $\calm^\perp$ if and only if $G$ is a frame for $V$, hence has cardinality $n$. Thus $ \calm V^\perp$ has rank $
\rk \calm V^\perp = n.
$
 
The flats of $\calm V^\perp$ are indexed by the linear subspaces of $V$. Namely, a flat is of the form $\p(W) \subseteq \p(V)$ for $W$ a $\fq$-linear subspace of $V$.  The rank of the corresponding flat is given by the dimension of $W$. The lattice of flats $\flats \calm V^\perp$ thus identifies with the lattice of $\fq$-vector subspaces of $V$.

By Proposition \ref{prop:circuit_hyperplane} (swapping the r\^oles of $\calm$ and $\calm^\perp$), a circuit of $\calm V$ is of the form $\p (V) \backslash \p(H)$, where $H \leq V$ is a  hyperplane (in $\fq$-vector spaces). In particular, if $n>0$, a circuit has cardinality $\frac{q^n -1}{q-1} - \frac{q^{n-1} -1}{q-1} = q^{n-1}$.
\end{exam}

We recall the definition of the  contraction of  a matroid from \cite[Section 3.1]{MR4972559}:

\begin{defn}
\label{defn:contraction}
For $\calm$ a matroid on $X$ and a subset $Y \subseteq X$, the contraction $\calm/Y$ is defined to be $(\calm^\perp |_Y) ^\perp$. 
\end{defn}

\begin{exam}
\label{exam:contraction_MV}
(This is a continuation of Example \ref{exam:projective_geometry}, using the same notation.)

For a $\fq$-linear subspace $W \leq V$, we may consider the restriction $(\calm V^\perp)|_W$. From the definitions, one sees that this identifies with $\calm W^\perp$. Namely, the independent sets of $(\calm V^\perp)|_W$ are the independent sets of $\calm V^\perp$ that are contained within $W$. In particular, the bases are the frames of $W$.

It follows that the contraction $(\calm V)/W$ identifies with $\calm W$.
\end{exam}

\subsection{The Stanley-Reisner ring of a simplicial complex}
\label{subsect:SR_ring}

In these recollections, we consider a simplicial complex $\Delta$ on $X$ and let $\kk$ be a commutative ring (for the main applications it will be a field). See \cite[Chapter 5]{MR1251956} or \cite[Chapter II]{MR1453579} for further details.

\begin{nota}
\label{nota:M(X)}
For $X$ a finite set,
\begin{enumerate}
\item 
$M(X)$ denotes the free commutative monoid (with unit) generated by $X$, which is $\nat$-graded by  the length of words; 
\item 
$S^*(\kk X)$ denotes the  free commutative $\kk$-algebra generated by the set $X$, which is $\nat$-graded 
 by the polynomial degree of monomials.
\end{enumerate}
\end{nota} 

The following is clear (for example using uniqueness of left adjoints):

\begin{lem}
\label{lem:free_X}
For $X$ a finite set, the $\kk$-linearization $\kk M(X)$ of the monoid $M(X)$ has a natural $\nat$-graded commutative algebra structure and the identification in degree one, 
$\kk X \cong (\kk M(X))^1$, induces a natural isomorphism of $\nat$-graded algebras 
$
S^*(\kk X) \stackrel{\cong}{\rightarrow} \kk M(X).
$
\end{lem}

The following generalizes the usual notation for face monomials when $X$ has the structure of a simplicial complex:

 \begin{nota}
 \label{nota:x}
 For $Y \subseteq X$, write $\x^Y$ for the monomial $\prod_{y\in Y} y$ in $M(X)^{|Y|}$ and also for its image in $S^{|Y|} (\kk X)$.
 \end{nota}

\begin{defn}
\label{defn:SR}
For $(X, \Delta$) a simplicial complex, 
\begin{enumerate}
\item 
$I_\Delta \triangleleft S^* (\kk X)$ is the ideal generated by the set of monomials
\begin{eqnarray}
\label{eqn:generators_I_Delta}
\{ \x ^{Y} \mid Y \subseteq X, Y \not \in \Delta \};
\end{eqnarray}
\item
the Stanley-Reisner ring of $\Delta$ is 
$$
\kk[\Delta] := S^* (\kk X) / I_\Delta.
$$
\end{enumerate}
\end{defn}

\begin{rem}
\label{rem:stanley-reisner_ring}
For $(X, \Delta)$ a simplicial complex, 
\begin{enumerate}
\item 
\label{item:circuits_IDelta}
the ideal $I_\Delta$ is generated by the $\x^Y$ for $Y$ running through the minimal non-faces of the simplicial complex; in the case of the underlying simplicial complex of a matroid $\calm$ on $X$, this corresponds to the circuits $\circuit \calm$.
\item 
the Stanley-Reiner ring $\kk [\Delta]$ has Krull dimension $\dim \Delta +1$, the maximal cardinality of a facet of $\Delta$;
\item 
there is a canonical surjection 
$
S^* (\kk X) \twoheadrightarrow \kk[\Delta]
$
and $\kk [\Delta]$ thereby inherits an $\nat$-grading.
\end{enumerate}
\end{rem}

It is useful that some constructions can be carried out at the level of the monoid $M(X)$:

\begin{exam}
Let $(X, \Delta)$ be a simplicial complex. Take $\mathbf{I}_\Delta$ to be the sub $M(X)$-module of $M(X)$ generated by the set of monomials (\ref{eqn:generators_I_Delta}). Then $\kk \mathbf{I}_\Delta$, considered as a $\kk M(X)\cong S^*(\kk X)$-module, identifies with $I_\Delta$. Moreover,  the set $M(X) \backslash \mathbf{I}_\Delta$ is a basis for the underlying $\kk$-module of $\kk [\Delta]$. 
\end{exam}

\begin{nota}
For $\calm$ a matroid on $X$, write $\kk [\calm]$ for its Stanley-Reisner ring, equipped with the canonical projection $S^*(\kk X) \twoheadrightarrow \kk [\calm]$.
\end{nota}

The Stanley-Reisner ring $\kk[\calm]$ has the following important properties:

\begin{thm}
\label{thm:k[calm]_properties}
\cite[Theorem III.3.4]{MR1453579}
For $\calm$ a matroid and $\kk$ a field, 
\begin{enumerate}
\item 
$\kk [\calm]$ is a graded Cohen-Macaulay ring of Krull dimension $\rk \calm$; 
\item 
$\kk [\calm]$ is a level ring (i.e., satisfies the equivalent conditions of \cite[Proposition III.3.2]{MR1453579}).
\end{enumerate}
\end{thm}

One of the interesting consequences of being a level ring is  the following:

\begin{prop}
\label{prop:soc_kM}
 \cite[Proposition III.3.2]{MR1453579}
Let $\calm$ be a matroid and $\kk$ be a field. Then, for an homogeneous system of parameters $(\theta_1, \ldots, \theta_d)$ of $\kk [\calm]$, the socle $\mathrm{soc} (\kk [\calm] \otimes _{\kk [\uth]} \kk)$ is concentrated in a single degree, where   $\kk [\uth]$ denotes the polynomial ring $\kk [\theta_1, \ldots, \theta_d]$.
\end{prop}

\subsection{Functors on a poset}
\label{subsect:functors_on_poset}

In this section we consider a finite poset $\poset$ and view it as a category. We recall some basic properties of functors from $\poset$ to $\kk$-modules, also termed $\kk \poset$-modules.

\begin{rem}
\label{rem:equivalent_functors_poset}
An equivalent approach would be to work with right modules over the incidence algebra $A_\kk \poset$ of $\poset$ over $\kk$, using the following identifications.

Recall (see \cite[Section 3.3.6]{MR2868112}, for example) that, by definition, $A_\kk \poset$ has underlying $\kk$-vector space with basis the set of closed intervals $\{ [s,t] \mid s \leq t \in \poset\}$ of the poset $\poset$.  The product is determined in terms of this basis by 
$$
[s,t ] . [u, v] = \left\{ 
\begin{array}{ll}
[s,v] & t=u \\
0 & \mbox{otherwise}.
\end{array}
\right.
$$

From this description, it is immediate that $A_\kk \poset$ is isomorphic (as a $\kk$-algebra) to the opposite of the category algebra of $\kk \poset$. Thus, the category of $\kk \poset$-modules, which is equivalent to the category of left modules over the category algebra of $\kk \poset$, is equivalent to the category of  right $A_\kk \poset$-modules.
\end{rem}

The category of $\kk \poset$-modules is abelian (with structure inherited from $\kk$-modules) and symmetric monoidal with  respect to $\otimes$ induced by the tensor product of $\kk$-modules. Moreover, the category has a finite set of projective generators, indexed by the objects $x$ of $\poset$: 
$$
P_x = \kk \poset (x, -).
$$
By Yoneda, $P_x$ corepresents the evaluation functor $F \mapsto F(x)$, for $F$ a $\kk \poset$-module.

Write $\poset_\delta$ for the discrete subcategory of $\poset$, with the same objects but only containing the identity morphisms. The  canonical inclusion $\poset_\delta \hookrightarrow\poset$ induces $\kk \poset_\delta \hookrightarrow \kk \poset$ and $\kk \poset_\delta$ plays the rôle of the ground ring.
We thus have the restriction functor from $\kk \poset$-modules to $\kk\poset_\delta$-modules that retains only the values on objects. 

There is an augmentation  of $\kk$-linear categories $\kk \poset \rightarrow \kk \poset_\delta$; this is the identity on objects and sends non-identity morphisms to zero. Restriction along the augmentation yields the  extension by zero functor:
$$
\Psi_\dagger : \kk \poset_\delta \dash\modules \rightarrow \kk \poset\dash\modules.
$$ 
For $G$ a $\kk\poset_\delta$-module, on values $(\Psi_\dagger G) (x) = G(x)$; non-identity morphisms act on $\Psi_\dagger G$ by zero. 

The functor $\Psi_\dagger$ is exact and admits a left adjoint $H_0 :  \kk \poset \dash\modules \rightarrow \kk \poset_\delta\dash\modules$. For $F$ a $\kk \poset$-module, this is given by 
$$
(H_0 F) (x) := \mathrm{coker} \big( \bigoplus_{y \lneq x} F(y) \rightarrow F(x) \big),
$$
where the component $F(y) \rightarrow F(x)$ is induced by the morphism $y\rightarrow x$ in the category $\poset$. 

\begin{rem}
\label{rem:indecomposables_H0}
The $\kk \poset_\delta$-module $H_0 F$ can be interpreted as  the `indecomposables' of the functor $F$, given by forming $\kk \poset_\delta \otimes_{\kk \poset} F$, considering $\kk \poset_\delta$ as a right $\kk \poset$-module via the augmentation; the tensor product $\otimes_{\kk \poset}$ is defined as usual (for example, it can be interpreted as $\otimes_{A_\kk \poset\op}$ by passing to modules over the incidence algebra).
\end{rem}

\begin{exam}
\label{exam:H_0P_x}
For $x \in \poset$, $(H_0 P_x) (y)$ is zero unless $x=y$, for which $(H_0 P_x) (x)=\kk$. 
\end{exam}

There is an obvious counterpart of Nakayama's lemma:

\begin{lem}
\label{lem:Nakayama}
A $\kk \poset$-module $F$ is zero if and only if $H_0F =0$.
\end{lem}

Projective covers of $\kk \poset$-modules when $\kk$ is a field are described by the following:

\begin{lem}
\label{lem:projective_cover}
Suppose that $\kk$ is a field and that $F$ is a  $\kk\poset$-module. Then the projective cover $P(F)$ of $F$ is a direct sum of standard projectives. Explicitly:
$$
P(F)\cong \bigoplus_{x \in \poset}
H_0 F(x)\otimes P_x,
$$
where the map $P(F) \rightarrow F$ is induced by choice of a $\kk$-linear section of the  canonical projection $F(x) \twoheadrightarrow H_0 F(x)$, for each $x \in X$, and evaluation.

On applying $H_0$, one obtains an isomorphism $H_0 P(F) \stackrel{\cong}{\rightarrow} H_0 F$.
\end{lem}

\begin{rem}
A functor that is a  direct sum (respectively finite direct sum) of standard projectives is considered as being  free (respectively finitely-generated free). Lemma \ref{lem:projective_cover} implies that, if $F$ takes finite-dimensional values, the projective cover $P(F)$ is finitely-generated free.
\end{rem}

\begin{defn}
\label{defn:functor-homology}
The functor homology $H_i : \kk \poset \dash\modules \rightarrow \kk \dash\modules$, $ i \in \nat$,  is given by the left derived functors of $H_0$.
\end{defn}

\begin{rem}
\label{rem:H_i_Tor}
Extending Remark \ref{rem:indecomposables_H0}, this functor homology can be interpreted as $\tor_*^{\kk \poset} (\kk \poset_\delta, F)$.
\end{rem}

This allows the following characterization of projectives when $\kk$ is a field.

\begin{prop}
\label{prop:criterion_projective}
Suppose that $\kk$ is a field. For a $\kk \poset$-module $F$, the following are equivalent:
\begin{enumerate}
\item 
$F$ is projective;
\item 
$H_i F$ is zero for all $i>0$;
\item 
$H_1 F=0$. 
\end{enumerate}
\end{prop}

\begin{proof}
The implications $(1)\Rightarrow (2)\Rightarrow (3)$ are clear. For $(3)\Rightarrow (1)$, use the projective cover of $F$  to construct the short exact sequence 
$$
0
\rightarrow 
K 
\rightarrow 
P(F) 
\rightarrow 
F 
\rightarrow 
0.
$$ 
The tail of the associated long exact sequence in homology gives the exact sequence 
$$
0
\rightarrow 
H_1 F \rightarrow 
H_0 K 
\rightarrow 
H_0 P(F) 
\rightarrow 
H_0 F
\rightarrow 
0.
$$
By hypothesis, $H_1 F=0$ and, by  Lemma \ref{lem:projective_cover}, $H_0 P(F) \rightarrow H_0 F$ is an isomorphism. Thus, $H_0K=0$, whence Lemma \ref{lem:Nakayama} gives that $K$ is zero, so that $F$ is isomorphic to $P(F)$.
\end{proof}

\begin{rem}
\label{rem:poset^op}
Working over a field $\kk$, we shall also consider functors from $\poset \op$ to $\kk$-vector spaces (aka. $\kk\poset\op$-modules); this forms a tensor abelian category which has enough injectives. Since $\kk$ is a field, these can be defined to be the ($\kk$-linear) duals of the projective $\kk\poset$-modules $P_x$, for $x \in \poset$; explicitly,  the associated standard injective is $
I^x := \kk ^{\poset (x,-)}.
$

For $\kk \poset$-modules, the standard injective indexed by $x$ is $I^x := \kk ^{\poset (-, x)}$. (Context should ensure that the meaning of the ambiguous notation is clear.)
\end{rem}

\begin{exam}
\label{exam:injectives_projectives}
Suppose that the poset $\poset$ is bounded, with least element $\hat{0}$ and greatest element $\hat{1}$. Then there are natural isomorphisms of $\kk \poset$-modules
$$
P_{\hat{0}} = \kk \poset (\hat{0}, -) \cong \kk \cong I^{\hat{1}} = \kk^{\poset (-,\hat{1})},
$$
where $\kk$ is the constant functor. Thus $P_{\hat{0}} \cong I^{\hat{1}}$ is both injective and projective. 

For $x \neq \hat{0}$, $P_x$ is not injective and, for $y \neq \hat{1}$, $I^y$ is not projective.
\end{exam}

We have the following counterpart of Lemma \ref{lem:projective_cover}, stated for $\kk \poset\op$-modules, using the following:

\begin{defn}
\label{defn:H^0}
Let $H^0 : \kk \poset \op \dash\modules \rightarrow \kk \poset_\delta\op\dash\modules$ be the right adjoint to the extension by zero functor $\kk \poset_\delta\op\dash\modules \rightarrow \kk \poset\op \dash\modules$. 
\end{defn}

\begin{lem}
\label{lem:inj_env_G}
Suppose that $\kk$ is a field. The injective envelope of a finite length $\kk \poset \op$-module $G$ is isomorphic to 
$$
\bigoplus_{x \in \poset} (H^0 G)(x) \otimes I^x, 
$$
where $I^x = \kk ^{\poset (x, -)}$, equipped with the canonical map $G \rightarrow \bigoplus_{x \in \poset} (H^0 G)(x) \otimes I^x$ obtained by Yoneda and a choice of  retract of the canonical inclusion $(H^0 G)(x) \hookrightarrow G(x)$ for each $x$.
\end{lem}

\begin{proof}
Under the finite length hypothesis, this follows by vector space duality from Lemma \ref{lem:projective_cover}.
\end{proof}

\section{Background on Koszul resolutions}
\label{sect:prelim_koszul}

In this section, we review the notion of Koszulness that we use, together with the associated Koszul complexes. Throughout the section, the base ring $\kk$ is a field.  The  starting point for the main results of this paper  is provided by  Theorem \ref{thm:kLM_koszul} of this section, which gives the Koszul property of the $\kk$-linearization of the category associated to the lattice of flats of a matroid. 

The material is organized as follows: Sections \ref{subsect:recall_koszul} and \ref{subsect:locallyCM} present preliminaries, culminating in Theorem \ref{thm:kLM_koszul}. Section \ref{subsect:kzcx_kP} serves to introduce the Koszul complex $\kz$ for $\kk \poset$-modules, where $\poset$ is a finite poset. Section \ref{subsect:kz'} introduces the analogous Koszul complex $\kz'$ for $\kk \poset\op$-modules. Finally, Section \ref{subsect:K_Koszul} establishes the third form of Koszul complex that we use;  Section \ref{subsect:K_Koszul} also revisits the previous constructions, based on a universal complex $\K$.

\subsection{Recollections on Koszul duality for algebras}
\label{subsect:recall_koszul}

At first, we base our constructions on the more familiar case of Koszul duality for algebras.  We use \cite{MR2177131} as our reference, following the conventions there. Thus, the algebra $A$ considered below is understood to be  $\nat$-graded of finite type, with $A_0 =\kk$.

The algebra $A$ is {\em Koszul} if it is quadratic with quadratic dual (denoted $A^!$) and such that  $\ext^* _A (\kk , \kk) \cong A^!$ (see \cite[Definition 1, Chapter 2]{MR2177131}). In particular, $\ext^*_A (\kk, \kk)$ is quadratic, generated by $\ext^1_ A (\kk, \kk)$, with $A^!_1 \cong A_1^\sharp$.

\begin{rem}
The algebra $A$ is Koszul if and only if $A\op$ is Koszul; the quadratic duals are related in the obvious way, namely $(A\op)^! \cong (A\op)^!$.
\end{rem}

If $A$ is Koszul, then the Koszul complex $K_\bullet (A)$ (respectively $K_\bullet(A\op)$) gives a free graded resolution of $\kk$ as a left (respectively right) $A$-module (see \cite[Chapter 2, Section 3]{MR2177131}). Thus, for $M$ a left $A$-module, one has the complex $K_\bullet (A\op) \otimes_A M$ that has homology  isomorphic to $\tor_*^A (\kk, M)$ (also equipped with an internal grading). This complex has the form:
\begin{eqnarray}
\label{eqn:Kz_cx}
\ldots 
\rightarrow
(A_3^!)^\sharp \otimes M 
\rightarrow 
(A_2^!)^\sharp \otimes M 
\rightarrow 
(A_1^!)^\sharp \otimes M 
\rightarrow 
M
\rightarrow 
0,
\end{eqnarray}
where $\otimes$ is taken over $\kk$, and $^\sharp$ denotes vector space duality. The differential is  the  Koszul differential; this is given by inner multiplication by the image of $1$ under $\kk \rightarrow A_1^! \otimes A_1$ given by the coevaluation map, using the identification $A^!_1 := A_1^\sharp$.

\begin{rem}
If $M$ is flat (for example projective) as an $A$-module, then the complex (\ref{eqn:Kz_cx}) is exact.
\end{rem}

\subsection{The case of a locally Cohen-Macaulay poset}
\label{subsect:locallyCM}

Let $\poset$ be a finite poset and write $A_\kk \poset$ for its incidence algebra over the field $\kk$. 

\begin{rem}
\ 
\begin{enumerate}
\item
Recall from Remark \ref{rem:equivalent_functors_poset} that $A_\kk \poset$  identifies with the opposite of the category algebra of $\kk \poset$. Hence the category of right $A_\kk \poset$-modules is equivalent to that of $\kk \poset$-modules.
\item 
Whereas $A_\kk \poset$ is considered as an algebra over $\kk$, we treat the $\kk$-linear category $\kk \poset$ as being defined over $\kk \poset_\delta$ (using the notation introduced in Section \ref{subsect:functors_on_poset}).
\end{enumerate}
\end{rem}

In \cite{MR1338684}, Polo showed that $A_\kk \poset$ is Koszul if and only if every open interval of $\poset$ is Cohen-Macaulay over $\kk$; a related result was obtained independently by Woodcock \cite{MR1644229}. Here we shall interpret the Koszulness of $A_\kk \poset$ as the equivalent assertion that $\kk \poset$ is a Koszul $\kk$-linear category over $\kk \poset_\delta$. 

\begin{nota}
\label{nota:dxy}
For $x, y \in \poset$ with $x \leq  y$, write $d (x,y)$ for the largest integer $n \geq 0$ such that there exists a chain $x= x_0 < x_1 < \ldots < x_n =y$ in $\poset$ (if $x=y$, $d(x,y)=0$).
\end{nota}

\begin{defn}
\label{defn:Sx}
For $x \in \poset$, let $S_x$ be the simple $\kk\poset$-module that is supported on $x$ with value $\kk$.
\end{defn}

Koszulness is equivalent to the property that, for all $x, y \in \poset$:
$$
\ext^n _{\kk \poset} (S_x, S_y)
= 0 
\mbox{ unless $x\leq y$ and $n=d(x,y)$.}
$$

When $d(x,y)\geq 2$ and $x<y$, Polo identifies $\ext^{d(x,y)} _{\kk \poset}(S_x,S_y)$ as $\tilde{H}^{d(x,y) -2}(\Delta ]x,y[; \kk)$, using the reduced cohomology with $\kk$-coefficients of the simplicial complex $\Delta ]x,y[$ associated with the open interval $]x,y[$. 

\begin{rem}
\label{rem:quadratic_dual_poset}
The quadratic dual $\kk$-linear category $\kpd$ over $\kk \poset_\delta$ has the same objects as $\kk \poset$ and 
$$
\kpd (y,x):= 
\hom_{\kpd} (y, x) = \ext^{d(x,y)} _{\kk \poset} (S_x, S_y).
$$
The variance here is dictated by the fact that, in degree one, quadratic duality encodes the isomorphism $\ext^1_{\kk \poset} (S_x , S_y) \cong \kk \poset (x,y)^\sharp$ when $x<y$ and $d(x,y)=1$. In particular, we have the identification 
$$
\kpd (y,x) = \kk \poset (x,y)^\sharp \mbox{\  \  if $d(x,y)=1$.} 
$$
\end{rem}

For current purposes, the key examples are provided by matroids, by the following:

\begin{thm}
\label{thm:kLM_koszul}
For $\calm$ a matroid and $\kk$ a field, the $\kk$-linear category $\kk \flats\calm$ associated to the poset of flats $\flats \calm$ is Koszul.
\end{thm}

\begin{proof}
This follows from the main result of \cite{MR1338684} by using Theorem \ref{thm:shellable}, as follows. 

The poset $\flats \calm$ is a geometric lattice and  any interval of a geometric lattice is a geometric lattice (see \cite[Section 1.7]{MR4972559}). Moreover, by \cite[Theorem  1.7.5]{MR4972559} a lattice $\flats$ is geometric if and only if it is the lattice of flats of a matroid. Thus, we can identify any subinterval of $\flats \calm$ as the lattice of flats of a matroid. 

Thus Theorem  \ref{thm:shellable} gives that the order complex of  any open subinterval of $\flats \calm$ is shellable, and hence is Cohen-Macaulay. The result thus follows from Polo's criterion.
\end{proof}

\begin{rem}
The significance of such Koszul properties is well-established. See  \cite{MR4365944}, for example.
\end{rem}
\subsection{The Koszul complex for $\kk \poset$-modules}
\label{subsect:kzcx_kP}

In this section, we give a direct presentation of the Koszul complex associated to a $\kk\poset$-module, based upon the construction for algebras reviewed in Section \ref{subsect:recall_koszul}. An alternative approach is given in Section \ref{subsect:K_Koszul} using the complex $\K$ introduced there; the latter approach is better suited for understanding the adjunctions that enter into play when considering Koszul duality.

For $F$ a $\kk \poset$-module, the appropriate interpretation of the complex (\ref{eqn:Kz_cx}) is the  following Koszul complex, stated  for a chosen $y \in \poset$:
\begin{eqnarray}
\label{eqn:Kz_cx_F}
\ldots 
\rightarrow 
\bigoplus_{\substack{x_2<y \\ d (x_2,y) =2}}
\kpd (y,x_2)^\sharp 
\otimes F (x_2) 
\rightarrow 
\bigoplus_{\substack{x_1<y \\ d (x_1,y) =1}}
\kpd (y,x_1)^\sharp
 \otimes F (x_1) 
\rightarrow 
F (y),
\end{eqnarray}
where $F(y)$ is placed in homological degree zero.

\begin{nota}
Write $\kz (F)(y)$ for the Koszul complex (\ref{eqn:Kz_cx_F}), depending on the chosen $y$.
\end{nota}

\begin{rem}
\label{rem:naturality_kp!}
The association $y \mapsto \kz F(y)$ is natural with respect to $y$ in $(\kk\poset)^!$, i.e., $\kz$ is a $\kk$-linear functor from $\kpd$ to complexes of $\kk$-vector spaces. (Note that the action shifts the homological degree.) The functor $\kz$ is exact.
\end{rem}

\begin{lem}
\label{lem:homology_kz}
For $F$ a $\kk \poset$-module and $y \in \poset$, the homology of the Koszul complex $\kz (F)(y)$  in homological degree zero is naturally isomorphic to $(H_0 F) (y)$.
\end{lem}

\begin{proof}
The tail of the complex (corresponding to homological degrees $1$ and $0$) can be rewritten as 
$$
\bigoplus_{\substack{x_1<y \\ d (x_1,y) =1}}
\kk \poset (x_1, y) \otimes F (x_1) 
\rightarrow 
F (y)
$$
and the cokernel of this is naturally isomorphic to $(H_0 F)(y)$.
\end{proof}

The hypothesis that $\kk \poset$ is Koszul implies the following  extension to higher homological degree, using the functor homology  introduced in Definition \ref{defn:functor-homology}:

\begin{prop}
\label{prop:Kz-complex-homology}
Suppose that $\kk\poset$ is a Koszul $\kk$-linear category over $\kk \poset_\delta$. For $F$ a $\kk\poset$-module, the homology of the Koszul complex $\kz (F) (y)$ is naturally isomorphic to 
$(H_* F) (y)$.

Hence, the functor $F$ is projective if and only if the Koszul complex $\kz (F)$ has homology that is concentrated in homological degree zero, where it coincides with $H_0F$.
\end{prop}

\begin{proof}
The first statement is a standard consequence of the Koszul hypothesis. The final statement is proved as for Proposition \ref{prop:criterion_projective}.
\end{proof}

\begin{rem}
The naturality of Remark \ref{rem:naturality_kp!} can be interpreted on $y \mapsto H_* F(y)$ as a form of cap product. In particular, it shifts homological degree. Thus, if $F$ is projective, the action of non-identity morphisms  is necessarily zero, since $H_* F(y)$ is concentrated in homological degree zero for all $y$.
\end{rem}

\begin{exam}
\label{exam:kzPx}
For an object $x$, we have the projective $P_x = \kk \poset (x, -)$; thus we can form the complex $\kz P_x$
 with values in $\kpd$-modules. By Example \ref{exam:H_0P_x}, $H_0 P_x$ is supported on $x$ with value $\kk$. 
If $\kk \poset$ is Koszul, Proposition \ref{prop:Kz-complex-homology} gives that  $\kz P_x (y)$ has zero homology unless $y=x$, when the complex reduces to  $\kk$ in homological degree zero. 

The complex $\kz P_x (y)$ for $x \leq y$ with $d(x,y)=n$ has the form:
$$
\kpd (y,x)^\sharp 
\rightarrow 
\bigoplus_{\substack{x <x_{n-1}<y \\ d (x_{n-1},y) =n-1}}
\kpd (y,x_{n-1})^\sharp 
\rightarrow 
\ldots  
\rightarrow 
\bigoplus_{\substack{x < x_2<y \\ d (x_2,y) =2}}
\kpd (y,x_2)^\sharp 
\rightarrow 
\bigoplus_{\substack{x <x_1<y \\ d (x_1,y) =1}}
\kpd (y,x_1)^\sharp
\rightarrow 
\kk.
$$

This allows us to give a recursive description of the dimension function defined by 
$
\mathsf{f} (x,y) := \dim \kpd (y, x).
$
This is determined by 
\begin{eqnarray*}
\mathsf{f} (x,x) &=& 1  \mbox{ for all $x$} \\
\mathsf{f}(u,v) &=& 0 \mbox{ if $u \not \leq v$}\\ 
\sum_{u \leq y \leq v}(-1)^{d(u,y)} \mathsf{f} (y,v) &=&0 .
\end{eqnarray*}
For instance, if $u \leq v$, for $d(u,v)=1$, this give $\mathsf{f} (u,v)=1$. For $d(u,v)=2$, we have 
$$
\mathsf{f} (u,v) = |\{ y \mid u < y <v \}| -1.
$$
\end{exam}

\subsection{The Koszul complex for $\kk \poset\op$-modules}
\label{subsect:kz'}

There is a `dual' construction for functors $G: \poset\op \rightarrow \kk \dash\modules$, aka. $\kk \poset\op$-modules:

\begin{defn}
\label{defn:kz'}
For a $\kk \poset\op$-module $G$, the Koszul complex $\kz' (G)$ evaluated on $y \in \poset$ is 
$$
G (y)
\rightarrow 
\bigoplus_{\substack{x_1<y \\ d (x_1,y) =1}}
\kpd (y,x_1) 
\otimes G (x_1) 
\rightarrow 
\bigoplus_{\substack{x_2<y \\ d (x_2,y) =2}}
\kpd (y,x_2)
\otimes G (x_2) 
\rightarrow 
\ldots 
,
$$
equipped with  the Koszul differential. Here, $G(y)$ is placed in cohomological degree $0$, so that the term in cohomological degree $n$ is $\bigoplus_{\substack{x_n\leq y \\ d (x_n,y) =n}}
\kpd (y,x_n) \otimes G (x_n)$. 
\end{defn}

\begin{defn}
\label{defn:S'}
Let $S'_y$ be the simple $\kk \poset\op$-module supported on $y$ with value $\kk$. 
\end{defn}

We have the following counterpart to Proposition \ref{prop:Kz-complex-homology}:

\begin{prop}
\label{prop:cohom_kz'G}
Suppose that $\kk\poset$ is a Koszul $\kk$-linear category over $\kk \poset_\delta$. For $G$ a $\kk\poset\op$-module, the cohomology of $\kz'(G) (y)$ is naturally isomorphic to 
$\ext^*_{\kk \poset\op} (S'_y, G)$. 
\end{prop}

\begin{rem}
We can consider the functor $y \mapsto \hom_{\kk \poset} (S'_y, G)$ as being `invariants'; this could be written $H^0 G$, by analogy with the definition of $H_0F$ above. The $\ext$ groups in the statement of Proposition \ref{prop:cohom_kz'G} can then be interpreted as `functor cohomology', i.e., the right derived functors of $H^0$.
\end{rem}

The Yoneda composition product gives an action of $\ext^*_{\kk \poset \op} (S'_{\bullet_1}, S'_{\bullet_2})$ on the groups $\ext^*_{\kk \poset\op} (S'_\bullet, G)$. This action shifts cohomological degree.

For any $y$ and $z$ in $\poset$, there is a natural isomorphism induced by vector space duality:
$$
\ext^*_{\kk \poset \op} (S'_{y}, S'_{z})
\cong 
\ext^*_{\kk \poset}(S_z, S_y).
$$
In cohomological degree $d(y,z)$, the right hand side identifies as $\kpd (y,z)$.

Using these identifications, we have the following analogue of Remark \ref{rem:naturality_kp!}:

\begin{prop}
\label{prop:naturality_kz'}
The functor on $\kk \poset\op$-modules, $G \mapsto \kz' G$, is exact and  takes values in complexes of right $\kpd$-modules.

Suppose that $\kk \poset$ is Koszul. Then, in cohomology, the right $\kpd$-action
$$
\ext^*_{\kk \poset\op} (S'_z, G) 
\otimes \kpd (y,z) 
\rightarrow 
\ext^{*+d (y,z)}_{\kk \poset\op} (S'_y, G)
$$
 corresponds to  the Yoneda composition product.
\end{prop}

\subsection{Reinterpreting the Koszul complexes}
\label{subsect:K_Koszul}

In this section, we suppose that the finite poset $\poset$ is bounded (in particular, with  minimal element $\hat{0}$)  and pure, so that it has a  `rank function'.  These hypotheses are satisfied if $\kk \poset$ is Koszul over $\kk \poset_\delta$.

\begin{defn}
\label{defn:K}
Let $\K$ be the complex 
$$
(z, y ) \mapsto \bigoplus_x \kk\poset (x,y)  \otimes  \kpd (z, x ),
$$
considered as a complex in $(\kpd)\op \otimes \kk \poset $-modules, where the grading is provided by the rank of $x$,  and the differential is the Koszul differential. 
\end{defn}

\begin{rem}
The underlying object of $\K (z,y)$ can be written as $\kk \poset (-,y) \otimes _{\kk \poset_\delta} \kpd (z,-)$; thus, globally we have the underlying object
$$
\K = \kk \poset \otimes _{\kk \poset_\delta} \kpd.
$$
\end{rem}

If $G$ is a $\kk\poset\op$-module, we can form the complex $G \otimes_{\kk \poset} \K \cong G \otimes_{\kk \poset_\delta} \kpd$, which has underlying functor
$$
z \mapsto \bigoplus_ x G (x) \otimes \kpd (z,x).
$$
This is a complex of $(\kpd)\op$-modules.  After choosing the appropriate grading, it identifies as the Koszul complex $\kz' G (z)$.

\begin{exam}
Taking $G$ to be $\kk \poset(-, y)$, this construction simply returns $\K$ evaluated on $y$. Thus, we could have defined $\K$ to be $\kz' \kk \poset (-,-)$.
\end{exam}

\begin{exam}
\label{exam:Hom_K_kz_F}
For $F$ a $\kk\poset$-module, we can form the complex $\hom_{\kk \poset} (\K, F)$. This has underlying object 
$$
\bigoplus_x \kpd (-, x) ^\sharp \otimes F(x) = (\kpd)^\sharp \otimes_{\kk \poset _\delta} F.
$$
Graded appropriately, it identifies as $\kz F$; it is a complex of $(\kpd)\op$-modules.
\end{exam}

We can apply our functors to complexes (using total complexes of double complexes, as usual, to recover complexes). Thus we have the functor $- \otimes_{\kk \poset} \K$ from complexes of $\kk\poset\op$-modules to complexes of  $(\kpd)\op$-modules and  the usual tensor-hom adjunction gives
\begin{eqnarray}
\label{eqn:K-adjunction}
- \otimes _{\kk\poset} \K 
\dashv
\hom_{(\kpd)\op} (\K, -).
\end{eqnarray}
Here, $
\hom_{(\kpd)\op} (\K, -)$ is a functor from complexes of $(\kpd)\op$-modules to complexes of $\kk \poset\op$-modules. These functors are both exact and thus induce an adjunction between the appropriate derived categories (without needing to be derived).

\begin{exam}
\label{exam:hom_K_Koszul_complex}
Restricting $\hom_{(\kpd)\op} (\K , -)$ to the category of $(\kpd)\op$-modules gives a Koszul complex, analogous to that of Example \ref{exam:Hom_K_kz_F}. If $\G$ is a $(\kpd)\op$-module, evaluated on $y$, the underlying object of $\hom_{(\kpd)\op} (\K , \G)$ is 
$
\bigoplus_x \kk \poset  (x,y)^\sharp  \otimes \G (x)
$, 
with grading induced by the rank of $x$, and Koszul differential. Since $\kk\poset (x, y)$ is zero unless $x \leq y$, when it is $\kk$, the Koszul complex has the simple form:
$$
\G (\hat{0}) 
\rightarrow 
\bigoplus_{\substack{0 \leq x_1 \leq y \\
\rk x_1=1 }}
\G(x_1)
\rightarrow 	
\bigoplus_{\substack{0 \leq x_2 \leq y \\
\rk x_2=2 }}
\G(x_2)
\rightarrow 
\ldots 
\rightarrow 
\G(y).
$$
Here it is natural to grade cohomologically, placing $\G(\hat{0})$ in cohomological degree zero.

Clearly, the complex $\hom_{(\kpd)\op} (\K , \G)(y)$  only depends on the restriction of $\G$ to $\kk \poset _{\leq y}\op$. 
\end{exam}

\begin{rem}
\label{rem:adjunction_unit_koszul}
When $\kk \poset$ is Koszul over $\kk  \poset_\delta$, the unit of the adjunction (\ref{eqn:K-adjunction})
$$
\mathrm{Id}
\rightarrow 
\hom_{(\kpd)\op} (\K, - \otimes _{\kk \poset} \K  )
$$
is an equivalence when evaluated on objects satisfying suitable finiteness hypotheses. 

Indeed,  the Koszul property is equivalent to 
$$
S'_x \rightarrow \hom_{(\kpd)\op} (\K, S'_x \otimes _{\kk \poset} \K  )
$$
being an equivalence for each $x$ in $\poset$. Here, $S'_x \otimes _{\kk \poset} \K$ identifies as the projective functor $(\kpd) (-,x)$ (with trivial differential), so the codomain can be seen to have the form of a classical Koszul complex. 

Then, if $G$ is a $\kk \poset \op$-module of finite length, a dévissage argument yields the weak equivalence
$$
G \stackrel{\simeq}{\rightarrow} \hom_{(\kpd)\op} (\K, G \otimes _{\kk \poset} \K  ).
$$
\end{rem}

\section{The Stanley-Reisner functor}
\label{sect:sr_functor}

This section serves to introduce the Stanley-Reisner functor $F_\calm$ associated to a matroid $\calm$, together with its dual, $F'_\calm$, establishing basic properties of these. A key result is Corollary \ref{cor:SR_free}, which establishes the projectivity property that is the root of the acyclicity of all the Koszul complexes that interest us here.

We fix $\calm$ a matroid on $X$ and also consider the dual matroid $\calm^\perp$.
Take $\kk$ to be a commutative, unital ring, later on requiring it to be a field.

\subsection{Preliminaries}

Take $X$ to be a finite set. For $x \in X$, we may consider $x$ as an element of $M(X)$ (the free monoid on $X$) and (via Lemma \ref{lem:free_X}), as an element of $S^1 (\kk X)$, by using the canonical basis of $\kk X$.

We have the following elementary observation concerning the behaviour of the monomials introduced in Notation \ref{nota:x}: 

\begin{lem}
For  $Z \subseteq Y \subseteq X$, there is an equality $ \x^Z \x ^{Y\backslash Z} = \x^Y$ in $M(X)$:
\end{lem}

We can form the following ideals (aka. modules), either in $M(X)$ or in $S^* (\kk X)$:  
  
\begin{nota}
\label{nota:ideals}
For $Y \subset X$, write $(\x^Y) \subset M(X)$ for the sub $M(X)$-module generated by $\x^Y$ and $\langle \x^Y \rangle$ for the ideal of $S^* (\kk X)$ generated by $\x^Y$. These inherit their $\nat$-grading from $M(X)$ (respectively $S^* (\kk X)$).
\end{nota}

We will use the standard operation of suspension (shifting degrees):

\begin{nota}
\label{nota:susp}
Suppose that $M$ is a $\zed$-graded object in some category and $d\in \zed$; the shift $\Sigma^d M$ is the $\zed$-graded object defined by $(\Sigma^d M) ^t = M^{t-d}$.
\end{nota}

Extending Lemma \ref{lem:free_X}, we have:

\begin{lem}
\label{lem:free_X_ideals}
For $Y \subset X$, the following statements holds:
\begin{enumerate}
\item 
the ideal $\langle \x^Y \rangle \subset S^* (\kk X)$ identifies with $\kk (\x^Y) \subset \kk M(X) \cong S^* (\kk X)$; 
\item 
there are identifications $(\x^Y)\cong \Sigma^{|Y|} M(X)$ as $M(X)$-modules and $\langle \x^Y \rangle \cong \Sigma^{|Y|} S^* (\kk X)$ as $S^* (\kk X)$-modules.
\end{enumerate}
\end{lem} 
 
\begin{proof}
The first statement is an immediate consequence of Lemma \ref{lem:free_X} and the definitions. The second follows from the fact that $M(X)$ has cancellation.
\end{proof}
 
Again using that $M(X)$ has cancellation, we have:

\begin{lem}
\label{lem:use_cancellation}
Suppose that $Z_1 , Z_2 \subseteq W \subseteq X$ and consider elements $\phi_1 , \phi_2 \in M(X)$ such that 
$
\phi_1 \x^{W\backslash Z_1} = \phi_2 \x^{W\backslash Z_2}.
 $
 Then there exists a unique $\psi\in M(X)$ such that 
\begin{eqnarray*}
\phi_1 &=& \x^{Z_1 \backslash (Z_1 \cap Z_2) } \psi\\
\phi_2 &=& \x^{Z_2 \backslash (Z_2 \cap Z_2) } \psi .
\end{eqnarray*}
\end{lem}

\begin{proof}
We have the equalities $\x^{W \backslash Z_1} = \x ^{W\backslash (Z_1 \cup Z_2)} \x^{Z_2 \backslash (Z_1 \cap Z_2)}$ and $\x^{W\backslash Z_2} = \x ^{W\backslash (Z_1 \cup Z_2)} \x^{Z_1 \backslash (Z_1 \cap Z_2)}$. Using cancellation, this gives 
$
\phi_1 \x^{Z_2 \backslash (Z_1 \cap Z_2)} = \phi_2 \x^{Z_1 \backslash (Z_1 \cap Z_2)}.
 $ 
Since $Z_2 \backslash (Z_1 \cap Z_2) $ and $Z_1 \backslash (Z_1 \cap Z_2)$ are disjoint, the result follows by cancellation.
\end{proof}

\subsection{The Stanley-Reisner functor of a matroid}
 
The construction of the Stanley-Reisner ring $\kk [\calm]$ (as reviewed in Section \ref{subsect:SR_ring})  generalizes to give what we term the Stanley-Reisner functor, working with graded $S^* (\kk X)$-modules. The construction can first be carried out at the level of $\nat$-graded $M(X)$-modules.

\begin{defn}
\label{defn:sr_functor_MX}
For $\calm$ a matroid on $X$, let $\ff_\calm$ be the functor from $\flats \calm^\perp$ to $\nat$-graded $M(X)$-modules
 defined on objects by $\ff_\calm (\sigma) = (\x^{X\backslash \sigma}) \subset M(X)$ and, for $\sigma \subset \tau$, $\ff_\calm (\sigma) \rightarrow \ff_\calm (\tau) $ is the natural inclusion $(\x^{X\backslash\sigma}) \subset (\x^{X \backslash \tau})$.
\end{defn}

\begin{rem}
\ 
\begin{enumerate}
\item 
Forgetting the $M(X)$-module structure,  one has the  underlying functor
$
\ff_\calm : \flats \calm^\perp \rightarrow \sets ^\nat.
$
\item
The structure morphism can  be identified in terms of  the isomorphisms $\ff_\calm (\sigma) \cong \Sigma^{|X \backslash \sigma|} M(X)$ and $\ff_\calm (\tau) \cong \Sigma^{|X \backslash \tau|} M(X)$ (see Lemma \ref{lem:free_X_ideals})  as the morphism of $M(X)$-modules:
$$
\Sigma^{|X \backslash \sigma|} M(X)
\stackrel{\times \x^{\tau \backslash \sigma} }{\rightarrow}
\Sigma^{|X \backslash \tau|} M(X).
$$
\end{enumerate}
\end{rem}

\begin{defn}
\label{defn:sr_functor}
For $\calm$ a matroid on $X$, the Stanley-Reisner functor $F_\calm : \flats \calm^\perp \rightarrow S^* (\kk X)\dash\modules$ is the 
$\kk$-linearization $\kk \ff_\calm$. Explicitly, this is   given on objects by 
$$
\sigma \mapsto \langle \x^{X \backslash \sigma} \rangle \subset  S^* (\kk X)
$$
and, for an inclusion $\sigma \subseteq \tau$ in $\flats \calm ^\perp$, $F_\calm (\sigma)\rightarrow F_\calm (\tau)$ is the inclusion of $S^* (\kk X)$-modules
$
\langle \x^{X \backslash \sigma} \rangle \subset \langle \x^{X \backslash \tau} \rangle.
$
\end{defn} 
 
\begin{rem}
The matroid structure of $\calm$ has only been used so as to define the lattice of flats of $\calm^\perp$.

Indeed, for any simplicial complex $(X, \Delta)$, we can define a functor on the poset of subsets of $X$ generalizing the above. In the case of $\calm$ and its underlying simplicial complex, the functor $F_\calm$ is then obtained by restricting to the closed subsets of $X$ for the matroid  $\calm^\perp$.
 \end{rem}

The relationship between the functor $F_\calm$ and the constant functor with value $S^* (\kk X)$ is made precise by the following:

\begin{prop}
\label{prop:inj_env_FM}
Suppose that $\kk$ is a field. The injective envelope of $F_\calm$, considered as a functor to $\nat$-graded $\kk$-vector spaces, is the constant functor $S^* (\kk X)$. Moreover, the canonical inclusion
$
F_\calm \hookrightarrow S^* (\kk X)
 $
is a natural transformation of functors with values in $S^* (\kk X)$-modules. 
\end{prop}

\begin{proof}
Using Lemma \ref{lem:inj_env_G} (paying attention to variance), the first statement follows by showing that the socle of $F_\calm$ is supported on $X$ with value $S^* (\kk X)$, since the injective $I^X$ is the constant functor with value $\kk$, by Example \ref{exam:injectives_projectives}. 

This identification of the socle follows from the fact that, for $\sigma \leq \tau$, the structure morphism 
$F_\calm (\sigma) \rightarrow F_\calm (\tau)$ is injective. Thus, the socle must be supported on the maximal object, $X$. Moreover, $F_\calm (X)$ lies in the socle.

That the canonical inclusion corresponds to a natural transformation of functors with values in $S^* (\kk X)$-modules is clear, since, evaluated on $\sigma$, this corresponds to the inclusion $F_\calm (\sigma) \hookrightarrow F_\calm (X)$ of $S^* (\kk X)$-modules.
\end{proof}

We now turn to projectivity. For any poset $\poset$ and $x \in \poset$, we have the corepresentable functor $\hom_\poset (x, -) : \poset \rightarrow \sets$ with values in sets. We apply this  taking $\poset$ to be $\flats \calm^\perp$; we have the following `non-linear' counterpart of Lemma \ref{lem:projective_cover}:

\begin{lem}
\label{lem:ff_generation}
Let  $\ff$ be a functor from $\flats \calm^\perp$ to $\sets$ that takes values in finite sets. For  $\sigma$ a flat of $\calm^\perp$, let $\vv_\sigma$ be the finite set given by the complement of the image of 
$$
\coprod_{\tau \subsetneq \sigma} \ff (\tau) \times \hom_{\flats \calm^\perp} (\tau, \sigma)
\rightarrow 
\ff (\sigma), 
$$
where the maps are given by evaluation. Then there is a surjection 
\begin{eqnarray}
\label{eqn:vv}
\coprod_{\sigma \in \flats \calm^\perp} \vv_\sigma \times \hom_{\flats \calm^\perp} (\sigma , -) 
\twoheadrightarrow \ff
\end{eqnarray}
and $\{ \vv_\sigma \mid \sigma \in \flats \calm^\perp \}$ yields a minimal set of generators of $\ff$.
\end{lem}

\begin{defn}
\label{defn:freely-generated}
We say that the  functor $\ff : \flats \calm^\perp \rightarrow \sets$  is freely generated if (\ref{eqn:vv}) is an isomorphism.
\end{defn}

\begin{nota}
\label{nota:I_X,sigma}
For $\sigma \in \flats \calm ^\perp$, let $I_{X,\sigma} \subset (\x^{X \backslash \sigma})$ denote the  sub $M(X)$-module given by 
$$
I_{X, \sigma}:= \bigcup_{Z \subsetneq \sigma} (\x^{X\backslash Z})
$$ 
where $Z$ runs over the set of hyperplanes $Z $ in $\calm^\perp |_\sigma$. 
This inherits its $\nat$-grading from $M(X)$.
\end{nota}

\begin{prop}
\label{prop:f_free}
The functor $\ff_\calm : \flats \calm^\perp \rightarrow \sets ^\nat$ is freely generated by the graded sets 
$
\mathfrak{v}_\sigma := (\x^{X \backslash \sigma})  \backslash I_{X, \sigma},
 $
for $\sigma \in \flats \calm^\perp$.
\end{prop}

\begin{proof}
It is clear that the sets $\mathfrak{v}_\sigma$ defined in the statement correspond to those of Lemma \ref{lem:ff_generation}, hence these generate. 
The fact that they generate {\em freely} is equivalent to the assertion that, for any flat $\sigma$, there is a  decomposition:
$$
(\x^{ X \backslash \sigma}) = \coprod_{\tau \subseteq \sigma} \mathfrak{v}_\tau
$$
indexed by sub flats $\tau$ of $\sigma$. 

We require to prove that the sets in $\{ \mathfrak{v}_\tau \mid \tau \subseteq \sigma\}$ are pairwise disjoint.  This follows from an analysis of $(\x^{X \backslash \tau}) \cap (\x^{X \backslash \tau'})$, for $\tau \neq \tau'$.  Lemma \ref{lem:use_cancellation} implies that this intersection is $(\x^{X \backslash (\tau \cap \tau')})$, which is contained in both $I_{X, \tau}$ and in $I_{X , \tau'}$. This implies that $\mathfrak{v}_{\tau}$ and $\mathfrak{v}_{\tau'}$ are disjoint, as required. 
\end{proof}

\begin{cor}
\label{cor:SR_free}
The Stanley-Reisner functor $
F_\calm : \flats \calm^\perp \rightarrow \kk\dash\modules ^\nat
$  (i.e., considered as taking values in graded $\kk$-modules)  
 is projective. 
\end{cor}

\begin{proof}
On passage to the $\kk$-linearization, Proposition  \ref{prop:f_free} yields the isomorphism of functors to graded $\kk$-modules:
$$
F_\calm \cong \bigoplus _{\sigma \in \flats \calm^\perp} \kk \mathfrak{v}_\sigma
\otimes 
\kk \hom_{\flats\calm^\perp} (\sigma, -).
$$
The functors $\kk \hom_{\flats\calm^\perp} (\sigma, -)$ are projective (see Section \ref{subsect:functors_on_poset}),  whence the result.
\end{proof}

We also have the following partial result on $H_0 F_\calm$ (further information is given in Corollary \ref{cor:H_0_F_calm}).

\begin{prop}
\label{prop:H_O_F_calm}
Let $\calm$ be a matroid on $X$.
Applying $H_0$ to $F_\calm$ yields a functor 
$$
H_0 F_\calm : \flats \calm^\perp \rightarrow S^* (\kk X)\dash \modules. 
$$
Evaluating on $X$, there is an isomorphism of $S^* (\kk X)$-modules 
$
H_0 F_\calm (X) \cong \kk [\calm],
$
using the underlying $S^*(\kk X)$-module for the right hand side.
\end{prop}

\begin{proof}
The first statement is clear. The identification of $H_0 F_\calm (X)$ uses Proposition \ref{prop:circuit_hyperplane} in conjunction with Remark \ref{rem:stanley-reisner_ring} (\ref{item:circuits_IDelta}).
\end{proof}

\begin{rem}
Corollary \ref{cor:SR_free} shows that $F_\calm$ has two different `freeness' properties:
\begin{enumerate}
\item 
it takes values in finitely-generated free graded $S^* (\kk X)$-modules;  
\item 
forgetting the $S^* (\kk X)$-module structure, it is free as a functor on $\flats \calm^\perp$ with values in $\nat$-graded $\kk$-modules. 
\end{enumerate}
In general, it is not `free' when considering both structures at once. 
\end{rem}

\subsection{Restriction}
\label{subsect:restrict_FM}

For a flat $Y \subset X$ in $\calm^\perp$, we have the restricted matroid $\calm^\perp|_Y$. The dual $(\calm^\perp |_Y) ^\perp$ is the contraction $\calm /Y$ (see Definition \ref{defn:contraction}). 

By Lemma \ref{lem:restrict_flats}, the lattice $\flats (\calm^\perp |_Y)$ identifies as the sublattice $(\flats \calm^\perp)_{\leq Y}$. We  consider the restriction of $F_\calm$ to  
 $\flats (\calm^\perp |_Y) = (\flats \calm^\perp)_{\leq Y}$. We also have the functor 
$$
F_{\calm/Y} : \flats (\calm^\perp |_Y) = \flats (\calm/Y)^\perp \rightarrow S^* (\kk Y)\dash\modules
$$
and the inclusion $Y \subseteq X$ induces the inclusion of $\nat$-graded $\kk$-algebras $S^* (\kk Y) \hookrightarrow S^* (\kk X)$.

These are related by the following, which follows directly from the definitions:

\begin{prop}
\label{prop:restrict_SR}
For a flat $Y \subset X$ in $\calm^\perp$, there is a natural isomorphism of functors from $\flats (\calm/Y)^\perp $ to $S^* (\kk X)$-modules:
\begin{eqnarray*}
F_\calm|_{ \flats (\calm/Y)^\perp} 
&\cong &
 F_{\calm/Y}\otimes_{S^* (\kk Y)} \langle \x^{X\backslash Y} \rangle \\
 &\cong & 
\Sigma ^{|X\backslash Y|} F_{\calm/Y}\otimes_{S^* (\kk Y)} S^* (\kk X).
\end{eqnarray*}
\end{prop}

This allows us to provide the following complement (and corollary) to Proposition \ref{prop:H_O_F_calm}:

\begin{cor}
\label{cor:H_0_F_calm}
For a flat $Y \subset X$ in $\calm^\perp$, there is a natural isomorphism of $S^* (\kk X)$-modules:
\begin{eqnarray*}
H_0 F_\calm (Y) 
&\cong &
 \kk [\calm /Y] \otimes _{S^* (\kk Y)} \langle \x^{X \backslash Y} \rangle.
\\
&\cong &
\Sigma^{|X \backslash Y|} 
\kk [\calm /Y] \otimes _{S^* (\kk Y)}S^* (\kk X).
\end{eqnarray*}
\end{cor}

\subsection{The quotient by a homogeneous system of parameters}
 In this section, we suppose that $\kk$ is a field. By Theorem \ref{thm:k[calm]_properties}, $\kk [\calm]$ 
is Cohen-Macaulay of  Krull dimension $d:= \rk \calm$.

Let $\uth := (\theta_1, \ldots, \theta_d)$ be a homogeneous system of parameters for $\kk [\calm]$; 
denote by $\kk [\uth]$ the polynomial ring $\kk [\theta_1, \ldots, \theta_d]$. Thus, the quotient ring $\kk [\calm]/(\theta_1, \ldots , \theta_d) = \kk [\calm] \otimes _{\kk[\uth]} \kk$ is finite-dimensional and $\kk [\calm]$ is free over $\kk [\uth]$ with graded space of generators isomorphic to   $\kk [\calm]/(\theta_1, \ldots , \theta_d)$.
 
By choice of (homogeneous) lifts of the $\uth$ to $S^* (\kk X)$, we may assume that we have a commutative diagram of $\nat$-graded ring morphisms
$$
\xymatrix{
\kk [\uth] 
\ar@{^(->}[r]
\ar@{^(->}[dr]
&
S^* (\kk X)
\ar@{->>}[d]
\\
&
\kk [\calm].
}
$$ 
We take $\kk  [\uth] \hookrightarrow S^* (\kk X)$ as given as part of the structure. 

\begin{nota}
\label{nota:A_uth}
Denote by $A_{\uth} := S^* (\kk X) \otimes _{\kk [\uth] } \kk$  the associated quotient algebra.
\end{nota}

\begin{rem}
If $( \theta_1 , \ldots , \theta_d)$ is a linear system of parameters (i.e., all the elements are of degree one) and $\calm$ has no loops (circuits of cardinal one), there is a canonical lift of the generators $\theta_i$ 
 to $S^* (\kk X)$. In this case, $A_{\uth}$ depends only on the linear subspace $\langle \theta_i \mid 1 \leq i \leq d \rangle$ of $\kk [\calm]$.
\end{rem}

We have the functor $- \otimes _{\kk [\uth]} \kk$ from $S^* (\kk X)$-modules to $A_{\uth}$-modules. Postcomposing with this yields the functor 
$$
F_\calm \otimes_{\kk [\uth]} \kk : \flats \calm^\perp \rightarrow A_{\uth}\dash\modules.
$$
(Forgetting structure, this can be considered as  a functor to graded $\kk$-vector spaces.)

We can identify the indecomposables (i.e., calculate $H_0$) of this functor:

\begin{lem}
\label{lem:H0_quotient_FM}
There is a natural isomorphism of functors from $\flats\calm^\perp$ to $A_{\uth}$-modules:
$$
H_0 (F_\calm \otimes_{\kk [\uth]} \kk ) \cong 
(H_0F_\calm) \otimes_{\kk [\uth]} \kk .
$$
\end{lem} 

\begin{proof}
This follows from the explicit description of $H_0$ and the fact that $-\otimes_{\kk [\uth]} \kk$ is right exact.
\end{proof}

\subsection{The dual Stanley-Reisner functor}
\label{subsect:dual_SR}

Working in $\zed$-graded $S^* (\kk X)$-modules, 
we introduce the following notation for the duality functor:

\begin{nota}
\label{nota:D}
Write $D := \hom_{S^* (\kk X)} (-, S^* (\kk X)) : \big( 
S^* (\kk X) \dash \modules 
\big)\op 
\rightarrow 
S^* (\kk X )\dash \modules $ for the duality functor on graded $S^* (\kk X)$-modules.
\end{nota}

\begin{rem}
\label{rem:D}
The functor $D$ sends finitely-generated free $S^* (\kk X)$-modules to finitely-generated free $S^* (\kk X)$-modules. For example, $D (\Sigma^\ell S^* (\kk X))  = \Sigma^{-\ell} S^* (\kk X).
$ Moreover, for $Y \subseteq X$, the dual of the multiplication map $\Sigma^{|Y|} S^* (\kk X) 
\stackrel{\x^Y}{\rightarrow }S^* (\kk X)$ is $ S^* (\kk X) 
\stackrel{\x^Y}{\rightarrow }\Sigma^{-|Y|}S^* (\kk X)$.
\end{rem}

We  postcompose  $F_\calm$ with  $D$; to describe this, it is useful to suspend by applying the functor $\Sigma^{|X\backslash \smin|}$, where $\smin$ is the minimal element of $\flats \calm^\perp$. This yields the following functor:

\begin{defn}
\label{defn:F'M}
For $\calm$ a matroid, the dual Stanley-Reisner functor 
$$F'_\calm : (\flats \calm^\perp)\op \rightarrow S^* (\kk X)\dash\modules$$
 is the functor given on objects by 
$
\sigma \mapsto \langle \x^{\sigma \backslash \smin}\rangle 
 $
 and, for an inclusion $\sigma \subseteq \tau$ in $\flats \calm ^\perp$, the corresponding morphism of $S^* (\kk X)$-modules is the canonical inclusion 
$
\langle \x^{\tau \backslash \smin} \rangle
\subseteq
\langle \x^{\sigma \backslash \smin} \rangle.
$
\end{defn}

\begin{rem}
Similarly to the case of $F_\calm$, the functor $F'_\calm$ is the $\kk$-linearization of a functor with values in graded $M(X)$-modules.
\end{rem}

To identify the generators of the underlying functor of  $F'_\calm$, we introduce the following subsets of $M(X)$:

\begin{defn}
\label{defn:J_sigma}
For $\sigma$ a flat of $\calm^\perp$ of rank $k$, let $J_\sigma$ denote the (graded) subset of $M(X)$:
$$
J_\sigma := (\x^{\sigma \backslash \smin}) \backslash \bigcup_{\sigma \subsetneq \tau} (\x^{\tau \backslash \smin}) 
$$
where $\tau$ runs over flats of $\calm^\perp$ containing $\sigma$ of rank $k+1$.
\end{defn}

We have a weak counterpart of Corollary \ref{cor:SR_free}, giving the generators of $F'_\calm$:

\begin{prop}
\label{prop:injectivity_F'M}
There is a surjection of functors from $(\flats \calm^\perp) \op$ to $\nat$-graded $\kk$-modules:
$$
\bigoplus_{\sigma \in \flats \calm ^\perp} \kk J_\sigma \otimes \kk \hom_{\flats \calm^\perp} (- , \sigma)
\twoheadrightarrow 
F'_\calm.
$$
\end{prop}

\begin{rem}
Unlike in the case of $F_\calm$, this is not an isomorphism in general. To simplify the notation below, we suppose here that $\smin = \emptyset$ (i.e., $\emptyset$ is closed in $\calm^\perp$).

To illustrate why this is so, consider $(\x^\tau) \cap (\x^{\tau'})$ for hyperplanes $\tau \neq  \tau'$ in $\calm^\perp$. If $\tau \cup \tau' \neq X$, then  $\x^{\tau \cup \tau'}$ lies in the intersection but is not in $(\x^X)$. Thus we cannot form a disjoint decomposition of the sets $(\x^\sigma)$ in terms of the $J_\tau$ in general, unlike in the proof of Proposition \ref{prop:f_free}.
\end{rem}

We have the counterpart of Proposition \ref{prop:inj_env_FM}  for  the injective envelope of $F'_\calm$:

\begin{prop}
\label{prop:inj_env_F'}
The injective envelope of the underlying functor of $F'_\calm$ is the constant functor with value $S^* (\kk X)$. Evaluated on a flat $\sigma$ of $\calm^\perp$, the inclusion is given by
$
\langle \x^{\sigma \backslash \smin} \rangle \subset S^* (\kk X).
 $

Thus, the inclusion $F'_\calm \hookrightarrow S^* (\kk X)$ is a natural transformation of functors with values in $S^* (\kk X)$-modules.
\end{prop}

\begin{proof}
By Lemma \ref{lem:inj_env_G}, we  reduce to understanding $H^0 F'_\calm$. Since the structure morphisms of $F'_\calm$ are injections, it is clear that this is supported on $\smin$, where the value is $F'_\calm (\smin)= S^* (\kk X)$. The injective $I^{\smin}$ identifies as the constant functor with value $\kk$; thus  the injective envelope is as stated. The remaining statements are straightforward verifications.
\end{proof}

\subsection{Restricting the dual functor}

In this short subsection, we give a counterpart of Proposition \ref{prop:restrict_SR}  for $F'_\calm$. Again we consider a flat $Y$ in $\flats \calm^\perp$ and compare the restriction of $F'_\calm$ to $\flats (\calm/Y)^\perp$ with the functor $F'_{\calm/Y}$. Due to the suspension introduced in defining $F'_\calm$ in terms of the dual of $F_\calm$, in this case  a suspension does not appear:

\begin{prop}
\label{prop:restrict_F'M}
For  $Y$  a flat of $\flats \calm^\perp$, there is a natural isomorphism of functors from $(\flats \calm^\perp)\op$ to $S^* (\kk X)$-modules:
$$
F'_\calm|_{ \flats (\calm/Y)^\perp} \cong F'_{\calm/Y} \otimes_{S^* (\kk Y)}S^* (\kk X).
$$
\end{prop}

\section{Koszul resolutions from the Stanley-Reisner functor}
\label{sect:koszul}

In this section, we use the general results of Section \ref{sect:prelim_koszul} to consider Koszul complexes that arise from the Stanley-Reisner functor $F_\calm$ associated to a matroid $\calm$. In particular, we establish Theorem \ref{thm:matroid_kz_cx}, which gives the Stanley-Reisner resolution of the Stanley-Reisner ring $\kk [\calm]$. (Although this could be derived from  results in the literature, the current approach has been presented so as to highlight the key ingredients.) 

We also treat the base change with respect to a linear system of parameters. For the most powerful result, this requires that the equivalent conditions of Theorem \ref{thm:freeness-conditions} be satisfied.

Throughout this section, $\calm$ is a matroid on $X$ and $\kk$ is a field. 

\subsection{The Stanley-Reisner resolution constructed using $F_\calm$}

Recall from Theorem \ref{thm:kLM_koszul} that the $\kk$-linear category associated to the lattice of flats of a matroid is Koszul. This is applied here to the matroid $\calm^\perp$.

For the Koszul complex $\kz (F_\calm) (X)$, we have:

\begin{thm}
\label{thm:matroid_kz_cx}
For $\calm$ a matroid on $X$, the Koszul complex of the underlying $\nat$-graded functor of the Stanley-Reisner functor $F_\calm : \flats \calm^\perp \rightarrow S^* (\kk X)\dash\modules$ yields the minimal free resolution of $\kk [\calm]$ in graded $S^* (\kk X)$-modules:
$$
\ldots 
\rightarrow 
\bigoplus_{\substack{\sigma_2<X \\ \cork_{\calm^\perp} \sigma_2 =2 }}
\klmpd (X,\sigma_2)^\sharp 
\otimes \langle \x^{X \backslash \sigma_2}\rangle
\rightarrow 
\bigoplus_{\substack{\sigma_1<X \\ \cork_{\calm^\perp} \sigma_1 =1 }}
\klmpd (X,\sigma_1)^\sharp 
 \otimes \langle \x^{X \backslash \sigma_1} \rangle
\rightarrow 
S^* (\kk X)
$$
where, in homological degree $n$, the term is:
$$
\bigoplus_{\substack{\sigma_n \leq X \\ \cork_{\calm^\perp} \sigma_n =n }}
\klmpd (X,\sigma_n)^\sharp 
\otimes \langle \x^{X \backslash \sigma_n} \rangle,
$$
summing over the flats $\sigma_n$ of $\calm^\perp$ with corank $n$.
\end{thm}

\begin{proof}
The homology of the complex as a graded $\kk$-vector space is given by the general results of Section \ref{subsect:locallyCM}, using the Koszul property given by Theorem \ref{thm:kLM_koszul}. Moreover, since $F_\calm$ takes values in graded $S^* (\kk X)\dash\modules$, it is clear that this is a complex in graded $S^* (\kk X)$-modules. 

Minimality follows from the fact that $\x^{\tau \backslash \sigma}$ has positive degree unless $\sigma = \tau$.
\end{proof}

\begin{rem}
This can be compared to  the (more general) cellular resolutions of \cite{MR1882136}.
\end{rem}

Using Theorem \ref{thm:matroid_kz_cx}, we  recover the following:

\begin{cor}
\label{cor:PMD}
For $\calm$ a matroid, the Stanley-Reisner ring $\kk [\calm]$ admits a pure resolution as a $S^* (\kk X)$-module if and only if, for each $k$, the $k$-flats of $\calm^\perp$ all have the same cardinality (aka. $\calm$ is a {\em pure matroid design}).
\end{cor}

\begin{rem}
Corollary \ref{cor:PMD} was established in \cite{MR2541388}, using the results of \cite{MR1882136}. It was established by different methods in  \cite[Theorem 3.1.7]{MR3389190}, using results of \cite{MR3431376}.
\end{rem}

\begin{exam}
Such resolutions have been termed Stanley-Reisner resolutions, for example when considered for matroids associated to constant weight linear codes (see \cite{MR3210198}). In particular \cite[Theorem 2]{MR3210198} gives the resolution corresponding to a (repeated) matroid associated to a finite projective geometry over the finite field $\fq$. Theorem \ref{thm:matroid_kz_cx} gives a conceptual explanation of the form of this resolution.
\end{exam}

\begin{rem}
\label{rem:Hilbert_series}
The resolution given by Theorem \ref{thm:matroid_kz_cx} yields an expression for the Hilbert series of $\kk [\calm]$. This can be related to the expression for the Hilbert series that is given by the $f$-vector of $\calm$, namely $(f_0, f_1, \ldots, f_{d-1})$, where $f_i$ is the number of $i$-dimensional faces of $\calm$. (Cf. \cite{MR2541388}.)
\end{rem}

\subsection{The Koszul complex and restriction}

Fix a flat $Y$ in $\flats \calm^\perp$. Proposition \ref{prop:restrict_SR} describes the restriction $F_\calm |_{\flats (\calm /Y)^\perp}$ in terms of $F_{\calm/Y}$; this has the immediate consequence:

\begin{prop}
\label{prop:restrict_kz_F_calm}
For a flat $Y$ in  $\flats \calm^\perp$, the Koszul complex in $S^* (\kk X)$-modules $(\kz F_\calm) (Y)$  is isomorphic to the complex 
$$
\Sigma^{|X\backslash Y|} (\kz F_{\calm /Y})(Y) \otimes_{S^* (\kk Y)} S^* (\kk X).
$$ 
Hence the homology  of $(\kz F_\calm) (Y)$ is zero in positive homological degree and, in degree zero, identifies as 
$$
\Sigma^{|X\backslash Y|} \kk[\calm /Y] \otimes_{S^* (\kk Y)} S^* (\kk X).
$$
Thus $(\kz F_\calm) (Y)$ is  a minimal free resolution in $S^* (\kk X)$-modules of $\Sigma^{|X\backslash Y|} \kk[\calm /Y] \otimes_{S^* (\kk Y)} S^* (\kk X)$.
\end{prop}

\begin{proof}
Since the functor $\Sigma^{|X\backslash Y|} ( - \otimes_{S^* (\kk Y)} S^* (\kk X))$ is exact, this follows directly from Proposition \ref{prop:restrict_SR}.
\end{proof}

\begin{rem}
The identification of the homology in degree zero of the complex is also given by Corollary \ref{cor:H_0_F_calm}.
\end{rem}

\subsection{Base change with respect to  a linear system of parameters}

In this section, we write $d$ for $\rk \calm$, the Krull dimension of  $\kk [\calm]$, and suppose that $\uth = ( \theta_1, \ldots, \theta_d)$ is a linear system of parameters. (Such a system always exist after extension to a sufficiently large field.) We take  a specified inclusion $\kk [\uth]:= \kk [\theta_1, \ldots , \theta_d] \hookrightarrow S^* (\kk X)$ as part of the structure.

\begin{rem}
The algebra $A_{\uth} = S^* (\kk X) \otimes _{\kk [\uth]} \kk$ is a free algebra on a $\kk$-vector space of dimension $|X| -d$ placed in degree one ($|X|-d$ can be interpreted as the nullity of $\calm$). There is a non-canonical isomorphism of $\nat$-graded algebras 
$ 
S^* (\kk X) \cong \kk [\uth] \otimes A_{\uth}.
$ 
In particular, $S^* (\kk X)$ is free as a $\kk [\uth]$-module.
\end{rem}

The following is clear:

\begin{lem}
\label{lem:Kz_mod_theta}
There is a natural isomorphism of complexes with values in $A_{\uth}$-modules:
$$
\kz (F_\calm) (X)\otimes_{\kk [\uth]} \kk 
\cong 
\kz (F_\calm \otimes_{\kk [\uth]} \kk ) (X).
$$
\end{lem}

We use this in establishing:

\begin{prop}
\label{prop:FM_mod_theta_free}
The Koszul complex $\kz (F_\calm \otimes_{\kk [\uth]} \kk )(X)$ has homology concentrated in homological degree zero. Explicitly, 
$$
H_i (F_\calm \otimes_{\kk [\uth]} \kk)(X) =
\left\{
\begin{array}{ll}
0 & \mbox{for $i>0$}
\\
\kk [\calm] \otimes_{\kk [\uth]} \kk & i=0.
\end{array}
\right.
$$
\end{prop}

\begin{proof}
By Theorem \ref{thm:matroid_kz_cx}, $\kz (F_\calm) (X)$ provides a minimal projective resolution in $S^* (\kk X)$-modules of $\kk [\calm]$. Since $S^* (\kk X)$ is free as a $\kk [\uth]$-module, this is a projective resolution of $\kk [\calm]$ considered as a $\kk [\uth]$-module. 

It follows that the homology of the complex 
$\kz (F_\calm) (X)\otimes_{\kk [\uth]} \kk $ calculates $\tor_*^{\kk[\uth]}(\kk , \kk [\calm])$. The latter is concentrated in homological degree zero, using that  $\kk [\calm]$ is free as a $\kk [\uth]$-module, since $\kk [\calm]$ is Cohen-Macaulay (see Theorem \ref{thm:k[calm]_properties}) and $\kk [\uth]$ is a linear system of parameters.  By the isomorphism of Lemma \ref{lem:Kz_mod_theta}, this yields the first statement.
\end{proof}

Proposition \ref{prop:FM_mod_theta_free} yields the following counterpart of Theorem \ref{thm:matroid_kz_cx}:

\begin{cor}
\label{cor:minimal_free_resolution_kM_mod_theta}
The Koszul complex $\kz (F_\calm \otimes_{\kk [\uth]} \kk)(X)$, considered as a complex of $A_{\uth}$-modules, is a minimal free resolution of $\kk [\calm] \otimes_{\kk [\uth]} \kk$.
\end{cor}

\begin{proof}
The complex $\kz (F_\calm \otimes_{\kk [\uth]} \kk) (X)$ is a complex of $A_{\uth}$-modules and provides a resolution of $\kk [\calm] \otimes_{\kk [\uth]} \kk$ by Proposition \ref{prop:FM_mod_theta_free}. Moreover, since $A_{\uth} = S^* (\kk X) \otimes _{\kk [\uth]} \kk$ by definition, this is  a free resolution in $A_{\uth}$-modules, arguing as in the proof of Proposition \ref{prop:FM_mod_theta_free}. Minimality is established as for Theorem \ref{thm:matroid_kz_cx}.
\end{proof}

\subsection{Refining Proposition \ref{prop:FM_mod_theta_free} to $\kz (F_\calm \otimes_{\kk [\uth]} \kk )$}

Proposition \ref{prop:FM_mod_theta_free} tells us that $\kz (F_\calm \otimes_{\kk [\uth]} \kk )(X)$ has homology that is concentrated in degree zero. The following result gives equivalent criteria for 
$\kz (F_\calm \otimes_{\kk [\uth]} \kk )$ to have homology concentrated in degree zero (i.e., when evaluated on any flat $Y$ of $\calm^\perp$).

\begin{thm}
\label{thm:freeness-conditions}
For a matroid $\calm$ on $X$, the following conditions are equivalent:
\begin{enumerate}
\item 
\label{item:condition_H}
The homology of the complex $\kz (F_\calm \otimes_{\kk [\uth]} \kk )$ is concentrated in homological degree zero. 
\item 
\label{item:condition_flat}
For all flats $Y$ of $\calm^\perp$, $\kk [\calm/Y] \otimes_{S^* (\kk Y) } S^* (\kk X)$ is flat as a $\kk [\uth]$-module. 
\item 
\label{item:condition_functor_free}
The functor $F_\calm \otimes_{\kk [\uth]} \kk$, considered as taking values in $\nat$-graded $\kk$-vector spaces, is finitely-generated free in each degree. 
\item 
\label{item:condition_free}
For all flats $Y$ of $\calm^\perp$, $\kk [\calm/Y] \otimes_{S^* (\kk Y) } S^* (\kk X)$ is free as a $\kk [\uth]$-module. 
\end{enumerate}
\end{thm}

\begin{proof}
Throughout this proof we work in the graded setting: all morphisms preserve the grading.

The equivalence (\ref{item:condition_H}) $\Leftrightarrow$  (\ref{item:condition_flat})  is established by generalizing the argument for $Y=X$ that is given in the proof of Proposition \ref{prop:FM_mod_theta_free}. Namely, Proposition \ref{prop:restrict_kz_F_calm} gives that $(\kz F_\calm ) (Y)$ is a free resolution in $S^* (\kk X)$ modules of 
$ \Sigma^{|X\backslash Y|} \kk [\calm/Y] \otimes_{S^* (\kk Y) } S^* (\kk X)$. Hence,  $\kz (F_\calm \otimes_{\kk [\uth]} \kk )(Y)$ calculates (up to the suspension) $\tor^{\kk [\uth]} _* (\kk, \kk [\calm/Y] \otimes_{S^* (\kk Y) } S^* (\kk X))$. The  equivalence follows. 

The implication (\ref{item:condition_free}) $\Rightarrow$ (\ref{item:condition_flat}) is clear.

For (\ref{item:condition_H}) $\Rightarrow$ (\ref{item:condition_functor_free}) we may apply Proposition \ref{prop:Kz-complex-homology} using the vanishing of $H_i (F_\calm \otimes_{\kk [\uth]} \kk )$ for $i>0$ and the finiteness properties in each degree. This implies that, in each degree, $F_\calm \otimes_{\kk [\uth]} \kk$ is finitely-generated free as a functor to $\kk$-vector spaces.

To conclude, it suffices to establish (\ref{item:condition_functor_free}) $\Rightarrow $ (\ref{item:condition_free}).  So let us assume that  (\ref{item:condition_functor_free}) holds. We first show that  the underlying functor from $\flats \calm^\perp$ to $\nat$-graded vector spaces of $F_\calm \otimes_{\kk [\uth]}\kk$ identifies as
\begin{eqnarray}
\label{eqn:FM_mod_theta}
F_\calm \otimes_{\kk [\uth]}\kk
\cong 
\bigoplus_{\sigma \in \flats \calm^\perp} ((H_0 F_\calm)(\sigma) \otimes _{\kk [\uth]} \kk) \otimes \kk \flats \calm^\perp (\sigma, -).
\end{eqnarray}
For this,  Lemma \ref{lem:H0_quotient_FM} provides the isomorphism of graded vector spaces 
$$
H_0 (F_\calm\otimes _{\kk [\uth]} \kk)
\cong 
(H_0 F_\calm) \otimes _{\kk [\uth]} \kk.
$$
Then (\ref{eqn:FM_mod_theta}) follows from the hypothesis of freeness as a functor combined with Lemma \ref{lem:projective_cover} for the explicit identification.

For a flat $\tau$, this gives the isomorphism of graded $\kk$-vector spaces
\begin{eqnarray}
\label{eqn:tau-version}
F_\calm (\tau) \otimes_{\kk [\uth]}\kk
\cong 
\bigoplus_{\tau \geq \sigma \in \flats \calm^\perp} ((H_0 F_\calm)(\sigma) \otimes _{\kk [\uth]} \kk)
\cong 
\bigoplus_{\tau \geq \sigma \in \flats \calm^\perp} H_0 ( F_\calm(\sigma) \otimes _{\kk [\uth]} \kk)
.
\end{eqnarray}

Similarly, using the freeness of $F_\calm$, we have the isomorphism of graded vector spaces
\begin{eqnarray}
\label{eqn:F_calm_underlying}
F_\calm (\tau) \cong \bigoplus_{\tau \geq \sigma \in \flats \calm^\perp} (H_0 F_\calm)(\sigma) .
\end{eqnarray}

For each flat $\sigma$,  as a $\kk [\uth]$-module, there is a surjection
\begin{eqnarray}
\label{eqn:surject}
\kk [\uth] \otimes 
((H_0 F_\calm)(\sigma) \otimes _{\kk [\uth]} \kk)
\twoheadrightarrow 
(H_0 F_\calm)(\sigma), 
\end{eqnarray}
given by extending a (choice of) $\kk$-linear section of the projection $(H_0 F_\calm)(\sigma) \twoheadrightarrow (H_0 F_\calm)(\sigma) \otimes _{\kk [\uth]} \kk$. This is an isomorphism if and only if $(H_0 F_\calm)(\sigma) $ is free as a $\kk [\uth]$-module. Moreover, since the vector spaces are of finite dimension in each degree, these conditions are equivalent to  the underlying graded vector spaces being isomorphic.

Since $F_\calm (\tau)$ is free as a $\kk[\uth]$-module, we have an isomorphism of $\kk[\uth]$-modules:
\begin{eqnarray}
\label{eqn:iso_theta}
\kk [\uth] \otimes 
( F_\calm (\tau)\otimes _{\kk [\uth]} \kk)
\stackrel{\cong}{\rightarrow} 
F_\calm (\tau).
\end{eqnarray}

Combining (\ref{eqn:iso_theta}) and (\ref{eqn:tau-version}) and comparing with (\ref{eqn:F_calm_underlying}) 
gives the isomorphism of graded vector spaces
$$
\bigoplus_{\tau \geq \sigma \in \flats \calm^\perp} \kk[\uth] \otimes ((H_0 F_\calm)(\sigma) \otimes _{\kk [\uth]} \kk)
\cong 
 \bigoplus_{\tau \geq \sigma \in \flats \calm^\perp} (H_0 F_\calm)(\sigma) .
$$

Using the obvious increasing induction upon the rank of $\tau$, this isomorphism yields the isomorphism of graded vector spaces $\kk[\uth] \otimes ((H_0 F_\calm)(\tau) \otimes _{\kk [\uth]} \kk) \cong (H_0 F_\calm)(\tau)$, thus establishing that (\ref{eqn:surject}) is an isomorphism for all $\sigma$, as required.
\end{proof}

The condition (\ref{item:condition_free}) in Theorem \ref{thm:freeness-conditions} can be reformulated using the following:

\begin{prop}
\label{prop:equivalent-free}
For $Y \in \flats \calm^\perp$, the following conditions are equivalent:
\begin{enumerate}
\item 
$\kk [\calm/Y] \otimes_{S^* (\kk Y) } S^* (\kk X)$ is free as a $\kk [\uth]$-module; 
\item 
$\kk [\calm/Y]$ is free as a $S^* (\uth_Y)$-module, where $\uth_Y$ is the linear subspace of $S^* (\kk Y)$ given by 
$\uth_Y := \langle \uth \rangle \cap \kk Y$, forming the intersection in $\kk X$.
\end{enumerate}
\end{prop}

\begin{proof}
Choose a complement to $\uth_Y$ in $\langle \theta \rangle$, giving the isomorphism of $\kk$-vector spaces $\langle \uth \rangle \cong \uth_Y \oplus \uth_Y'$. Extend this to a compatible splitting $\kk X \cong \kk Y \oplus (\kk Y)'$, so that the inclusion $\langle \uth \rangle \subset \kk X$ is given by the direct sum of the inclusions $\uth_Y \subset \kk Y$ and $\uth'_Y\subset (\kk Y)'$.

Then, for any $S^* (\kk Y)$-module, there is a natural isomorphism of $\kk [\uth] \cong S^* (\uth_Y) \otimes S^* (\uth_Y')$-modules:
$$
M \otimes_{S^* (\kk Y)} S^* (\kk X)
\cong 
M \otimes S^* ((\kk Y)'),
$$
where, on the right hand side, $\kk [\uth]$ acts via $S^* (\uth_Y)$ on the factor $M$ (for the restricted action) and via the $S^* (\uth_Y')$ action on the factor $S^* ((\kk Y)')$.

It follows that this $\kk [\uth]$-action is free if and only if the action of $S^* (\uth_Y)$ on $M$ is free. 
\end{proof}

\begin{rem}
\label{rem:do_freeness-conditions_always_hold}
The author does not currently know whether the equivalent conditions of Proposition \ref{prop:equivalent-free} (and hence of Theorem \ref{thm:freeness-conditions}) always hold. 
\end{rem}

\begin{exam}
\label{exam:MV_lsop}
Consider the projective geometry of Example \ref{exam:projective_geometry}, working over the field $\fq$, thus working with the matroid $\calm V$ on $\p (V)$.

A convenient choice of linear system of parameters is given in \cite[Section 3]{MR4491832}. Adapted to our presentation,  this is as follows:  choose a section $u$ to the canonical projection 
$ V \backslash \{0\} \twoheadrightarrow  \p (V)$ of sets. This extends to a $\fq$-linear surjection
$$
\fq \p (V) \twoheadrightarrow V.
$$ 
The subspace $\langle \uth \rangle$ is defined to be the kernel of this surjection. (That this yields a linear system of parameters follows from \cite[Lemma 11]{MR4491832} using the criterion of \cite[Proposition 7]{MR4491832}).

Let $W$ be a flat in $\calm^\perp$. The contraction $(\calm V)/W$ identifies with $\calm W$, as in Example \ref{exam:contraction_MV}. Now, it is clear that one has a pullback diagram in sets:
$$
\xymatrix{
\p (W) 
\ar@{^(->}[r]
\ar[d]_{u_W}
&
\p (V) 
\ar[d]^u 
\\
W \backslash \{0\} 
\ar@{^(->}[r]
&
V \backslash \{0\} 
}
$$
that yields the map $u_W$, which is a section to the canonical $W \backslash \{0\}  \twoheadrightarrow \p(W)$.
We also have the pullback in $\fq$-vector spaces:
$$
\xymatrix{
\fq \p (W) 
\ar@{^(->}[r]
\ar[d]
&
 \fq \p (V) 
\ar[d] 
\\
W 
\ar@{^(->}[r]
&
V 
}
$$

It follows that $\uth_{\p (W)} := \langle \uth \rangle \cap \fq \p (W)$ is isomorphic to the kernel of $\fq \p (W) \twoheadrightarrow W$ induced by $u_W$; this kernel gives a linear system of parameters  for $\fq[ \calm /\p (W)]$, by the argument above. Thus $\uth_{\p (W)} $ is a linear system of  parameters for $\fq[ \calm /\p (W)]$. This implies that the second condition of Proposition \ref{prop:equivalent-free} holds, hence both do. Thus, the equivalent conditions of Theorem \ref{thm:freeness-conditions} hold.

This argument extends to treat the `repeated' case that is considered in \cite{MR4491832} (see Section \ref{subsect:MkV}).
\end{exam}

\section{Koszul resolutions using the dual Stanley-Reisner functor}
\label{sect:duality}

The purpose of this section is to use duality of $S^* (\kk X)$-modules  and the local duality theorem to obtain a Koszul complex that gives a resolution of the canonical module of $\kk [\calm]$. This entails working  with the dual Stanley-Reisner functor $F'_\calm$. This yields Theorem \ref{thm:local_duality}, which gives a minimal resolution of the canonical module $\Omega (\kk [\calm])$ associated to the Stanley-Reisner ring.

This result then feeds into the construction of the third Koszul complex that we consider. In particular, Theorem \ref{thm:resolution_F'} gives a form of resolution of $F'_\calm$. As in Section \ref{sect:koszul}, we also consider base change with respect to a linear system of parameters.

Throughout, $\calm$ is a matroid on $X$ and $\kk$ is a field.

\subsection{Dualizing the Koszul complex}
\label{subsect:dual_Kz}

We have the following  relation between the respective Koszul complexes for $F_\calm$ and for $F'_\calm$, in which $D$ is the duality functor of Notation \ref{nota:D}.

\begin{prop}
\label{prop:relate_kz'_Dkz}
There is an isomorphism of complexes of $S^* (\kk X)$-modules
$$
(\kz' F'_\calm) (X) 
\cong 
\Sigma^{|X \backslash \smin|} D ((\kz F_\calm)(X)).   
$$
\end{prop}

\begin{proof}
This essentially follows from the definition of $F'_\calm$ as $\Sigma^{|X \backslash \smin|} D F_\calm$.

The identification uses the fact that, if $M$ is a finite-dimensional $\kk$-vector space, $D(M \otimes S^* (\kk X))$ is naturally isomorphic to $M^\sharp \otimes S^* (\kk X)$. Moreover, if $f : M \rightarrow N$ is a $\kk$-linear map and $Y \subset X$, then the dual of the map 
$$
f \otimes (\times \x^Y) : \Sigma^{|Y|} M \otimes S^*(\kk X)\rightarrow N \otimes S^* (\kk Y)
$$
identifies (via the respective isomorphisms for $M$ and $N$) as 
$$
f ^\sharp \otimes (\times \x^Y) :  N^\sharp \otimes S^*(\kk X)\rightarrow \Sigma^{-|Y|} M^\sharp  \otimes S^* (\kk Y).
$$
Using the relationship between the complexes $\kz$ and $\kz'$ given by vector space duality, the result follows.
\end{proof}

The complex $
(\kz' F'_\calm) (X) $ is a complex of free $S^* (\kk X)$-modules. Using that $\kk [\calm]$ is Cohen-Macaulay, an immediate consequence (see \cite[Section I.12.3]{MR1453579}, for example) of the local duality theorem
is the following:

\begin{thm}
\label{thm:local_duality}
The complex $
(\kz' F'_\calm) (X) $ is a minimal free resolution of $\Sigma^{|X\backslash \smin|} \Omega (\kk [\calm])$,  
where $\Omega (\kk [\calm])$ denotes the (graded) canonical module of the underlying $S^* (\kk X)$-module of the Stanley-Reisner ring of $\kk[\calm]$ (up to degree shift). 
\end{thm}

\begin{rem}
\ 
\begin{enumerate}
\item 
The notation $\Omega (\kk [\calm])$ follows that of \cite[Section I.12.3]{MR1453579}; the identification as the canonical module involves a degree shift.
\item 
Here the suspension $\Sigma^{|X\backslash \smin|}$ is required due to that appearing in the statement of Proposition \ref{prop:relate_kz'_Dkz}.
\end{enumerate}
\end{rem}

The tail of the resolution of $\Sigma^{|X\backslash \smin|} \Omega (\kk [\calm])$ given by Theorem \ref{thm:local_duality} is: 
\begin{eqnarray*}
\ldots 
\rightarrow 
\bigoplus_{\substack{\sigma_2<X \\ \rk_{\calm^\perp} \sigma_2 =2 }}
\klmpd (X,\sigma_2) 
\otimes \langle \x^{\sigma_2  \backslash \smin}\rangle
\rightarrow 
\bigoplus_{\substack{\sigma_1 <X \\ \rk_{\calm^\perp} \sigma_1 =1 }}
\klmpd (X, \sigma_1) 
 \otimes \langle \x^{\sigma_1 \backslash \smin} \rangle
\rightarrow 
\\
\klmpd (X, \smin) \otimes  S^* (\kk X)
\rightarrow 
\Sigma^{|X\backslash \smin|} \Omega (\kk [\calm])
\rightarrow 
0.
\end{eqnarray*}

\begin{rem}
\label{rem:Hilbert_series_Omega}
Analogously to Remark \ref{rem:Hilbert_series}, the resolution of Theorem \ref{thm:local_duality}  gives an expression for the Hilbert series of $\Omega (\kk [\calm])$. This can also be derived directly from that for $\kk [\calm]$.
\end{rem}

We suppose (as before) that $( \theta_i \mid 1 \leq i \leq d )$  is a linear system of parameters for $\kk [\calm]$ lifted to $\kk X$. Then, by \cite[Theorem I.12.10]{MR1453579} (which is valid for any homogeneous system of parameters), there is an isomorphism of $S^* (\kk X)$-modules:
\begin{eqnarray}
\label{eqn:Omega_kk_calm}
\Omega (\kk [\calm]) \cong \hom_{\kk[\uth]} (\kk [\calm], \kk[\uth]),
\end{eqnarray}
where the right hand side is equipped with its canonical $S^* (\kk X)$-module structure. In particular, $\Omega (\kk [\calm])$ is a finitely-generated free $\kk[\uth]$-module, since $\kk[\calm]$ is so.

Thus, we have the following analogue of Corollary \ref{cor:minimal_free_resolution_kM_mod_theta}:

\begin{cor}
\label{cor:minimal_free_resolution_Omega_kM_mod_theta}
The Koszul complex $\kz'( F'_\calm \otimes_{\kk [\uth]} \kk)(X)$, considered as a complex of $A_{\uth}$-modules, is a minimal free resolution of $\Sigma^{|X\backslash \smin|} \Omega (\kk [\calm]) \otimes_{\kk [\uth]} \kk$.

In particular, this gives the presentation in $A_{\uth}$-modules:
$$
\bigoplus_{\substack{\sigma_1 <X \\ \rk_{\calm^\perp} \sigma_1 =1 }}
\klmpd (X,\sigma_1)  \otimes (\langle \x^{\sigma_1 \backslash \smin} \rangle\otimes_{\kk [\uth]} \kk)
\rightarrow 
\\
\klmpd (X, \smin) \otimes  A_{\uth}
\rightarrow 
\Sigma^{|X\backslash \smin|} \Omega (\kk [\calm])\otimes_{\kk [\uth]}\kk
\rightarrow 
0
$$
\end{cor}

\begin{proof}
This is proved as for Corollary \ref{cor:minimal_free_resolution_kM_mod_theta}, {\em mutatis mutandis}.
\end{proof}

\begin{rem}
\label{rem:CM_Krull_dimension_zero}
This result could also be proved by starting from Corollary \ref{cor:minimal_free_resolution_kM_mod_theta}, which gives that 
$\kz (F_\calm \otimes_{\kk [\uth]} \kk)(X)$, considered as a complex of $A_{\uth}$-modules, is a minimal free resolution of $\kk [\calm] \otimes_{\kk [\uth]} \kk$.
 Now, $\kk [\calm] \otimes_{\kk [\uth]} \kk$ is a noetherian local ring of Krull dimension zero, hence is Cohen-Macaulay. Thus the local duality result behind Theorem \ref{thm:local_duality} applies, so that applying the duality functor $\hom_{A_{\uth} } (-, A_{\uth})$ yields a minimal resolution of the canonical module of $\kk [\calm] \otimes_{\kk [\uth]} \kk$.
\end{rem}

The isomorphism (\ref{eqn:Omega_kk_calm}) applies to identify $\Omega (\kk [\calm] ) \otimes_{\kk [\uth]} \kk$ as an $A_{\uth}$-module in terms of $\kk [\calm] \otimes_{\kk [\uth]} \kk$:

\begin{prop}
\label{prop:identify_Omega_mod_theta}
There is a natural isomorphism of $A_{\uth}$-modules:
$$
\Omega (\kk [\calm] ) \otimes_{\kk [\uth]} \kk
\cong 
\hom_\kk (\kk [\calm] \otimes_{\kk[\uth]} \kk, \kk) = : (\kk [\calm] \otimes_{\kk[\uth]} \kk)^\sharp .
$$
\end{prop}

\begin{proof}
The functor $- \otimes_{\kk [\uth]} \kk$ induces a morphism of $\kk$-vector spaces 
$$
\hom_{\kk[\uth]} (\kk [\calm], \kk[\uth])
\otimes_{\kk [\uth]} \kk 
\rightarrow 
\hom_\kk (\kk [\calm] \otimes_{\kk[\uth]} \kk, \kk).
$$
It is straightforward to check that, since $\kk[\calm]$ is a finitely-generated free $\kk [\uth]$-module, this is an isomorphism.

To conclude, it suffices to verify that the morphism is one of $A_{\uth}$-modules; this is straightforward.
\end{proof}

\begin{rem}
This result is also a  direct consequence of \cite[Theorem I.12.10]{MR1453579}, applied to $\kk [\calm] \otimes_{\kk [\uth]} \kk$, in the spirit of Remark \ref{rem:CM_Krull_dimension_zero}.
\end{rem}

\subsection{Restriction and the Koszul dual functor}
\label{subsect:GM}

The purpose of this section is to describe a cohomological consequence of Theorem \ref{thm:local_duality}, working with $\ext^*$ in the category of functors on $(\flats \calm^\perp)\op$. This uses Proposition \ref{prop:cohom_kz'G} and involves switching from homological to cohomological degree. 

We reiterate (see Section \ref{sect:prelim_koszul}) our notation for the simple objects: 

\begin{nota}
For a flat $Y$ in $\calm^\perp$, $S'_Y$ is the simple functor from $(\flats \calm^\perp)\op$ to $\kk$-vector spaces that is supported on $Y$ with value $\kk$. This is dual to the simple functor $S_Y$ in $\klmp$-modules.
\end{nota}

\begin{cor}
\label{cor:F'_calm_Koszul}
For $Y$ a flat of $\flats \calm^\perp$, we have 
$$
\ext^* _{(\flats \calm^\perp)\op} (S'_Y, F'_\calm) =
\left\{
\begin{array}{ll}
\Sigma^{|Y\backslash \smin|} \Omega (\kk [\calm/Y]) \otimes_{S^* (\kk Y)} S^* (\kk X) & * = \rk_{\calm^\perp} Y \\
0 & \mbox{otherwise.} 
\end{array}
\right.
$$

Moreover, for the linear system of parameters $\uth$, if the equivalent conditions of Theorem \ref{thm:freeness-conditions} hold,  we have
$$
\ext^* _{(\flats \calm^\perp)\op} (S'_Y, F'_\calm \otimes_{\kk [\uth] }\kk) =
\left\{
\begin{array}{ll}
\Sigma^{|Y\backslash \smin|} \Omega (\kk [\calm/Y]) \otimes_{S^* (\kk Y)} A_{\uth} & * = \rk_{\calm^\perp} Y \\
0 & \mbox{otherwise.} 
\end{array}
\right.
$$
\end{cor} 

\begin{proof}
The first statement is the counterpart of Proposition \ref{prop:restrict_kz_F_calm}; it  
follows from Theorem \ref{thm:local_duality} by using Proposition \ref{prop:restrict_F'M}.
 
Under the hypothesis that the equivalent conditions of Theorem \ref{thm:freeness-conditions} hold,  the second statement follows by a straightforward generalization of the argument.
\end{proof}

Corollary \ref{cor:F'_calm_Koszul} can be interpreted as stating that $F'_\calm$ is `Koszul' in the category of functors from $(\flats \calm^\perp)\op$ to $\nat$-graded $\kk$-vector spaces. Moreover, it yields the Koszul dual functor 
\begin{eqnarray}
\label{eqn:Gcalm}
Y \mapsto \ext^{\rk_{\calm^\perp} Y} _{(\flats \calm^\perp)\op} (S'_Y, F'_\calm) .
\end{eqnarray}
This is a contravariant $\kk$-linear functor from the quadratic dual  $(\flats \calm ^\perp)^!$ to 
$S^* (\kk X)$-modules (see the general presentation in Section \ref{subsect:kz'}).

\begin{nota}
\label{defn:G_calm}
Write $\G_\calm$ for the $\kk$-linear functor $(\klmpd)\op \rightarrow S^* (\kk X)\dash\modules$  
given by (\ref{eqn:Gcalm}).
\end{nota}

Corollary  \ref{cor:F'_calm_Koszul} gives the identification 
$$
\G_\calm (Y) = \Sigma^{|Y\backslash \smin|} \Omega (\kk [\calm/Y]) \otimes_{S^* (\kk Y)} S^* (\kk X).
$$

\begin{rem}
The explicit structure of this functor can be derived from Proposition \ref{prop:naturality_kz'}.
\end{rem}

\subsection{The Koszul complex for $\G_\calm$}
\label{subsect:Koszul_for_GM}

By construction, $\G_\calm$ is a $\kk$-linear functor $(\klmpd)\op \rightarrow S^* (\kk X)\dash\modules$; forgetting structure, this can be understood as taking values in graded $\kk$-vector spaces. We can apply the results of Section \ref{subsect:K_Koszul} with
 $\poset = \flats \calm^\perp$ and using  the complex of bimodules $\K$ of Definition \ref{defn:K}.
Thus  we have the Koszul complex 
$\hom_{(\klmpd)\op} (\K, \G_\calm)$ in graded $(\klmp)\op$-modules.

\begin{thm}
\label{thm:resolution_F'}
The complex $\hom_{(\klmpd)\op} (\K, \G_\calm)$ with values in graded $(\klmp)\op$-modules admits a natural coaugmentation 
$$
F'_\calm 
\rightarrow 
\hom_{(\klmpd)\op} (\K, \G_\calm)
$$
and the resulting coaugmented complex has zero cohomology. Moreover, the complex takes values naturally in $S^* (\kk X)$-modules. 
\end{thm}

\begin{proof}
The first statement is a consequence of the fact that $\kk \calm^\perp$ is Koszul and that the functor $F'_\calm$ is Koszul by Corollary  \ref{cor:F'_calm_Koszul}. As in Remark \ref{rem:adjunction_unit_koszul}, this gives that  the adjunction unit 
$$
F'_\calm 
\rightarrow 
\hom_{(\klmpd)\op} (\K, F'_\calm \otimes _{\klmp} \K)
$$
is a weak equivalence. By definition of $\G_\calm$ and Corollary \ref{cor:F'_calm_Koszul}, there is a weak equivalence $F'_\calm \otimes _{\klmp} \K \twoheadrightarrow \G_\calm$; this induces a weak equivalence
$$
\hom_{(\klmpd)\op} (\K, F'_\calm \otimes _{\klmp} \K)
\stackrel{\simeq}{\rightarrow}
\hom_{(\klmpd)\op} (\K, \G_\calm).
$$
Composing these weak equivalences yields the natural coaugmentation together with the stated acyclicity.

The fact that the coaugmented complex takes values naturally in $S^ * (\kk X)$-modules follows from the naturality of the constructions and the fact that $F'_\calm$ takes values in $S^ * (\kk X)$-modules.
\end{proof}

\begin{exam}
\label{exam:F'_complex}
Evaluating $F'_\calm 
\rightarrow 
\hom_{(\kpd)\op} (\K, \G_\calm)$ on $X$, we obtain the exact sequence of $S^*(\kk X)$-modules:
\begin{eqnarray*}
0
\rightarrow 
\langle 
\x^{X \backslash \smin}
\rangle
\rightarrow
S^* (\kk X)
\rightarrow 
\bigoplus_{\rk \sigma_1=1 }
\Sigma ^{|\sigma_1 \backslash \smin |}
\Omega (\kk [\calm/\sigma_1])\otimes_{S^* (\kk \sigma_1)} S^* (\kk X)
\rightarrow 
\ldots 
\\
\rightarrow 
\bigoplus_{\rk \sigma_t=t }
\Sigma ^{|\sigma_t \backslash \smin |}
\Omega (\kk [\calm/\sigma_t])\otimes_{S^* (\kk \sigma_n)} S^* (\kk X)
\rightarrow 
\ldots 
\rightarrow 
\Sigma ^{|X \backslash \smin |}
\Omega (\kk [\calm])
\rightarrow 
0.
\end{eqnarray*}
Here the first non-zero map is the inclusion of the ideal $\langle 
\x^{X \backslash \smin}
\rangle$ in $S^* (\kk X)$.
\end{exam}

There is a version of Theorem \ref{thm:resolution_F'} for $F'_\calm \otimes_{\kk [\uth]} \kk$:

\begin{thm}
\label{thm':F'_mod_theta}
Suppose that the equivalent conditions of Theorem \ref{thm:freeness-conditions} hold. 
Then the complex 
$$\hom_{(\klmpd)\op} (\K, \G_\calm \otimes_{\kk [\uth]}\kk)$$
 with values in graded $(\klmp)\op$-modules admits a natural coaugmentation 
$$
F'_\calm \otimes_{\kk [\uth]} \kk
\rightarrow 
\hom_{(\klmpd)\op} (\K, \G_\calm \otimes_{\kk [\uth]}\kk)
$$
and the resulting coaugmented complex has zero cohomology. Moreover, the complex takes values naturally in $A_{\uth}$-modules. 
\end{thm}

Example \ref{exam:F'_complex} has the counterpart:

\begin{exam}
\label{exam:complex_base_changed}
Suppose that the equivalent conditions of Theorem \ref{thm:freeness-conditions} hold.
Then, evaluating the coaugmented complex of Theorem \ref{thm':F'_mod_theta} on $X$, we obtain the exact sequence of $A_{\uth}$-modules:
\begin{eqnarray*}
0
\rightarrow 
\langle 
\x^{X \backslash \smin}
\rangle \otimes_{\kk [\uth]} \kk
\rightarrow
A_{\uth}
\rightarrow 
\bigoplus_{\rk \sigma_1=1 }
\Sigma ^{|\sigma_1 \backslash \smin |}
\Omega (\kk [\calm/\sigma_1])\otimes_{S^* (\kk \sigma_1)} A_{\uth}
\rightarrow 
\ldots 
\\
\rightarrow 
\bigoplus_{\rk \sigma_t=t }
\Sigma ^{|\sigma_t \backslash \smin |}
\Omega (\kk [\calm/\sigma_t])\otimes_{S^* (\kk \sigma_n)} A_{\uth}
\rightarrow 
\ldots 
\rightarrow 
\Sigma ^{|X \backslash \smin |}
\Omega (\kk [\calm]) \otimes_{\kk [\uth]} \kk
\rightarrow 
0.
\end{eqnarray*}
\end{exam}

\section{The action of Steenrod reduced powers}
\label{sect:reduced_powers}

The purpose of this section is to review how Steenrod reduced powers enter the picture, when we are working over a finite field $\fq$. We stress that (as in \cite[Chapter 8]{MR1869812}, for example) we are working without Koszul signs; if the characteristic of $\fq$ is odd, algebraic topologists may prefer to double degrees and work with $2 \zed$-graded objects.

\subsection{Brief recollections}
In this section, we give a very rapid overview of standard theory; we refer to \cite[Chapter 8]{MR1869812} (for example) for more details. 

\begin{nota}
\label{nota:pq}
Let $\pq$ be the $\fq$-Steenrod algebra of reduced powers, as defined in \cite[Section 8.2]{MR1869812}.
\end{nota}

Thus, $\pq$ is the $\nat$-graded associative algebra defined over $\fq$ generated by  $\{ P^i \mid i \in \nat\}$ such that $|P^i|=i (q-1)$, $P^0$ is the identity, and subject to the Adem relations. The algebra $\pq$ carries the structure of a Hopf algebra, with coproduct determined by $\Delta P^n = \sum_{i+j=n}P^i \otimes P^j$. Thus the category of (graded) $\pq$-modules has symmetric monoidal structure induced by the tensor product
of graded $\fq$-vector spaces.

\begin{nota}
\label{nota:pqmod}
Write $\pqmod$ for the category of (graded) $\pq$-modules. 
\end{nota}

We can thus consider commutative algebras in the category $\pqmod$. These are commutative algebras in graded $\fq$-vector spaces (no Koszul signs) with an action of the Steenrod reduced powers that is compatible with the multiplicative structure via the Cartan formula: $P^n (xy) = \sum_{i+j=n} P^i(x) P^j(y)$, for all homogeneous elements $x$, $y$.

\begin{defn}
\label{defn:unstalg}
An unstable $\pq$-algebra is a commutative algebra in $\pqmod$ such that the $\pq$-action satisfies the instability conditions
$$
P^n (x) = \left\{ 
\begin{array}{ll}
x^q & |x|=n \\
0 & n>|x|.
\end{array}
\right.
$$
\end{defn}

\begin{exam}
\label{exam:sym_alg_unstable}
For $V$ a $\fq$-vector space, the symmetric algebra $S^*(V)$ (with $V=S^1 (V)$ in degree one) has a unique unstable $\pq$-algebra structure determined by the action on generators $P^1 (v)=v^q$ and $P^i (v)=0$ for $i>1$. 
\end{exam}

\begin{exam}
\label{exam:SR_Steenrod}
Let $\Delta$ be a simplicial complex on the finite set $X$, with Stanley-Reisner ring $\fq [\Delta]$. Then $\fq[\Delta]$ has an unstable $\pq$-algebra structure such that the canonical projection 
$$
S^* (\fq X) \twoheadrightarrow \fq[\Delta]
$$ 
is a morphism of unstable algebras. (This follows from the fact that the Stanley-Reisner ideal is stable under the $\pq$-action, which is an easy consequence of the Cartan formula.)

Forgetting structure, we can consider $\fq[\Delta]$ as a $S^* (\fq X)$-module in $\pqmod$ (so that the $S^* (\fq X)$-module structure morphism is one of $\pq$-modules). 

Such algebras are `realizable' (after regrading to even degrees) as the $\fq$-cohomology of topological spaces, by the work of \cite{MR1104531}. This also motivated the work in \cite{MR4491832}, where more structure is taken into account.
\end{exam}

Example \ref{exam:SR_Steenrod} motivates the study of $S^* (\fq X)$-modules in $\pqmod$, which is an abelian category, for which we introduce the following notation:

\begin{nota}
\label{nota:sxpqmod}
Let $\sxpqmod$ denote the category of (graded) $S^* (\fq X)$-modules in $\pqmod$.
\end{nota}

\begin{rem}
For any integer $t$, the suspension $\Sigma^t$ induces an endofunctor of $\pqmod$ and of $\sxpqmod$, by shifting degrees. 
\end{rem}

\subsection{The Stanley-Reisner functors and the action of $\pq$}

In this section, $\calm$ is a matroid on $X$. Motivated by Example \ref{exam:SR_Steenrod}, we have the following:

\begin{prop}
\label{prop:pq_FM_F'M}
The functors $F_\calm$ and $F'_\calm$ are compatible with the $\pq$-action on $S^* (\fq X)$ in that they both enhance to functors 
\begin{eqnarray*}
F_\calm &:& \flats \calm^\perp \rightarrow \sxpqmod \\
F'_\calm &:& (\flats \calm^\perp )\op \rightarrow \sxpqmod 
\end{eqnarray*}
such that the canonical inclusions to the constant functor 
\begin{eqnarray*}
F_\calm &\hookrightarrow & S^* (\fq X) \\
F'_\calm & \hookrightarrow & S^* (\fq X)
\end{eqnarray*}
are natural transformations of functors taking values in $\sxpqmod$.
\end{prop}

\begin{proof}
This follows as for Example \ref{exam:SR_Steenrod}; in fact, for {\em any} $Y \subseteq X$, the ideal $\langle \x^Y \rangle$ is stable under the action of $\pq$, by the Cartan formula. 

In both cases, the $\pq$-compatibility follows from the fact that we are considering  a lattice of $\pq$-invariant ideals in $S^* (\fq X)$.
\end{proof}

\begin{rem}
Proposition \ref{prop:pq_FM_F'M} is the reason for defining the functor $F_\calm $ by $F_\calm (\sigma) = \langle \x^{X\backslash \sigma} \rangle$, rather than writing this as $\Sigma^{|X\backslash \sigma|} S^* (\fq X)$. For, whilst the underlying $S^* (\fq X)$-modules are isomorphic, their $\pq$-module structures are in general very different. Using the formulation $\sigma \mapsto \Sigma^{|X\backslash \sigma|} S^* (\fq X)$, one cannot formulate the $\pq$-compatibility property as in Proposition \ref{prop:pq_FM_F'M}. 
\end{rem}

This has the immediate consequence: 

\begin{cor}
\label{cor:kz_F_sxpqmod}
For $\calm$ a matroid on $X$, 
\begin{enumerate}
\item 
the Koszul complex $\kz F_\calm$ defines a $\fq$-linear functor from $(\fq \flats \calm^\perp)^!$ to $\sxpqmod$;
\item 
the Koszul complex  $\kz' F'_\calm$ defines a $\fq$-linear functor from $((\fq \flats \calm^\perp)^!$ to $\sxpqmod$.
\end{enumerate}
As a consequence, $\Omega (\fq [\calm])$ is naturally an object of $\sxpqmod$.
\end{cor}

\begin{proof}
The statement about the two Koszul complexes is an immediate consequence of Proposition \ref{prop:pq_FM_F'M}. 
 The final statement follows from Theorem \ref{thm:local_duality}, which gives that the zero-degree homology of $
(\kz' F'_\calm) (X) $ is $\Sigma^{|X\backslash \smin|} \Omega (\fq [\calm])$. Shifting degrees gives the result. 
\end{proof}

\subsection{Using a linear system of parameters}

Suppose that $\uth = (\theta_1, \ldots , \theta_d)$ is a linear system of parameters, with given morphisms of graded commutative algebras
$$
\fq [\uth] \hookrightarrow S^* (\fq X) \twoheadrightarrow \fq [\calm].
$$

By Example \ref{exam:sym_alg_unstable}, $\fq [\uth]$ has a canonical unstable $\pq$-algebra structure and $\fq [\uth] \hookrightarrow S^* (\fq X)$ is an inclusion of unstable algebras. It follows that 
$$
A_{\uth} := S^* (\fq X) \otimes_{\fq [\uth]} \fq
$$
has a canonical unstable $\pq$-algebra structure under $S^* (\fq X)$. (That $A_{\uth}$ has a canonical unstable $\pq$-algebra structure also follows directly from Example \ref{exam:sym_alg_unstable}, since it is a polynomial algebra generated in degree one.)

Likewise, the base change 
$
\fq [\calm] \otimes_{\fq [\uth]} \fq
$
has a canonical unstable $\pq$-algebra structure under $A_{\uth}$. Moreover, this has finite total dimension. 
Forgetting structure, we may consider it as an object of $\atpqmod$, the category of $A_{\uth}$-modules in  $\pqmod$.

\begin{exam}
The base-changed canonical module 
$
\Omega (\fq [\calm]) \otimes_{\fq [\uth]} \fq
 $
is naturally an object of $\atpqmod$, with structure derived from its structure in $\sxpqmod$ given by Corollary \ref{cor:kz_F_sxpqmod}.
\end{exam}

Using the fact that $-\otimes _{\fq [\uth]} \fq$ defines a functor from $\sxpqmod$ to $\atpqmod$, we have the immediate consequence of Proposition \ref{prop:pq_FM_F'M}:

\begin{prop}
The functors $F_\calm \otimes_{\fq [\uth]} \fq$ and $F'_\calm \otimes_{\fq [\uth]}\fq$  both enhance to functors 
\begin{eqnarray*}
F_\calm \otimes_{\fq [\uth]} \fq &:& \flats \calm^\perp \rightarrow \atpqmod \\
F'_\calm \otimes_{\fq [\uth]} \fq &:& (\flats \calm^\perp )\op \rightarrow \atpqmod 
\end{eqnarray*}
such that the canonical inclusions to the constant functor induce natural transformations of functors taking values in $\atpqmod$:
\begin{eqnarray*}
F_\calm \otimes_{\fq [\uth]} \fq &\rightarrow & A_{\uth} \\
F'_\calm \otimes_{\fq [\uth]} \fq & \rightarrow & A_{\uth}.
\end{eqnarray*}
\end{prop}

\begin{rem}
There is also an obvious counterpart of Corollary \ref{cor:kz_F_sxpqmod}. 
\end{rem}

\section{The action by automorphisms, $\aut (\calm)$}
\label{sect:aut}

The purpose of this section is to explain the equivariance properties of the complexes associated to a matroid $\calm$ on $X$, with respect to the group of automorphisms $\aut (\calm)$. When  $\kk$ is the finite field $\fq$, we show that these structures are compatible with the action of the algebra $\pq$ of Steenrod reduced powers (as reviewed in Section \ref{sect:reduced_powers}).

\subsection{Background}

We fix a finite group $\gp$. The category of $\kk[\gp]$-modules is equipped with its usual symmetric monoidal structure, so that $\gp$ acts via the diagonal action on a tensor product of two $\kk [\gp]$-modules.

If $A$ is a $\kk$-algebra, we shall say that it is a $\gp$-algebra if $A$ has the structure of a $\kk [\gp]$-module such that the structure morphisms $\kk \rightarrow A$ and $A \otimes A \rightarrow A$ are morphisms of $\kk [\gp]$-modules (using the trivial action on $\kk$).

This definition passes to the case of a small $\kk$-linear category, $\A$. If $\A$ has a finite set of objects, then we can use the category algebra of $\A$ and the previous definition to derive the appropriate definition. Let us spell out the details:

\begin{defn}
\label{defn:G-action_A}
A $\gp$-action on the small $\kk$-linear category $\A$ is given by
\begin{enumerate}
\item 
a $\gp$-action on the set of objects of $\A$, $x \mapsto gx$, for each $g \in \gp$ and object $x$;   
\item
for each pair of objects $x, y$ and $g \in \gp$, a $\kk$-linear morphism
$
\A (x,y) \rightarrow \A (gx, gy).
 $ 
\end{enumerate} 
The action on morphisms must be compatible with identity morphisms and composition.
\end{defn}

Given a $\gp$-algebra $A$ as above, we can consider the category of $ A\dash\kk [\gp]$-modules; this is the category of $A$-modules in the category of $\kk [\gp]$-modules. This carries over to the case of $\A$-modules, giving the category of $\gp \dash \A$-modules.

\begin{defn}
\label{defn:G-A-modules}
For $\A$ a small $\kk$-linear category equipped with a $\gp$-action, a $\gp \dash \A$-module is an $\A$-module $F$ such that 
\begin{enumerate}
\item 
for all $g \in \gp$ and objects $x$ of $\A$, there is a $\kk$-linear structure morphism $g : F(x) \rightarrow F(gx)$ that is the identity if $g$ is the identity element of $\gp$, and such that these are compatible with composition; 
\item 
these structure morphisms are compatible with the $\A$-module structure: for objects $x, y$ of $\A$ and any $g \in \gp$, the following diagram commutes
$$
\xymatrix{
\A (x,y) \otimes F(x) 
\ar[r]
\ar[d]_g 
&
F(y) 
\ar[d]^g
\\
\A (gx,gy) \otimes F(gx)
\ar[r]
&
F(gy),
}
$$
in which the horizontal maps are the $\A$-module structure morphisms.
\end{enumerate}
A morphism of $\gp \dash \A$-modules is a morphism $F \rightarrow F'$ of $\A$-modules that is compatible with the $\gp$-action in the following sense: for any object $x$ of $\A$ and any $g \in \gp$, the following diagram commutes 
$$
\xymatrix{
F(x) \ar[r]
\ar[d]_g
&
F'(x) 
\ar[d]^g
\\
F (gx) 
\ar[r]
&
F'(gx).
}
$$
\end{defn}

\begin{rem}
The terminology and notation is potentially confusing: we are {\em not} considering $\kk$-linear functors from $\A$ to $\kk [\gp]$-modules.

However, in the case that $\A$ has a single object, so that $\A$ is an associative $\kk$-algebra and $\gp$ acts on $\A$ by algebra automorphisms, an $\A$-module $F$ is simply a module over the $\kk$-algebra and the $\gp$-action makes $F$ into a $\kk [\gp]$-module. The commutativity of the compatibility diagrams  for $g \in \gp$ (writing $x$ for the object of $\A$ and noting that $gx =x$)
$$
\xymatrix{
\A (x,x)\otimes F(x) 
\ar[r] 
\ar[d]_g 
&
F(x) 
\ar[d]^g
\\
\A (x,x) \otimes  F(x) 
\ar[r]
&
F(x)
}
$$
is equivalent to the property that $F(x)$ is an $\A(x,x)$-module in $\kk [\gp]$-modules.
\end{rem}

\begin{exam}
Suppose that $\poset$ is a finite poset and that $\gp$ acts on $\poset$ preserving the poset structure (i.e., $x \leq y$ if and only if $gx \leq gy$). Then $\gp$ acts on the associated $\kk$-linear category $\kk \poset$. The structure morphisms $\kk \poset (x, y) \rightarrow \kk \poset (gx,gy)$ are the canonical isomorphisms: the spaces are either both zero, or both $\kk$ with a canonical generator.

The structure of a $\gp\dash\kk \poset $-module $F$  can be richer, since the structure morphisms $F (x) \rightarrow F(gx)$ can carry more information. 
\end{exam}

\begin{rem}
Groups acting on posets are of significant interest; for instance they lead to interesting linear representations of the group (see \cite{MR654618} for example). 

In the case of the poset of subspaces of a finite vector space $V$ over the finite field $\fq$, the natural group action yields a natural construction of the Steinberg representation $\st_V$ of $\pgl (V)$ (see Definition \ref{defn:steinberg}).
\end{rem}

We now assume that $\kk \poset$ is quadratic over $\kk \poset_\delta$ (for example, this holds if $\kk \poset$ is a Koszul $\kk$-linear category over $\kk \poset_\delta$); this allows us to talk about the quadratic dual $\kpd$ (cf. Remark \ref{rem:quadratic_dual_poset}).  

\begin{prop}
\label{prop:gp_action_on_quadratic_dual}
Suppose that $\kk \poset$ is quadratic over $\kk \poset_\delta$ and that the group $\gp$ acts on $\poset$. Then there is a canonical $\gp$-action on the $\kk$-linear category $\kpd$ that is given by the action of $\gp$ on $\poset$ for the objects, and, for morphisms, is determined by the action on degree $1$ morphisms via the identification:
$$
\kpd (y,x) = \kk \poset (x,y)^\sharp \mbox{\  \  for $d(x,y)=1$.}
$$
\end{prop}

\begin{proof}
Since $\kpd$ is quadratic over $\kk\poset_\delta$, it suffices to check that the recipe given in the statement is compatible with the quadratic relations. This follows from the fact that composition in $\kk \poset$ is compatible with the $\gp$-action. 
\end{proof}

\begin{rem}
There is a subtlety in constructing the $\gp$-action on $\kpd$. The group acts as usual on the left on objects of $\poset$. We convert the `right' action on morphisms yielded by the vector space dual into a `left' action, as usual, so that the structure morphisms are of the form $\kpd (y,x) \rightarrow \kpd (gy,gx)$.
\end{rem}

Recall the complex $\K$ introduced in Definition \ref{defn:K}; note that the construction  of $\K$ only requires that $\kk \poset$ be quadratic over $\kk \poset_\delta$. The underlying object can be written globally as 
$$
\K = \kk \poset \otimes_{\kk \poset _\delta} \kpd
$$ 
making transparent the $\kk \poset \otimes (\kpd)\op$-module structure. This module structure is compatible with the Koszul differential.

\begin{prop}
\label{prop:K_equivariance}
Suppose that $\kk \poset$ is quadratic over $\kk \poset_\delta$ and that the group $\gp$ acts on $\poset$. 
The complex $\K$ has the structure of a $\gp\dash\big( \kk \poset \otimes (\kpd)\op\big)$-module, where the action on $\K$ is induced by the $\gp$-action on $\kk \poset$ and the action on $\kpd$  given by Proposition \ref{prop:gp_action_on_quadratic_dual}. 
\end{prop}

\begin{proof}
Let us first make the $\gp$-action on $\K$ explicit. We have 
$$
\K (z, y ) = \bigoplus_x \kk\poset (x,y)  \otimes  \kpd (z, x ),
$$
by definition. For $g \in \gp$, we have $\K (gz, gy) = \bigoplus_x \kk\poset (gx,gy)  \otimes  \kpd (gz, gx )$, indexing by $x$, rather than $gx$. For each $x$, we have the structure morphisms $\kk \poset (x,y) \rightarrow \kk \poset (gx, gy) $ and $\kpd (z, x) \rightarrow \kpd (gz, gx)$. These yield the structure morphism 
$$
\K (z,y) \rightarrow \K (gz, gy).
$$
That this gives a $\gp\dash\big( \kk \poset \otimes (\kpd)\op\big)$-module is clear.

As recalled (in the  case of algebras) in Section \ref{subsect:recall_koszul}, the Koszul differential is induced by inner multiplication with the image of the canonical  coevaluation maps of the form  
$$
\kk \rightarrow \bigoplus_{\substack{u \\ d (u,v)=1}} \kk \poset^! (v, u) \otimes \kk \poset (u,v). 
$$
By naturality of the construction of the coevaluation, these correspond under the action of $g$, whence 
the compatibility with the differential.
\end{proof}

This universal example can be used to treat the Koszul complexes that interest us: 

\begin{cor}
\label{cor:gp-kz-structure}
Suppose that $\kk \poset$ is quadratic over $\kk \poset_\delta$ and that the group $\gp$ acts on $\poset$. 
\begin{enumerate}
\item 
For $F$ a $\gp\dash\kk \poset$-module, the Koszul complex $\kz F:= \hom_{\kk \poset} (\K , F)$ is a complex in the category of $\gp\dash\kpd$-modules. 
\item 
For $G$ a $\gp\dash\kk\poset\op$-module, the Koszul complex $\kz' G:= G \otimes_{\kk \poset} \K$ is a complex in the category of $\gp \dash (\kpd)\op$-modules.
\end{enumerate}
\end{cor}

\begin{proof}
We first consider the conceptually slightly simpler second case. The underlying object of $\kz' G$ is
$$
\bigoplus_x G(x) \otimes \kpd (-,x).
$$ 
For $g \in \gp$, the structure morphisms of $G$ and of $\kpd$ yield, for each $x$, the morphism
$
G(x) \otimes \kpd (-, x) \rightarrow G(gx) \otimes \kpd (g(-) , gx).
$
 Together these give the structure morphism
 $$
 \bigoplus_x G(x) \otimes \kpd (-, x) 
  \rightarrow 
\bigoplus_x   
  G(gx) \otimes \kpd (g(-) , gx)
  =
  \bigoplus_y   
  G(y) \otimes \kpd (g(-) , y),
 $$
where the equality reindexes the sum. Proposition \ref{prop:K_equivariance} implies that this is compatible with the Koszul differential. Moreover, the right action of $\kpd$ is compatible with the action of $\gp$, again as a consequence of Proposition \ref{prop:K_equivariance}.

The argument for $F$ is essentially equivalent, taking into account that the action of $\gp$ on $\hom_{\kk \poset} (\K , F)$ is the conjugation action. For clarity, we write the underlying object as 
$$
\hom_{\kk \poset} (\K , F) \cong \bigoplus_x \hom_\kk (\kpd (-,x), F(x)),
$$
rather than using vector space duality. 

For $g \in \gp$, and a linear morphism $\kpd (z, x) \rightarrow F(x)$, the structure morphisms of $F$ and of $\kpd$ yield the composite 
$$
\kpd (gz, gx) \rightarrow \kpd (z, x) \rightarrow F(x) \rightarrow F(gx).
$$ 
This  gives the structure map
$$
\bigoplus_x \hom_\kk (\kpd (-,x), F(x))
\rightarrow 
\bigoplus_x \hom_\kk (\kpd (g(-),gx) , F(gx))
= 
 \bigoplus_y \hom_\kk (\kpd (g(-),y) , F(y)),
$$
where the equality reindexes the sum. Again, Proposition \ref{prop:K_equivariance} ensures that this is compatible with the differential and that the $\kpd$-module structure on $\kz F$ is compatible with the $\gp$-action, as required.
\end{proof}
\subsection{Automorphisms of a matroid}

For $\calm$ a matroid on $X$, the group of automorphisms $\aut (\calm)$ is the subgroup of the symmetric group $\sym_X$ on $X$ of permutations that respect the independent sets; i.e., the permutations $\alpha$ such that a subset $I \subset X$ is independent if and only if $\alpha I$ is independent. Equivalently, $\alpha$ belongs to $\aut (\calm)$ if and only if it permutes the elements of $\basis \calm$.

\begin{rem}
Clearly the definition of $\aut (\calm)$ only depends upon the underlying simplicial complex of $\calm$. The bases are the facets of this simplicial complex.
\end{rem}

Taking into account the matroid structure, we have the following:

\begin{lem}
\label{lem:aut_dual}
For a matroid $\calm$ on $X$, there is an equality $\aut (\calm) = \aut (\calm^\perp)$ as subgroups of $\sym_X$.
\end{lem}

\begin{proof}
Since the subgroups $\aut (\calm)$ and $\aut (\calm^\perp)$ can be characterized in terms of their respective bases, this follows directly from Definition \ref{defn:dual_matroid}.
\end{proof}

We also have:

\begin{prop}
\label{prop:aut_preserves_flats}
For $Y \subset X$ and $\alpha \in \aut (\calm)$, $Y$ is a flat if and only if $\alpha Y$ is a flat. 
 Hence, the group $\aut (\calm)$ acts on the lattice $\flats \calm$. Thus, the associated $\kk$-linear category $\kk \flats \calm$ is equipped with an $\aut (\calm)$-action.
\end{prop}

Clearly the group $\aut (\calm)$ acts by algebra automorphisms on $S^* (\kk X)$, by restriction of the canonical action of $\sym_X$. This action descends to $\kk[\calm]$:

\begin{lem}
\label{lem:autM_acts_kM}
The group $\aut (\calm)$ acts by algebra automorphisms on $\kk [\calm]$ so that the canonical epimorphism
$$
S^* (\kk X) 
\twoheadrightarrow 
\kk [\calm]
$$
is $\aut (\calm)$-equivariant. Hence $\kk [\calm]$ can be considered as a $S^* (\kk X) \dash \aut (\calm)$-module.
\end{lem}

\subsection{The $\aut (\calm)$-action on the Koszul complexes for $F_\calm$ and $F'_\calm$}

The identification $\aut (\calm) = \aut (\calm^\perp)$ of Lemma \ref{lem:aut_dual} allows us to consider the $\aut (\calm)$-action on $\flats \calm ^\perp$ given by the $\aut (\calm^\perp)$-action of Lemma \ref{lem:autM_acts_kM}.

\begin{prop}
\label{prop:aut_FM_F'M}
The $\aut (\calm)$-action on $S^* (\kk X)$ induces a $\aut (\calm)\dash\klmp$-module structure on  $F_\calm$ and  an $\aut (\calm)\dash(\klmp)\op$-module structure on 
$F'_\calm$.
\end{prop}

\begin{proof}
We give the proof for $F_\calm$; the case of $F'_\calm$ is similar. For a flat $\sigma$ of $\calm^\perp$, recall that $F_\calm (\sigma)$ is the ideal $\langle \x ^{X \backslash \sigma} \rangle \subset S^* (\kk X)$. 
 For $g \in \aut (\calm)$ the action of $g$ on $X$ induces a bijection $g (X \backslash \sigma) \cong X \backslash g \sigma$. In particular, the action of $g$ on $S^* (\kk X)$ sends $\x^{X \backslash \sigma}$ to $\x ^{X \backslash g \sigma}$. It follows that $g$ induces a commutative square:
 $$
 \xymatrix{
 F_\calm (\sigma) 
 \ar@{^(->}[r]
 \ar[d]_g 
 &
 S^* (\kk X) 
 \ar[d]^g
 \\
 F_\calm (g\sigma) 
 \ar@{^(->}[r]
 &
 S^* (\kk X).
 }
 $$
This provides the structure morphisms. It is immediate that these are compatible with the $\kk \flats \calm^\perp$-module structure. 
\end{proof}

\begin{rem}
\label{rem:twisted_action}
In the above proof, we exhibited the structure morphism
$
F_\calm (\sigma) \rightarrow F_\calm (g \sigma).
 $ 
We can consider the codomain as a $S^* (\kk X)$-module with module structure restricted along the automorphism $S^* (\kk X) \stackrel{g}{\rightarrow} S^* (\kk X)$. With respect to this module structure on the codomain, the structure morphism is  one of $S^* (\kk X)$-modules, as is clear from the commutative diagram given in the proof.
\end{rem}

Corollary \ref{cor:gp-kz-structure} in conjunction with Proposition \ref{prop:aut_FM_F'M} gives:

\begin{cor}
\label{cor:autM_kz_FM_kz'_F'M}
\ 
\begin{enumerate}
\item 
The Koszul complex $\kz F_\calm$ is a complex in the category of $\aut (\calm) \dash \klmpd$-modules.
\item 
The Koszul complex $\kz' F'_\calm$ is a complex in the category of $\aut (\calm) \dash (\klmpd)\op$-modules.
\end{enumerate}
\end{cor}

The flat $X$ of $\flats \calm^\perp$ is clearly invariant under the action of $\aut (\calm)$. Thus the $\aut (\calm)$ actions given by Corollary \ref{prop:aut_FM_F'M} yield $\aut (\calm)$ actions on the complexes $(\kz F_\calm) (X)$ and $(\kz'F'_\calm) (X)$. (By evaluating on $X$, we have forgotten the respective module structures over $\klmpd$.) There is more structure, arising from the twisted action of Remark \ref{rem:twisted_action}:

\begin{cor}
\label{cor:autM_S(kX)_kz}
The Koszul complexes $(\kz F_\calm)(X)$ and $(\kz' F'_\calm)(X)$ are both complexes in the category of $\aut(\calm) \dash S^* (\kk X)$-modules.  
\end{cor}

\subsection{The $\aut (\calm)$-action on the  Koszul complex for $\G_\calm$}

The functor $\G_\calm$ (see Section \ref{subsect:GM}) is given by the cohomology of the complex $\kz'F'_\calm$. Corollary \ref{cor:autM_kz_FM_kz'_F'M} thus gives:

\begin{cor}
The functor $\G_\calm$ has the structure of a functor from $\aut (\calm) \dash (\klmpd)\op$-modules to graded $\kk$-vector spaces. 
\end{cor}

The argument used in establishing Corollary \ref{cor:gp-kz-structure} generalizes to this context, to give:

\begin{thm}
\label{thm:coaug_kz_GM_aut}
The coaugmented complex of Theorem \ref{thm:resolution_F'}:
$$
F'_\calm 
\rightarrow 
\hom_{(\klmpd)\op} (\K, \G_\calm)
$$
is $\aut (\calm)$-equivariant; i.e., it is defined in the category of $\aut(\calm)\dash(\klmp)\op$-modules.
\end{thm}

We can evaluate this complex on $X$, as in Example \ref{exam:F'_complex}. We then have the following Corollary that takes into account the $S^* (\kk X)$-module structure, analogously to Corollary \ref{cor:autM_S(kX)_kz}:

\begin{cor}
\label{cor:coaug_kz_GM_aut_X}
The coaugmented complex $F'_\calm (X) \rightarrow \hom_{(\klmpd)\op} (\K, \G_\calm)(X)$ is defined in the category of $\aut (\calm)\dash S^* (\kk X)$-modules. 
\end{cor}

\subsection{Compatibility with the $\pq$-action for $\kk = \fq$}

Suppose now that $\kk$ is the finite field $\fq$. Proposition \ref{prop:pq_FM_F'M} tells us that the $\fq$-algebra $\pq$ of Steenrod reduced powers acts on the values of the functors $F_\calm$ and $F'_\calm$ and that this action is compatible with the $S^* (\fq X)$-module structures. 

\begin{prop}
\label{prop:compat_Pq_Kz_FM_F'M}
Working over the field $\fq$, the structures given by Corollaries \ref{cor:autM_kz_FM_kz'_F'M}
 and \ref{cor:autM_S(kX)_kz} are compatible with the $\pq$-action.
\end{prop}

Similarly, when considering the structures associated to $\G_\calm$:

\begin{prop}
\label{prop:compat_pq_GM}
Working over the field $\fq$, the structures given by Theorem \ref{thm:coaug_kz_GM_aut}
and Corollary \ref{cor:coaug_kz_GM_aut_X} are compatible with the $\pq$-action.
\end{prop}

\section{The case of the matroids associated to a projective geometry}
\label{sect:app_proj_geom}

In this  section, we  apply the general results of the previous sections to the examples arising from projective geometries over the finite field $\fq$. This approach is inspired by the results of \cite{MR4491832} and allows results of \cite{MR4776718} to be obtained by purely algebraic arguments based on matroids and also to be generalized from the case of $\mathbb{F}_2$ to that of a finite field $\fq$.

Throughout, we work with over a fixed finite field $\fq$ and $V$ is a $\fq$-vector space of dimension $n>0$. We also fix a positive integer $k$ that parametrizes the repeated matroids that we consider.

\subsection{The family of matroids $\calm_k V$}
\label{subsect:MkV}

We explain the `repeated' matroids constructed from $\calm V$ of Example \ref{exam:projective_geometry}, following \cite{MR4491832} (but using different notation).

\begin{defn}
\label{defn:MkV}
The matroid $\calm_k V$ is defined on the set $X_k:= \p (V)^{\amalg k}$. The subset  
 $\amalg_i F_i \subseteq  \p (V)^{\amalg k}$ is independent (where $F_i \subseteq \p (V)$ for each $1 \leq i \leq k$) if and only if  $\bigcup_i (\p(V)\backslash F_i)$ linearly spans $V$. Equivalently, $\amalg_i F_i$ is independent in $\calm_k V$ if and only if  $\bigcap_i F_i$ is independent in $\calm V$.
\end{defn} 

\begin{rem}
\ 
\begin{enumerate}
\item 
That $\calm_k V$ is a matroid is established in \cite[Lemma 10]{MR4491832}.
\item 
A subset $\amalg_i G_i \subseteq  \p (V)^{\amalg k}$ is a basis of $\calm_k V$ if and only if $\bigcup (\p(V)\backslash G_i)$ is a frame for $V$, in particular has cardinality $n$.
\end{enumerate}
\end{rem}

One can consider the dual matroid:

\begin{lem}
\label{lem:dual_MkV}
The dual matroid $\calm_k V^\perp$ is defined on the set $X_k = \p (V)^{\amalg k}$. A subset  $\amalg_i G_i \subseteq  
\p (V)^{\amalg k}$ is
\begin{enumerate}
\item 
 a basis of $\calm_k V^\perp$ if and only if $\bigcup_i G_i$ is a frame for $V$;
 \item 
 independent in  $\calm_k V^\perp$ if and only if $\bigcup_i G_i$ is linearly independent in  $V$ (i.e., a frame of a $\fq$-vector subspace of $V$).
\end{enumerate}
\end{lem}

The lattice of flats of $\calm_k V^\perp$ is  independent of $k$:

\begin{lem}
\label{lem:flats_MkV}
The lattice of flats of $\calm_k V^\perp$ identifies with the lattice of $\fq$-subspaces of $V$: namely, a $t$-flat is of the form $\p (W)^{\amalg k} \subseteq \p (V)^{\amalg k}$ for $W \leq V$ a $\fq$-vector subspace of dimension $t$.
\end{lem}

\begin{proof}
This is a straightforward generalization of the identification for $k=1$ stated in Example \ref{exam:projective_geometry}, based on the observation that the rank (in $\calm_k V$) of $\amalg_i G_i$ is equal to the rank of $\bigcup_i G_i$.
\end{proof}

We introduce the following notation for use below.

\begin{nota}
\label{nota:grV}
Write $\gr_V$ for the lattice of  sub $\fq$-vector spaces of $V$.
\end{nota}

\subsection{The appearance of the Steinberg representations and Lusztig complexes}
\label{subsect:PGL-action_Steinberg}

By Lemma \ref{lem:flats_MkV}, the lattice $\flats \calm _k V^\perp$ identifies with $\gr_V$.

\begin{lem}
\label{lem:PGL-action}
The projective linear group $\pgl (V)$ acts by matroid automorphisms on $\calm_k V$; this induces the canonical action on  $\gr_V$.
\end{lem}

\begin{proof}
There is a tautological action of $\pgl (V)$ on $\p (V)$. This action is clearly by matroid automorphisms. The induced action on  $\flats \calm _k V^\perp$ identifies with the canonical action on $\gr_V$.
\end{proof}

For the applications, we are interested in the structure of the quadratic dual $(\kk \gr_V)^!$ and its $\pgl (V)$-equivariance properties. This is described in terms of the Steinberg modules. 

One possible definition of the Steinberg module $\st_V$ for $\pgl (V)$ is the following (in terms of the Tits building, corresponding to the proper subspaces of $V$, which has dimension $n$):

\begin{defn}
\label{defn:steinberg}
The Steinberg module $\st_V$ is the $\pgl (V)$-module:
$$
\st_V := \tilde{H}_ {n-2}(\Delta ]0,V[; \kk)
$$
(using the notation of Section \ref{subsect:locallyCM}), where the $\pgl (V)$-action is induced by the action on $\gr_V$.
\end{defn}

By the identification given in Remark \ref{rem:quadratic_dual_poset}, for subspaces $U, W$ of $V$, we have 
$$
(\kk \gr_V)^!(W, U)  = 
\left\{
\begin{array}{ll}
0 & U \not \leq W \\
\ext^{\dim W/U}_{\kk \gr_V}(S_U, S_W) 
&
U \leq W.
\end{array}
\right.
$$
(Note the variance, due to our conventions.)

Combining this with Polo's identification of $\ext$ (see Section \ref{subsect:locallyCM}),   which corresponds to \cite[Corollaire 8.11]{MR4776718} (stated there for $q=2$), we have the following:

\begin{prop}
\label{prop:gr!_morphisms}
For subspaces $U, W$ of $V$, we have 
$$
(\kk \gr_V)^!( W,U) = 
\left\{
\begin{array}{ll}
0 & U \not \leq W \\
\st_{W/U}^\sharp 
&
U \leq W.
\end{array}
\right.
$$

Moreover, the action of $\pgl (V)$ on $(\kk \gr_V)^!$ given by Proposition \ref{prop:gp_action_on_quadratic_dual} is induced by the $\pgl (W/U)$-module structure of $\st_{W/U}$ for each $U \leq W \leq V$.
\end{prop}

\begin{proof}
The duality arises from Polo's identification $\ext^{d(x,y)} _{\kk \poset}(S_x,S_y)\cong \tilde{H}^{d(x,y) -2}(\Delta ]x,y[; \kk)$ (for $x \leq y$) in terms of cohomology rather that homology.
\end{proof}

Corollary \ref{cor:gp-kz-structure} shows that Koszul complexes for equivariant modules inherit natural actions. Applied to the constant functors with value $\kk$, we recover cases of Lusztig complexes:

\begin{exam}
\label{exam:lusztig2}
\ 
\begin{enumerate}
\item 
Consider the constant $\kk \gr_V$-module $\kk_{\gr_V}$ and its associated Koszul complex $\kz \kk_{\gr_V}$. Since $\kk_{\gr_V}$ is projective (as a $\kk \gr_V$-module), evaluation on $V$ yields an exact complex 
$$
0
\rightarrow 
\st_V
\rightarrow 
\bigoplus_{\substack{U_1 \leq V \\ \dim U_1 =1}}\st_{V/U_1}
\rightarrow 
\ldots 
\rightarrow 
\bigoplus_{\substack{U_t \leq V \\ \dim U_t =t}}\st_{V/U_t}
\rightarrow 
\ldots 
\rightarrow 
\bigoplus_{\substack{U_{n-1} \leq V \\ \dim U_{n-1} =n-1}}\st_{V/U_{n-1}}
\rightarrow 
\kk
\rightarrow 
0,
$$
with Koszul differential. This is Lusztig's second complex \cite{MR382419} (compare \cite[Proposition 8.9]{MR4776718}  for $q=2$). Moroever, this is a complex of $\pgl (V)$-modules, where the action on the terms is described in terms of parabolic induction.
\item 
Similarly, we can consider the constant $\kk \gr_V\op$-module $\kk^{\gr_V}$ and its Koszul complex 
$\kz' \kk ^{\gr_V}$. Since $\kk^{\gr_V}$ is injective, evaluating on $V$, we obtain an exact complex of $\pgl (V)$-modules
$$
0
\rightarrow 
\kk
\rightarrow 
\bigoplus_{\substack{U_1 \leq V \\ \codim U_1 =1}}\st_{V/U_1}^\sharp
\rightarrow 
\ldots 
\rightarrow 
\bigoplus_{\substack{U_t \leq V \\ \codim U_t =t}}\st_{V/U_t}^\sharp
\rightarrow 
\ldots 
\rightarrow 
\bigoplus_{\substack{U_{n-1} \leq V \\ \codim U_{n-1} =n-1}}\st_{V/U_{n-1}}^\sharp
\rightarrow 
\st_V^\sharp
\rightarrow 
0.
$$
This identifies as the dual of Lusztig's second complex.
\end{enumerate}
\end{exam}

We can also consider the Koszul complex construction for $(\kk \gr_V^!)\op$-modules given in Example \ref{exam:hom_K_Koszul_complex} and its equivariance properties. (Compare the case considered in Theorem \ref{thm:coaug_kz_GM_aut}.)

\begin{exam}
\label{exam:lusztig1}
Consider the projective $(\kk \gr_V^!)\op$-module
$$
U \mapsto (\kk \gr_V^!) (U, 0) \cong \st_U^\sharp.
$$
On applying the functor $\hom_{(\kk \gr_V^!)\op} (\K, -)$ and evaluating on $V$ , we obtain the Koszul complex 
$$
0
\rightarrow 
\kk 
\rightarrow 
\bigoplus_{\substack{U_1 \leq V\\ \dim U_1 =1}}
\st_{U_1}^\sharp 
\rightarrow 
\ldots 
\rightarrow 
\bigoplus_{\substack{U_t \leq V\\ \dim U_t =t}}
\st_{U_t}^\sharp 
\rightarrow 
\ldots 
\rightarrow 
\st_V ^\sharp 
\rightarrow 0.
$$
This is exact and $\pgl (V)$-equivariant.  It identifies as the dual of the Lusztig complex \cite{MR382419}  (compare \cite[page 103]{MR4776718}  for $q=2$).
\end{exam}

\subsection{The Stanley-Reisner ring $\fq [\calm_k V]$ and its quotient $\R (V,k)$}

We are interested in the Stanley-Reisner ring, given as the quotient 
$$
S^* (\fq X_k) 
\twoheadrightarrow 
\fq [\calm_k V],
$$
together with the base change constructed using a linear system of parameters that extends the construction for $k=1$ given  in Example \ref{exam:MV_lsop}.

\begin{rem}
\label{rem:Krull_dim_SR_MkV}
From the explicit description of $\calm_k V$, one has that 
the Stanley-Reisner ring $\fq [\calm _k V]$ has Krull dimension $k \frac{q^n-1}{q-1} - n$.
\end{rem}

As  in Example \ref{exam:MV_lsop}, 
the chosen section $u : \p (V) \rightarrow V\backslash\{0\}$ induces a  $\fq$-linear surjection 
$$
\fq (\p(V)^{\amalg k} ) \cong \fq \p(V) ^{\oplus k}
\twoheadrightarrow 
V.
$$
Define $\Theta_k$ to be the kernel of this surjection. Then $S^* (\Theta_k) \hookrightarrow S^* (\fq \p (V)^{\oplus k}) $ defines a linear system of parameters for $\fq [\calm_k V]$, using the same argument as for the case $k=1$  (see \cite[Lemma 11]{MR4491832}).

\begin{rem}
By construction, we have the identification of $\fq$-algebras 
$
S^*(\fq X_k) \otimes _{S^* (\Theta_k)} \fq 
\cong 
S^* (V).
$
Thus, base change leads us to consider $S^* (V)$-modules. 
\end{rem}

The argument outlined in Example \ref{exam:MV_lsop} implies the following (recalling that $X_k$ is our shorthand for $\p(V)^{\amalg k}$):

\begin{lem}
\label{lem:Theta_lsop_good}
The linear system of parameters given by  $\Theta_k \leq \fq X_k$ satisfies the equivalent conditions of Theorem \ref{thm:freeness-conditions}.
\end{lem}

Following the notation used in \cite{MR4491832}, we introduce:

\begin{nota}
Write $\R (V,k)$ for the $\fq$-algebra $\fq[\calm_k V] \otimes_{S^* (\Theta_k) } \fq$, equipped with the canonical surjection of $\fq$-algebras:
$$
S^* (V) \twoheadrightarrow \R (V,k).
$$
\end{nota}

We record some immediate properties of the algebra $\R (V,k)$, using the fact that $\fq [\calm_k V]$ is a level ring (by \cite[Theorem III.3.4]{MR1453579}, for example), using \cite[Proposition III.3.2]{MR1453579} for the properties. 

\begin{prop}
\label{prop:properties_RVk}
Write $d_{V,k}$ for the Krull dimension of $\fq [\calm_k V]$, so that $d_{V,k} = k \frac{q^n -1}{q-1} - n$. 
\begin{enumerate}
\item 
The $\fq$-vector space 
$\R(V,k)^t $ is non-zero if and only if $t \in [0, d_{V,k}]$; 
\item 
the socle of $\R(V,k)$ as a $S^* (V)$-module is concentrated in degree $d_{V,k}$.
\end{enumerate}
\end{prop}

\begin{rem}
The vanishing range of dimensions is stated as part of \cite[Theorem 2]{MR4491832}.
\end{rem}

\begin{defn}
\label{defn:MVk}
Let $\M (V,k)$ be the $\R(V,k)$-module 
$$
\Sigma^{d_{V,k}}\hom_{\fq} (\R (V,k), \fq),
$$
which can also be considered as a $S^* (V)$-module via the canonical projection $S^* (V) \twoheadrightarrow \R (V,k)$.
\end{defn}

Proposition \ref{prop:properties_RVk} implies:

\begin{cor}
\label{cor:properties_MVk}
\ 
\begin{enumerate}
\item 
The $\fq$-vector space $\M(V,k)^t $ is non-zero if and only if $t \in [0, d_{V,k}]$.
\item 
As a $S^* (V)$-module, $\M (V,k)$ is generated by $\M(V, k)^0$.
\item 
The socle of $\M (V,k)$ as a $S^* (V)$-module is isomorphic to $\fq$ in degree  $d_{V,k}$.
\end{enumerate}
\end{cor}

Since $\R (V,k)$ is defined as the quotient of the Stanley-Reisner ring $\fq [\calm_k V]$ by a linear system of parameters, the dimensions $\dim \R(V,k)^i$ corresponds to $h_i$, given by the associated $h$-vector $(h_0, \ldots , h_{d_{V,k} }) $. Using the relationship with the associated $f$-vector (see \cite[Lemma 5.1.8]{MR1251956}, for example), we have in particular that 
$$
\sum_{i=0}^{d_{V,k}} \dim \R (V,k)^i = f_{(d_{V,k} -1)},
$$  
where $f_{(d_{V,k}-1)}$ is the number of bases of $\calm_k V$. This explains the `geometric origin' of the following result, in which $n = \dim V$:

\begin{prop}
\label{prop:total_dimension_RVk}
There is an equality:
$$
\sum_{i=0}^{d_{V,k}} \dim \R (V,k)^i =  \frac{k^n}{n!(q-1)^n} |\gl (V)|.
$$
In particular, for $k=1$:
$$ 
\sum_{i=0}^{d_{V,k}} \dim \R (V,1)^i =  \frac{1}{n!(q-1)^n} |\gl (V)|,
$$
the number of frames of $V$.
\end{prop}

\begin{proof}
This follows from the previous discussion, using the fact that a basis of $\calm_k V$ is given by a frame of $V$ that is partitioned into $k$ ordered (possibly empty) subsets. Any frame has $n$-elements, hence for a given frame, the set of such partitions has cardinal $|\hom (\mathbf{n}, \mathbf{k})|$, where $\mathbf{n}$ (respectively $\mathbf{k}$) are sets of cardinal $n$ (resp. $k$). Since  $|\hom    (\mathbf{n}, \mathbf{k})| = k^n$, the result follows.
\end{proof}

\subsection{Equivariance after base change}

The general equivariant theory of Section \ref{sect:aut} applies when considering the matroid $\calm_k V$, as in Section \ref{subsect:PGL-action_Steinberg}. 

However, the $\pgl (V)$-equivariance does not pass directly to the base change under $- \otimes_{S^* (\Theta_k)} \fq$. Instead, we consider the equivariance properties stemming from the canonical action of $\gl (V)$ on $V$ (as in \cite{MR4491832}). The key point is that the canonical projection (of sets)
$
V\backslash \{ 0 \} \rightarrow \p (V)
$
 is $\gl (V)$-equivariant, where the action of $\gl (V)$ on $\p(V)$ factors across the canonical projection $\gl (V) \twoheadrightarrow \pgl (V)$. 
 
\begin{rem}
Henceforth we consider $\st_V$ as a $\gl (V)$-module via the canonical surjection $\gl (V) \twoheadrightarrow \pgl (V)$. 
\end{rem}

To simplify notation, we introduce the following (recalling that $\gr_V$ is introduced in Notation \ref{nota:grV}):

\begin{nota}
\label{nota:F_kV}
Denote by
\begin{enumerate}
\item 
$F_{V,k} : \gr_V \rightarrow S^* (V)\dash\modules$ the functor $F_{\calm_kV} \otimes_{S^* (\Theta_k)} \fq$; 
\item 
$F'_{V,k} : \gr_V\op \rightarrow S^* (V)\dash\modules$ the functor $F'_{\calm_kV} \otimes_{S^* (\Theta_k)} \fq$. 
\end{enumerate}
\end{nota}

These functors can be identified explicitly as follows. We use the map $ u : \p (V) \rightarrow V\backslash\{0\}$ (of Example \ref{exam:MV_lsop}) that is used in defining $\Theta_k$ via the extension via the fold map $u : \p(V) ^{\amalg k} \rightarrow V\backslash\{0\}$ and its $\fq$-linear extension $\fq X_k \rightarrow V$. The key observation is that,  for any subset $Y \subset X_k =\p (V)^{\amalg k}$, the image $u (\x^Y):= \prod_{x \in Y} u(x) \in S^* ( V)$ is independent of the choice of $u$ up to scalar in $\fq^\times$. Hence the ideal $\langle u (\x^Y) \rangle$ is independent of $u$. 

\begin{lem}
\label{lem:identify_FkV_F'kV}
For $W$ a $\fq$-vector subspace of $V$:
\begin{enumerate}
\item 
$F_{V,k} (W) = \langle u (\x^{\p V\backslash \p W})^ k \rangle \subset S^* (V)$; 
\item 
$F'_{V,k} (W) = \langle u (\x ^{\p W})^k \rangle \subset S^* (V)$. 
\end{enumerate}
\end{lem}

\begin{proof}
This is straightforward. The $k$th powers appear, since we are using the extension of $u$ via the fold map $\p(V)^{\amalg k} \rightarrow \p(V)$, as exploited in \cite{MR4491832}.
\end{proof}

We have the counterpart of Proposition \ref{prop:aut_FM_F'M}:

\begin{prop}
\label{prop:FVk_gl}
Forgetting the $S^* (V)$-module structure:
\begin{enumerate}
\item 
$F_{V,k}$ is a $\gl (V) \dash \gr_V$-module;
\item 
$F'_{V,k}$ is a $\gl (V) \dash \gr_V\op$-module.
\end{enumerate}
\end{prop}

\begin{proof}
This is proved by the same argument as used for Proposition \ref{prop:aut_FM_F'M}, by using the canonical actions of $\gl (V)$ on $S^* (V)$ and on the lattice $\gr_V$. Namely, for $\alpha \in \gl (V)$, the structure morphism for $F_{V,k}$ and $W \in \gr_V$ is defined by the commutative diagram:
$$
\xymatrix{
F_{V,k} (W) 
\ar@{^(->}[r]
\ar[d]_\alpha 
&
S^* (V) 
\ar[d]^\alpha
\\
F_{V,k} (\alpha W) 
\ar@{^(->}[r]
&
S^* (V).
}
$$
This provides the structure morphisms for $F_{V,k}$; the case of $F'_{V,k}$ is similar.
\end{proof}

\begin{rem}
\
\begin{enumerate}
\item
One has a counterpart of Remark \ref{rem:twisted_action} in this situation; the structure morphisms are compatible with the $S^* (V)$-module structures in the twisted sense. 
\item 
These structures are also compatible with the action of $\pq$, the $\fq$-algebra of Steenrod reduced powers, on $S^* (V)$.
\end{enumerate}
\end{rem}

\subsection{The associated Koszul complexes}

Recall that $X_k$ denotes the underlying set of $\calm_k V$, so that $X_k = \p (V)^{\amalg k}$.

\begin{exam}
\label{exam:kzF_kz'F'}
We can relate $F_{V,k}$ and $F'_{V,k}$ to the $S^* (V)$-modules $\R (V,k)$ and $\M (V,k)$, as follows.
\begin{enumerate}
\item 
Corollary \ref{cor:minimal_free_resolution_kM_mod_theta} implies that 
the complex $\kz F_{V,k}(X_k)$ is a minimal free resolution of $\R (V,k)$ in $S^* (V)$-modules.
Extending the identification of the complex $\kz \kk_{\gr_V}$ in Example \ref{exam:lusztig2}, this complex has the form:
$$
0
\rightarrow 
\st_V \otimes \langle u (\x^{\p V}) ^k \rangle 
\rightarrow 
\ldots 
\rightarrow 
\bigoplus_{\substack{U_t \leq V \\ \dim U_t =t} } \st_{V/U_t} \otimes \langle u (\x^{\p V \backslash \p U}) ^k \rangle 
\rightarrow 
\ldots 
\rightarrow
S^* (V)
\rightarrow  
\R (V,k)
\rightarrow 
0.
$$
\item 
Corollary \ref{cor:minimal_free_resolution_Omega_kM_mod_theta} gives that the complex $
\kz' F'_{V,k} (X_k) $ is a minimal free resolution of $\M(V,k)$ in $S^* (V)$-modules. Extending the identification of the complex $\kz' \kk^{\gr^V}$ in Example \ref{exam:lusztig2}, this complex has the form:
$$
0
\rightarrow 
\langle u (\x^{\p V})^k \rangle 
\rightarrow 
\ldots 
\rightarrow 
\bigoplus_{\substack{U_t \leq V\\ \codim U_t = t}}
\st_{V/U_t}^\sharp \otimes \langle u (\x^{\p U_t})^k \rangle 
\rightarrow 
\ldots 
\rightarrow 
\st_V^\sharp  \otimes S^*(V) 
\rightarrow 
\M (V, k) 
\rightarrow 
0.
$$
\end{enumerate}
\end{exam}

There is more structure to take into account: the action of $\pq$, together with the action of $\gl (V)$. We use the canonical unstable $\pq$-algebra structure on $S^* (V)$ (in the sense of Definition \ref{defn:unstalg}); the group $\gl (V)$ acts by isomorphisms of unstable $\pq$-algebras.

\begin{nota}
\label{nota:glsvpq}
Write $\glsvpq$ for the category of $S^*(V)$-modules in $\pq$-modules. An object is a graded $\fq [\gl(V)]$-module $M$ equipped with an $S^* (V)$-module structure such that the structure morphism
$$
S^* (V) \otimes M \rightarrow M 
$$
is both a morphism of $\pq$-modules and of $\fq[\gl(V)]$-modules. Morphisms in this category are morphisms of graded $\fq$-vector spaces that are compatible with these structures. 
\end{nota}

Based upon Proposition \ref{prop:FVk_gl} and the definition of the $\gl (V)$-actions on $F_{V,k}$ and $F'_{V,k}$, we have the following analogue of Corollary \ref{cor:autM_S(kX)_kz}:

\begin{thm}
\label{thm:aug_R_M_glsvpq}
The augmented complexes 
\begin{eqnarray*}
\kz F_{V,k}(X_k) &\rightarrow & \R (V,k) \\
\kz' F'_{V,k} (X_k)& \rightarrow & \M (V,k)
\end{eqnarray*}
are acyclic complexes in the category $\glsvpq$. In particular, both $\R (V,k)$ and $\M (V,k)$ are objects of $\glsvpq$.
\end{thm}

\begin{rem}
The canonical surjection $S^* (V) \twoheadrightarrow \R (V,k)$ is a morphism in  $\glsvpq$. In particular, this determines the $\fq [\gl (V)]$-module structure of $\R (V, k)$. 

In \cite[Theorem 2]{MR4491832}, Nguyen Dang Ho Hai determines the top degree representation:
$$
\R (V,k)^{d_{V,k}} \cong \st_V \otimes \mathrm{det}^{k-1},
$$
where $\mathrm{det}$ is the determinant representation. In particular, for $k=1$, $\R (V,1)^{d_{V,1}}$ is the Steinberg representation $\st_V$, with $d_{V,1} = \frac{q^n-1}{q-1} -n$. This corresponds to the first occurrence of $\st_V$ in $S^* (V)$, by \cite{MR813797}. We recall that the Steinberg representation $\st_V$ is self-dual, so that we may replace $\st_V^\sharp $ by $\st_V$.

This feeds into the analysis of $\M (V,k)$. The second augmented complex of Theorem  \ref{thm:aug_R_M_glsvpq} exhibits the surjection in $\glsvpq$ (see Example \ref{exam:kzF_kz'F'}):
$$
\mathrm{St}_V \otimes S^* (V) \twoheadrightarrow \M (V,k).
$$ This yields the isomorphism of $\gl (V)$-modules 
$
\M (V,k)^0 \cong \st_V.
$

In particular, if $k \not \equiv 1 \mod (q-1)$, $\M (V,k)$ is not the (degree shifted) $\fq$-linear dual of $\R (V,k)$ as a $\fq [\gl(V)]$-module; it has been twisted by applying the functor  $-\otimes \mathrm{det}^{k-1}$. (This is equivalent to the assertion that $\M (V,k)^{d_{V,k}}$ is the representation  $\mathrm{det}^{k-1}$.)

In the case $k=1$, we can identify $\M (V,1)$ as the (degree-shifted) dual of $\R (V,1)$ in $\glsvpq$.
\end{rem}

\begin{rem}
The acyclic coaugmented complexes of Theorem \ref{thm:aug_R_M_glsvpq} can be used to give an expression for the graded $\fq [\gl (V)]$-representations $\R (V,k)$ and $\M (V,k)$ in the Grothendieck group for $\gl (V)$, using the Euler-Poincaré characteristic of the respective complexes. 
\end{rem}

We can also apply Theorem \ref{thm':F'_mod_theta}, since the equivalent conditions of Theorem \ref{thm:freeness-conditions} hold, by Lemma \ref{lem:Theta_lsop_good}. This leads to a counterpart of Theorem \ref{thm:coaug_kz_GM_aut}. 

\begin{rem}
\label{rem:coaug_cx_F'}
The functor $\G_{\calm_k V} \otimes_{\fq [\Theta_k] } \fq$  identifies as 
$$
W \mapsto \M (W,k) \otimes_{S^* (W)} S^* (V).
$$

The coaugmented complex $
F'_{V,k} (X_k) \rightarrow \hom_{\gr_V\op} (\K, \G_{\calm_k V} \otimes_{\fq [\Theta_k] } \fq)(X_k)
$ thus has the following explicit form:
$$
0
\rightarrow 
\langle u (\x^{\p V} )^k \rangle 
\rightarrow 
S^* (V) 
\rightarrow 
\ldots 
\rightarrow 
\bigoplus  _{\substack{U_t \leq V\\ \dim U_t =t}}
\M (U_t,k) \otimes_{S^* (W)} S^* (V)
\rightarrow 
\ldots 
\rightarrow 
\M (V,k ) 
\rightarrow 
0.
$$
\end{rem}

\begin{thm}
\label{thm:BLSZ-complex}
The coaugmented complex 
$$
F'_{V,k} (X_k) \rightarrow \hom_{\gr_V\op} (\K, \G_{\calm_k V} \otimes_{\fq [\Theta_k] } \fq)(X_k)
$$
is an acyclic complex in $\glsvpq$.
\end{thm}

\begin{rem}
\label{rem:recover_BLSZ-complex}
When $q=2$, $\p V$ identifies as $V\backslash \{0\}$, so that $u (\x^{\p V} )^k $ identifies as $c_V^k$ (using the notation of the Introduction for the top Dickson invariant).  Thus,  the complex 
of Theorem \ref{thm:BLSZ-complex} (as identified in Remark \ref{rem:coaug_cx_F'})
can be identified with  the complex $\tilde{\mathrm{C}}^\bullet (c_V^k H^* V)$  considered in \cite[Chapter 7]{MR4776718} after  reformulation to take into account the fact that we are  using $S^* (V)$ rather that $H^* V \cong S^* (V^\sharp)$, (as in the Introduction). 

It follows that the coaugmented complex in Theorem \ref{thm:BLSZ-complex} (with its full structure) is a generalization to an arbitrary finite field $\fq$ of the complex $\tilde{\mathrm{C}}^\bullet (c_V^k H^* V)$.
\end{rem}

\subsection{Triviality of the action of the Dickson algebra for $k \leq q-1$}
\label{subsect:Dickson_algebra_action}

The material of this section does not depend upon the Koszul complexes considered above, but only upon the presentation of $\R(V,k)$ as a quotient of the Stanley-Reisner ring. It is included here since it sheds some light on the structure of these objects.

Recall that $n$ is the dimension of the $\fq$-vector space $V$. 
The structure of the $\fq$-algebra of invariants $\D (n)= S^* (V)^{\gl (V)}$ was determined by Dickson \cite{MR1500882}. It is known as the Dickson algebra of rank (or dimension) $n$ and identifies as
$$
\D (n) \cong \fq [\dick_{n,n-1}, \ldots , \dick_{n,0}] 
$$
where $|\dick_{n,i}|= q^n - q^i$;  the Dickson invariants $\dick_{n,i}$  are defined by the polynomial in $S^* (V)$:
\[
\prod_{v \in V} (X +v) = \sum_{i=0}^n \dick_{n,i} X^{q^i},
\]
with $\dick_{n,n}=1$. (There are differing sign conventions for defining these generators; here we are following \cite[Chapter 6]{MR1869812} - but  working with $V$ rather than the dual $V^*$.)

There is an explicit formula for the Dickson invariants, attributed to Stong and Tamagawa in \cite[Theorem 6.1.7]{MR1869812}:
$$
\dick_{n,i}= 
\sum_{\substack{W \leq V \\ \dim W = i}}
(-1)^{n-i}
\prod_{z \in V \backslash W} 
z.
$$
In particular, $\dick_{n,0} = (-1)^n\prod_{z \in V \backslash 0} z$, is (up to sign) the product of all non-zero elements of $V$. 

The Dickson algebra has the structure of an unstable $\pq$-algebra and the action of $\pq$ is understood. In particular, by \cite[Corollary  8.6.2]{MR1869812}, the generators are related by 
$$
P^{q^{i-1}} \dick_{n,i} = - \dick_{n,i-1}
$$
if $i-1\geq 0$. This has the immediate consequence:

\begin{lem}
\label{lem:ideal_dn(n-1)}
Suppose that $I \lhd S^* (V)$ is a (graded) ideal that is stable under the $\pq$-action on $S^* (V)$, then $I$ contains $\D (n)^+$ (the subspace of positive degree elements of $\D(n)$), if and only if $I$ contains $\dick_{n,n-1}$.

If these equivalent conditions hold, the canonical surjection $S^* (V) \twoheadrightarrow S^* (V) /I$ of unstable $\pq$-algebras factors across the surjection of unstable $\pq$-algebras:
$$
S^* (V) \otimes_{\D (n)} \fq \twoheadrightarrow S^* (V)/I,
$$ 
\end{lem}

We apply this result to $\R (V,k)$, using the identification (and notation) given in Lemma \ref{lem:identify_FkV_F'kV}. This gives that $\R (V,k)$ is the quotient of $S^* (V)$ by the ideal $I_k$ that is generated by the elements $u (\x^{\p(V)\backslash \p (W)})^k$, where $W$ ranges over the hyperplanes of $V$.

Note that $|\p (V) \backslash \p (W)|$ is $\frac{q^n -1}{q-1} - \frac{q^{n-1} -1}{q-1}=q^{n-1}$, whereas $|\dick_{n,n-1}|= q^{n-1} (q-1)$. Up to non-zero scalar in $\fq^\times$ we have 
$$
\dick _{n,n-1} \sim_{\fq^\times} \sum_{W\leq V \codim 1}u (\x^{\p(V)\backslash \p (W)})^{q-1}.
$$

Using this in conjunction with Lemma \ref{lem:ideal_dn(n-1)}, we have

\begin{thm}
\label{thm:Dickson_trivial_RV}
For $1 \leq k \leq q-1$, the canonical projection $S^* (V) \twoheadrightarrow \R (V,k)$ of unstable $\pq$-algebras factors across the surjection of unstable $\pq$-algebras:
$$
S^* (V) \otimes_{\D (n)} \fq \twoheadrightarrow \R (V,k).
$$ 

Hence, the $S^*(V)$-module structure of $\M (V,k)$ arises from a $S^* (V) \otimes_{\D (n)} \fq$-module structure.
\end{thm}

The unstable $\pq$-algebra $S^* (V) \otimes_{\D (n)} \fq$ is a Poincaré duality algebra (see \cite{MR2177162} for much more on such algebras). The top degree class is in degree 
$$
r_n:= 
\sum_{i=0}^{n-1} 
(q^n - q^i -1) 
= 
n (q^n -1) - \frac{q^n -1}{q-1}.
$$

The $\gl (V)$-action on $S^* (V)$ induces a $\gl (V)$-action on $S^* (V) \otimes_{\D (n)} \fq$. In particular, the surjection given by Theorem \ref{thm:Dickson_trivial_RV} (assuming $1 \leq k \leq q-1$) 
$$
S^* (V) \otimes_{\D (n)} \fq \twoheadrightarrow \R (V,k)
$$
is a morphism in $\glsvpq$ (forgetting the unstable algebra structures and only retaining the underlying $S^* (V)$-modules).

\begin{rem}
The action of $\gl (V)$ on the top class (in degree $r_n$) is not (except in characteristic two) the trivial action, but is $\mathrm{det}^{-1}$. (For $q$ a prime, this is \cite[Proposition 1.7]{MR793186}.)
\end{rem}

\begin{prop}
\label{prop:embed_MVk_S_mod_D}
If $1 \leq k  \leq q-1$, the pairing for the Poincaré duality algebra $S^* (V) \otimes_{\D (n)} \fq$ induces an embedding in $\glsvpq$:
$$
\Sigma^{r_n - d_{V,k}} \M (V,k) \otimes \mathrm{det}^{-k}
\hookrightarrow 
S^* (V) \otimes_{\D (n)} \fq
.
$$
\end{prop}

\begin{proof}
This follows from Theorem \ref{thm:Dickson_trivial_RV} and the previous discussion, using the $\gl (V)$-equivariance properties of the pairing of the Poincaré duality algebra $S^* (V) \otimes_{\D (n)} \fq$. 
\end{proof}


\providecommand{\bysame}{\leavevmode\hbox to3em{\hrulefill}\thinspace}
\providecommand{\MR}{\relax\ifhmode\unskip\space\fi MR }
\providecommand{\MRhref}[2]{%
  \href{http://www.ams.org/mathscinet-getitem?mr=#1}{#2}
}
\providecommand{\href}[2]{#2}

\end{document}